\documentclass[12pt,reqno]{amsart}
\usepackage{amsmath,amsfonts,amssymb,amsthm,mathrsfs}
\usepackage{bm}
\usepackage{hyperref}
\usepackage{color}
\usepackage{enumerate}
\usepackage{esint}
\usepackage{graphicx}
\usepackage{graphics}
\usepackage{geometry}
\usepackage{stmaryrd}

\usepackage[all]{xy}

\usepackage{tikz}
\usepackage{tikz-cd}

\newtheorem*{claim}{Claim}

\usepackage{stackengine,scalerel}
\stackMath

\newtheorem{theorem}{Theorem}[section]
\newtheorem{lemma}[theorem]{Lemma}
\newtheorem{corollary}[theorem]{Corollary}
\newtheorem{proposition}[theorem]{Proposition}

\theoremstyle{definition}
\newtheorem{example}{Example}
\newtheorem{definition}[theorem]{Definition}

\newtheorem{remark}[theorem]{Remark}
\newtheorem*{remark*}{Remark}

\numberwithin{equation}{section}

\DeclareMathOperator{\Int}{Int}
\DeclareSymbolFont{AMSb}{U}{msb}{m}{n}
\DeclareMathSymbol{\N}{\mathalpha}{AMSb}{"4E}
\DeclareMathSymbol{\R}{\mathalpha}{AMSb}{"52}
\DeclareMathSymbol{\Z}{\mathalpha}{AMSb}{"5A}

\newcommand{\Fix}{\mathrm{Fix}}

\renewcommand{\phi}{\varphi}

\def\S2k{\mathbb{S}^2_\kappa}

\def\SS{\mathbb S}

\DeclareMathOperator{\Ric}{Ric}
\DeclareMathOperator{\Lip}{Lip}
\DeclareMathOperator{\Hess}{Hess}

\DeclareMathOperator{\vol}{vol}

\renewcommand{\tilde}{\widetilde}

\DeclareMathOperator{\diam}{diam}
\DeclareMathOperator{\length}{length}

\DeclareMathOperator{\inj}{Injrad}

\DeclareMathOperator{\Min}{Min}

\DeclareMathOperator{\RCD}{RCD}
\DeclareMathOperator{\CBA}{CBA}
\DeclareMathOperator{\CAT}{CAT}

\usepackage{fancyhdr}
\begin{document}
	
	\title{Betti Numbers, Ends, and Simplicial Volume under Mixed Curvature Bounds}

	\author{Xin Qian} 
	\address{Department of Mathematics and Statistics, University of Jyv\"askyl\"a, Jyv\"askyl\"a 40100, Finland}
	\email{xin.x.qian@jyu.fi}

	\begin{abstract}
		We study the geometry and topology of $n$-dimensional manifolds $M$ ($n\ge 2$) satisfying the mixed synthetic curvature bounds $\RCD(K,N)$ and $\CBA(0)$. When the universal cover contains no flat plane, we bound the total Betti number of $M$ by $C(K,N)\vol(M)$. If $\inj(M)\to 0$, then $M$ has finite topological type provided that the intrinsic diameters of its totally geodesically immersed flat $2$-tori are bounded away from zero; in dimension $3$, $M$ admits a complete finite-volume hyperbolic metric if and only if no such torus exists. When $\inj(M)\to 0$ and the universal cover is a visibility space, the end cross-sections are diffeomorphic to infranilmanifolds, and the simplicial volume $\|M\|$ is finite and positive. Finally, if $M$ is $\CBA(-1)$ and $\inj(M)\to 0$, then $\vol(M)\le \pi\|M\|/(n-1)!$. Most of our results are new even for finite-volume smooth manifolds with $-1\le \sec\le 0$.
	\end{abstract}
	
	\maketitle
	
	\vspace{-2.8em}
	\tableofcontents

	\section{Introduction}\label{sec:intro}
	
	For a complete orientable hyperbolic surface $\Sigma$ of finite area with
	genus $g$ and $s$ cusps, the Gauss--Bonnet formula gives
	\[
	\operatorname{Area}(\Sigma)=-2\pi\chi(\Sigma)=2\pi(2g-2+s).
	\]
	Topologically, $\Sigma$ is obtained from a closed surface by removing one
	point for each cusp.
	Thus the area bounds both the genus and the number of ends.
	
	In higher dimensions, Gromov established analogous volume bounds
	for Betti numbers under negative sectional curvature.
	More precisely, every complete finite-volume Riemannian $n$-manifold
	$M$ with $-1\leq\sec<0$ satisfies
	\[
	\sum_{i=0}^n b_i(M)\leq C(n)\vol(M).
	\]
	See \cite{gromov1982volume} and \cite[Section~10]{MR0823981}. Under the same assumptions, Gromov also proved that $M$ is diffeomorphic to the interior of a compact manifold with possibly
	empty boundary \cite[Theorem~1.8]{gromov1978manifolds}. In particular,
	$M$ has finitely many ends, each with a neighborhood diffeomorphic to
	$N\times(0,\infty)$ for a closed $(n-1)$-manifold $N$.
	
	When the sectional curvature is bounded above by a negative constant, any two distinct points at infinity in the universal cover are joined by a geodesic line. This \emph{visibility} condition \cite{eberlein1973visibility} persists in certain non-positively curved manifolds as well. In particular, for complete finite-volume manifolds with $-1 \leq \sec \leq 0$ and visibility universal covers, Eberlein \cite{eberlein1980lattices} established finite topological type and showed that the end cross-sections are quotients of horospheres; more recently, Ji and Wu \cite{jiwu2024ends} proved that each end has virtually nilpotent fundamental group. 
	
	Gromov's \emph{simplicial volume} \cite{gromov1982volume} provides another direct link between topology, volume, and curvature. For the hyperbolic surface $\Sigma$ above,
	\[
	\|\Sigma\| = 2|\chi(\Sigma)| = \frac{\operatorname{Area}(\Sigma)}{\pi}.
	\]
	In any dimension, positive simplicial volume obstructs collapsing: under a uniform lower Ricci curvature bound, the volumes of unit balls cannot shrink uniformly to zero \cite[p.~14]{gromov1982volume}. For closed manifolds of nonpositive curvature, Cao and Chen \cite{cao2008minimal} proved that the simplicial volume is positive if the universal cover is a visibility manifold.
	
	In this paper, we study metric measure spaces $(M,d,\mathfrak m)$ satisfying both $\RCD(K,N)$ and $\CBA(k)$, that is, spaces with a synthetic lower Ricci curvature bound and an Alexandrov upper curvature bound. For a smooth Riemannian manifold equipped with its volume measure, these two conditions simply imply two-sided sectional curvature bounds. In general, however, the mixed condition is strictly weaker: Kapovitch and Ketterer \cite[Example~6.8]{kapovitch2020cd} constructed an example with no lower Alexandrov curvature bound.
	
	Throughout, we assume that $M$ has no boundary. By Kapovitch--Kell--Ketterer \cite{kapovitch2022structure} and Honda--Zhang \cite[Theorem~1.2]{HondaZhang2026StructureI}, any such space is a smooth manifold equipped with a Riemannian metric $g$ that induces $d$ and has locally Lipschitz coefficients in distance coordinates. We refer to such a space as an $\RCD(K,N)\cap\CBA(k)$ manifold, and denote by $\vol$ the Riemannian volume measure of $g$ (which need not coincide with $\mathfrak m$). For brevity, we often write $M$ for $(M,d,\mathfrak m)$ when no ambiguity arises.
	
	We focus on $\RCD(K,N)\cap\CBA(0)$ manifolds of dimension at least $2$.
	Our main results establish a linear bound on the total Betti number when the universal cover contains no flat plane (Theorem~\ref{main thm-betti halfstrip}) and a criterion for finite-volume hyperbolization in dimension $3$
	(Theorem~\ref{thm:three-dimensional-hyperbolization}). For visibility
	manifolds, we determine the diffeomorphism type of the cusp
	cross-sections (Theorem~\ref{main thm-finite ends}) and prove
	positivity of simplicial volume
	(Theorem~\ref{main thm-visibility simplicial volume}).
	To our knowledge, these results are new even for complete finite-volume
	Riemannian manifolds with $-1\le\sec\le 0$.
	
	In the present work, instead of assuming finite volume, we require that the
	injectivity radius tend to zero at infinity (see
	Definition~\ref{def:injectivity-radius} for injectivity radius in the nonsmooth setting).
	Following \cite[Section~10]{MR0823981}, we write $\inj(M)\to 0$ if
	$\inj(x_j)\to 0$ for every divergent sequence $\{x_j\}$ in $M$, or equivalently,
	if the thick part $M(\varepsilon):=\{x\in M:\inj(x)\ge\varepsilon\}$ is
	compact for every $\varepsilon>0$.
	
	This holds whenever $M$ has finite volume (Remark~\ref{rk:inj-to-zero}), but
	the converse is false—even for negatively curved surfaces with visibility
	universal covers.
	
	\begin{example}[An infinite-area visibility surface]\label{ex:infinite-area-cusp}
		Let $M$ be a once-punctured torus with a complete finite-area hyperbolic metric. Replace its cusp metric $dt^2+e^{-2t}d\theta^2$ by $dt^2+f(t)^2d\theta^2$, where $f(t)=e^{-t}$ near $t=0$ and $f(t)=(1+t)^{-1}$ for all sufficiently large $t$, using a smooth interpolation with $f'<0<f''$. The cusp curvature is $K=-f''/f<0$, equal to $-2/(1+t)^2$ for large $t$.
		The noncontractible cusp circles have lengths tending to zero, so $\inj(M)\to0$, whereas the cusp has infinite area because $\int_0^\infty f(t)\,dt=\infty$.
		
		Choose a lift $\tilde p$ of a point outside the cusp and a unit-speed geodesic ray $\gamma$ from $\tilde p$. Whenever $\gamma(s)$ lies in a cusp lift, the estimate $|(t\circ\gamma)'|\leq1$ implies $t(\gamma(s))\leq s$. For all sufficiently large $s$ we therefore have $|K(\gamma(s))|\geq 2/(1+s)^2$. It follows that $\int_0^\infty s|K(\gamma(s))|\,ds=\infty$, and hence the universal cover is a visibility space by \cite[Proposition~5.9]{eberlein1973visibility}.
	\end{example}
	
	\subsection{Betti numbers and finite topological type}
	
	Gromov's Betti number estimate mentioned above fails under the curvature
	bounds $-1\leq\sec\leq0$. For a counterexample, consider the product of
	a complete finite-area hyperbolic surface with a circle.
	Shrinking the circle preserves both the curvature bounds and the topology,
	while the volume tends to zero.
	The universal cover of each such product is $\mathbb H^2\times\mathbb R$.
	The product of the $\mathbb R$ factor with any geodesic line
	in $\mathbb H^2$ is a \emph{flat plane}, that is, an isometrically
	embedded copy of $\mathbb R^2$.
	
	Our first theorem shows that excluding flat planes from the universal cover suffices for a linear Betti-number bound.
	
	\begin{theorem}\label{main thm-betti halfstrip}
		Let $M$ be an $n$-dimensional $\RCD(K,N)\cap\CBA(0)$ manifold with
		$n\geq2$. Suppose that its universal cover contains no flat plane.
		Then there is a constant $C=C(K,N)$ such that for every field
		$\mathbb F$,
		\[
		\sum_{i=0}^n b_i(M;\mathbb F)\leq C\vol(M).
		\]
	\end{theorem}
	
	When $\inj(M)\to0$, the bound in Theorem~\ref{thm:negative-betti} uses the essential volume, defined in Section~\ref{sec:proof1.2}. This quantity is finite even when $\vol(M)=\infty$.
	
	For complete real-analytic manifolds with $-1\leq\sec\leq0$, Gromov
	obtained the same linear bound assuming only that the universal cover
	has no Euclidean de Rham factor (see \cite[Appendix~3]{gromov1982volume}
	and \cite[Theorem~13.1(ii)]{MR0823981}).
	
	This weaker hypothesis is insufficient for smooth metrics. Gromov
	\cite[Section~5.1]{gromov1978manifolds} constructed a complete finite-volume
	graph $3$-manifold $M$ with $-1\le\sec\le 0$ and $b_1(M;\mathbb Q)=\infty$,
	whose universal cover contains a flat plane but has no Euclidean de Rham factor.
	
	For smooth manifolds with $-1\leq\sec\leq0$ and $\inj(M)\to0$,
	Schroeder proved finite topological type under a lower bound on the intrinsic
	diameters of totally geodesically immersed flat $2$-tori \cite[Appendix~2, Theorem~(ii), p.~193]{MR0823981}.
	We extend this result to mixed synthetic curvature bounds.
	
	\begin{theorem}\label{thm:finite-topological-type}\label{cor:short-geodesic-finite-type}
		Let $M$ be an $n$-dimensional $\RCD(K,N)\cap\CBA(0)$ manifold with
		$n\ge2$ and $\inj(M)\to0$. Suppose there exists $\delta>0$ such that
		$\diam(\mathbb T^2,h)\ge\delta$ for every totally geodesic isometric immersion
		$(\mathbb T^2,h)\to M$ of a flat $2$-torus. Then $M$ is diffeomorphic to the interior of a compact smooth manifold
		$\overline M$ with possibly empty boundary. In particular, $M$ has
		finitely many ends.
	\end{theorem}
	
	By a \emph{totally geodesic isometric immersion} we mean a map $f$
	that sends unit-speed geodesics to unit-speed local geodesics.
	Equivalently, $f$ is locally an isometric embedding. When $(M,g)$ is smooth, this is equivalent to $f$ being an isometric immersion with vanishing second fundamental form. In our setting, such a map is locally $C^{1,1}$ by
	Proposition~\ref{prop:totally-geodesic-immersion-regularity}.
	
	For a flat $2$-torus, the lift
	$\widetilde f\colon\mathbb R^2\to\widetilde M$ is an isometric embedding
	because $\widetilde M$ is $\CAT(0)$. Thus the torus condition in
	Theorem~\ref{thm:finite-topological-type} is vacuous whenever $\widetilde M$
	contains no flat plane, which immediately yields the following corollary.

	\begin{corollary}\label{cor:finite-type-no-flat-plane}
		Let $M$ be an $n$-dimensional $\RCD(K,N)\cap\CBA(0)$ manifold
		with $n\geq2$ and $\inj(M)\to0$. Suppose that its universal cover
		contains no flat plane. Then $M$ is diffeomorphic to the interior
		of a compact smooth manifold $\overline M$ with possibly empty boundary.
	\end{corollary}

	Together with Theorem~\ref{main thm-betti halfstrip}, we also get a
	linear volume bound on the number of ends.
	
	\begin{theorem}\label{thm:end-count}
		Under the hypotheses of Theorem~\ref{main thm-betti halfstrip}, there is a
		constant $C=C(K,N)$ such that $M$ has at most $C\vol(M)$ ends.
	\end{theorem}
	
	If, in addition, $\inj(M)\to 0$, the same argument bounds the number
	of ends by the essential volume of $M$, even when $\vol(M)=\infty$
	(Remark~\ref{rmk:end-count-essential-volume}).
	
	\begin{remark}\label{rmk:products-many-ends}
		In Theorem~\ref{thm:finite-topological-type}, the number of ends can be arbitrarily large even when the volume and $\delta$ are fixed. Indeed, equip $\Sigma=\mathbb{T}^2\setminus\{p\}$ with a complete finite-area hyperbolic metric. A connected $d$-fold cover of $\mathbb{T}^2$ restricts to a $d$-fold cover $\Sigma_d\to\Sigma$ with $d$ cusps, so the product $M_d=\Sigma_d\times \SS^1(\frac{1}{2\pi d})$ satisfies $-1\le\sec\le 0$, has $d$ ends, and has volume $\vol(M_d)=\operatorname{area}(\Sigma)$. Any totally geodesic immersed flat torus $(\mathbb{T}^2,h)$ in $M_d$ lifts to a flat plane $\ell\times\mathbb{R}\subset\mathbb{H}^2\times\mathbb{R}$ for some geodesic $\ell\subset\mathbb{H}^2$. Its fundamental group acts on $\ell$ by translations, and the quotient circle $C$ parametrizes a closed geodesic on $\Sigma$ by arclength. Since projection onto $\ell$ descends to a $1$-Lipschitz surjection $(\mathbb{T}^2,h)\to C$, we obtain $\diam(\mathbb{T}^2,h)\ge\diam(C)\ge s/2$, where $s$ is the length of the shortest closed geodesic on $\Sigma$.
	\end{remark}
	
	\subsection{End structure and 3-dimensional hyperbolization}
	
	For complete finite-volume visibility manifolds with $-1\leq\sec\leq0$,
	Eberlein \cite{eberlein1980lattices} proved that each end has a collar
	diffeomorphic to $N\times(0,\infty)$, where $N$ is a compact quotient
	of a horosphere. Ji and Wu \cite[Theorem~1.2]{jiwu2024ends} proved
	that $\pi_1(N)$ is virtually nilpotent. Since horospheres are
	contractible, $N$ is aspherical. A topological rigidity result
	(Theorem~\ref{thm-nil Borel conj}) then shows that $N$ is homeomorphic
	to an infranilmanifold.
	
	We go further and prove that each cross-section is diffeomorphic to
	an infranilmanifold, even under mixed curvature bounds with
	$\inj(M)\to0$ in place of finite volume.
	
	\begin{theorem}\label{main thm-finite ends}
		Let $M$ be an $n$-dimensional $\RCD(K,N)\cap\CBA(0)$ manifold with $n\geq2$.
		Suppose that $\inj(M)\to0$ and that the universal cover of $M$ is
		a visibility space. Then $M$ has finitely many ends $E_1,\ldots,E_m$
		with pairwise disjoint neighborhoods $W_1,\ldots,W_m$. For each $j$,
		$W_j$ is diffeomorphic to $N_j\times(0,\infty)$ for some closed
		$(n-1)$-dimensional infranilmanifold $N_j$.
		In particular, $M$ is diffeomorphic to the interior of a compact
		smooth manifold $\overline M$ with boundary diffeomorphic to
		$\bigsqcup_{j=1}^m N_j$.
	\end{theorem}
	
	The visibility assumption cannot be dropped, even in negative curvature. Indeed, Abresch and Schroeder \cite{abresch1992graph} constructed finite-volume $4$-manifolds with $-1 \leq \sec < 0$ whose ends have fundamental groups of exponential growth; in particular, these manifolds cannot carry a metric measure structure satisfying the hypotheses of Theorem~\ref{main thm-finite ends}.
	
	In dimension three, the topology of the ends is more rigid. For a complete smooth $3$-manifold $M$ with $-1\leq\sec\leq0$ and $\inj(M)\to0$, Schroeder proved that $M$ has finite topological type if and only if $\pi_1(M)$ is finitely generated \cite[Appendix~2, Corollary~2]{MR0823981}. In the orientable finite-volume case, finite generation of $\pi_1(M)$ also implies that each end has an incompressible torus cross-section \cite[Section~6]{avramidi2013fundamental}.
	
	We extend both results to $3$-manifolds with mixed curvature bounds and $\inj(M)\to0$. We also show that the diameter bound in Theorem~\ref{thm:finite-topological-type} is in fact both necessary and sufficient for finite topological type.
	
	\begin{theorem}\label{thm:three-dimensional-ends}
		Let $M$ be a $3$-dimensional $\RCD(K,N)\cap\CBA(0)$ manifold with $\inj(M)\to0$. Then the following are equivalent:
		\begin{enumerate}[(1)]
			\item $\pi_1(M)$ is finitely generated.
			\item There exists $\delta>0$ such that every totally geodesic isometric immersion
			$(\mathbb T^2,h)\to M$ of a flat $2$-torus satisfies $\diam(\mathbb T^2,h)\ge\delta$.
			\item $M$ is diffeomorphic to the interior of a compact smooth $3$-manifold $\overline M$.
		\end{enumerate}
		Moreover, each component of $\partial\overline M$ is an incompressible torus
		or Klein bottle (and a torus if $M$ is orientable).
	\end{theorem}
	
	Since the cusp cross-sections of a complete finite-volume hyperbolic
	$3$-manifold are also tori or Klein bottles, it is natural to ask when $M$
	admits such a metric.
	
	\begin{theorem}\label{thm:three-dimensional-hyperbolization}
		Let $(M,d,\mathfrak m)$ be an $\RCD(K,N)\cap\CBA(0)$ manifold of dimension $3$ with $\inj(M)\to 0$.
		Then $M$ admits a complete finite-volume hyperbolic metric if and only if $(M,d)$ admits no totally geodesic isometric immersion of a flat $2$-torus.
	\end{theorem}
	
	In particular, since visibility precludes flat planes in the universal cover,
	Theorem~\ref{thm:three-dimensional-hyperbolization} gives an affirmative answer
	in dimension $3$ to a question of Ji and Wu \cite[Question~1.12]{jiwu2024ends},
	which asks whether every complete finite-volume visibility manifold with
	$-1\leq\sec\leq 0$ admits a complete finite-volume metric of pinched negative
	sectional curvature.

	The hyperbolization criterion fails in higher dimensions. The
	$4$-dimensional examples of Abresch and Schroeder have strictly negative
	sectional curvature and thus contain no totally geodesic flat $2$-tori,
	yet the exponential growth of their end fundamental groups rules out
	any complete finite-volume hyperbolic metric.

	\subsection{Simplicial volume}
	
	When $M$ is the interior of a compact manifold $\overline M$, one can compare
	the simplicial volume of $M$ with the relative simplicial volume of
	$(\overline M,\partial\overline M)$ (see
	Section~\ref{subsec:simplicial_volume} for definitions). For the visibility
	manifolds in Theorem~\ref{main thm-finite ends}, we show that these two
	invariants not only coincide, but are strictly positive.
	
	\begin{theorem}\label{main thm-visibility simplicial volume}
		Let $M$ be an $n$-dimensional $\RCD(K,N)\cap\CBA(0)$
		manifold with $n\geq2$. Suppose that $\inj(M)\to0$ and that its universal
		cover is a visibility space. Let $\overline M$ be the compactification
		given by Theorem~\ref{main thm-finite ends}. Then
		\[
		0<\|M\|=\|\overline M,\partial\overline M\|<\infty.
		\]
	\end{theorem}

	\begin{remark}
		In dimension $3$, we still have $\|M\|>0$ if the visibility assumption is
		replaced by the absence of totally geodesic, isometrically immersed flat
		$2$-tori. Indeed, Theorem~\ref{thm:three-dimensional-hyperbolization} then
		yields a complete finite-volume hyperbolic metric on $M$, so $\|M\|>0$ by
		the Gromov--Thurston inequality \cite{gromov1982volume,thurston2022geometry}.
		On the other hand, the equivalent conditions in Theorem~\ref{thm:three-dimensional-ends} do not ensure positivity: the manifolds $M_d$ from Remark~\ref{rmk:products-many-ends} have finite volume and finite topological type, yet shrinking the circle factor preserves the curvature bounds and forces $\|M_d\|=0$ by Theorem~\ref{thm:gromov_ricci_bound}.
	\end{remark}
	
	In \cite{kim2013minimal}, Kim proved positivity of simplicial volume for complete finite-volume manifolds with $-1\leq\sec\leq0$ and uniformly visible universal covers. Theorem~\ref{main thm-visibility simplicial volume} requires only
	ordinary visibility and applies even when the volume is infinite,
	as in Example~\ref{ex:infinite-area-cusp}.
	The example of Ji and Wu \cite[Appendix]{jiwu2024ends} shows that
	uniform visibility is strictly stronger than ordinary visibility
	even for universal covers of finite-area surfaces.
	
	Positive simplicial volume rules out positive rank $F$-structures on $M$. Indeed, by Cheeger and Gromov \cite[Theorems~4.1 and~5.3(2)]{cheeger1986collapsing}, such a structure yields a sequence of complete metrics $h_j$ with $|\sec_{h_j}|\le 1$ and $\sup_{p\in M}\inj_{h_j}(p)\to 0$, which by Gromov's injectivity radius estimate \cite[p.~14]{gromov1982volume} would force $\|M\|=0$.
	
	Combining Theorem~\ref{main thm-visibility simplicial volume}
	with the vanishing theorem of Cucinotta--Magnabosco--Semola
	\cite[Theorem~1.7]{cucinotta2026new} and Gromov's isolation theorem
	\cite[p.~14]{gromov1982volume} also gives the following restrictions on
	complete smooth metrics on $M$.
	
	\begin{corollary}\label{cor:no-ricci-nonnegative-metric}
		Let $M$ be an $n$-dimensional manifold satisfying the hypotheses of
		Theorem~\ref{main thm-visibility simplicial volume}. Then the following hold.
		\begin{enumerate}
			\item $M$ admits no complete smooth Riemannian metric with
			nonnegative Ricci curvature.
			\item There exists a constant $\varepsilon(n)>0$, depending only
			on $n$, such that every complete smooth Riemannian metric $h$ on
			$M$ with $\Ric_h\geq-(n-1)$ satisfies
			\[
			\sup_{p\in M}\vol_h\bigl(B_1^h(p)\bigr)>\varepsilon(n).
			\]
		\end{enumerate}
	\end{corollary}
	
	Corollary~\ref{cor:no-ricci-nonnegative-metric}(2) also gives a lower bound for Gromov's \emph{minimal volume} $\operatorname{Minvol}(M)$, defined as the
	infimum of the volumes of complete smooth metrics $h$ on $M$ with
	$|\sec_h|\leq1$ \cite[Section~0.1]{gromov1982volume}.
	It yields
	$\operatorname{Minvol}(M)\geq\varepsilon(n)>0$.
	
	We next consider lower bounds for simplicial volume in terms of
	Riemannian volume. Thurston and Gromov established such bounds for
	complete finite-volume manifolds with pinched negative sectional
	curvature \cite{thurston2022geometry,gromov1982volume}.
	The following theorem extends this estimate to mixed curvature
	bounds without assuming finite volume a priori.
	
	\begin{theorem}\label{main thm-simplicial volume}
		Let $M$ be an $n$-dimensional $\RCD(K,N)\cap\CBA(k)$ manifold with
		$n\geq2$ and $k<0$. Suppose that $\inj(M)\to0$. Then
		\begin{align}\label{eq:simplicial-volume-lower-bound}
			\|M\|\geq\frac{(n-1)!}{\pi}(-k)^{n/2}\vol(M).
		\end{align}
		In particular, $\vol(M)<\infty$.
	\end{theorem}
	
	The finite-volume conclusion follows from the inequality \eqref{eq:simplicial-volume-lower-bound} and Theorem~\ref{main thm-visibility simplicial volume}.
	The assumption $k<0$ is essential here, as the infinite-area visibility surface in Example~\ref{ex:infinite-area-cusp} shows.
	
	As in Gromov's work \cite{gromov1982volume}, our bounds on Betti
	numbers and simplicial volume give the following corollary.
	
	\begin{corollary}\label{main cor-simplicial and betti}
		Let $M$ be an $n$-dimensional $\RCD(K,N)\cap\CBA(-1)$ manifold
		with $n\geq2$ and $\inj(M)\to0$. Then the following hold.
		\begin{enumerate}
			\item The total Betti number satisfies
			$\sum_{i=0}^n b_i(M)\leq C(K,N)\|M\|$.
			
			\item If a complete Riemannian $n$-manifold $X$ with
			$\Ric_X\geq-(n-1)$ is homeomorphic to $M$, then
			$\sum_{i=0}^n b_i(X)\leq C(K,N)\vol(X)$.
			
			\item If $M$ is oriented and $X$ is a complete oriented Riemannian $n$-manifold with $\Ric_X\geq-(n-1)$, then every proper
			continuous map $f\colon X\to M$ satisfies
			\[
			|\deg(f)|\leq n\pi(n-1)^n\,\frac{\vol(X)}{\vol(M)}.
			\]
		\end{enumerate}
	\end{corollary}
	
	Ordinary simplicial volume can vanish on a product of open manifolds
	even when it is positive on each factor \cite{gromov1982volume}.
	Using Lipschitz simplicial volume, L\"oh and Sauer bounded the degrees
	of proper Lipschitz maps to products of finite-volume manifolds with
	pinched negative curvature \cite[Theorem~1.13]{loehsauer2009degree}.
	We prove the same estimate under mixed curvature bounds on the source
	and each target factor.
	
	\begin{theorem}[Degree theorem for products]\label{main thm-degree theorem}
		Let $M=M_1\times\cdots\times M_m$ be an oriented product with
		$\inj(M)\to0$, where each $M_i$ is an $n_i$-dimensional
		$\RCD(K_i,N_i)\cap\CBA(-1)$ manifold with $n_i\geq2$.
		Let $X$ be an oriented $\RCD(K,N)\cap\CBA(k)$ manifold
		of dimension $n=\sum_{i=1}^m n_i$.
		Then every proper Lipschitz map $f\colon X\to M$ satisfies
		\[
		|\deg(f)|\leq C(K,N,k)\,\frac{\vol(X)}{\vol(M)}.
		\]
	\end{theorem}
	
	\subsection*{Organization of the paper}
	Section~\ref{sec:preliminaries} recalls the background on mixed curvature
	bounds and simplicial volume. In Section~\ref{sec:proof1.2}, we bound
	the total Betti number of manifolds whose universal cover contains no
	flat plane. We also prove finite topological type under the flat torus diameter
	bound when $\inj(M)\to0$.
	Under the additional assumption of visibility, we show in
	Subsection~\ref{subsec:visible-ends} that each end has a cross-section
	diffeomorphic to a closed infranilmanifold. In Subsection~\ref{subsec:three-dimensional-ends},
	we describe the ends in dimension three and characterize the manifolds
	that admit a complete finite-volume hyperbolic metric. The description of the ends
	under visibility is used in Section~\ref{sec:simplicial volume} to prove that
	simplicial volume is positive. When $k<0$, we obtain a lower bound
	for simplicial volume in terms of Riemannian volume and apply it
	to the factors of a product to bound the degrees of proper Lipschitz maps.
	
	\subsection*{Acknowledgments}
	The author is partially supported by the Research Council of Finland grant 362898.
	
	\section{Preliminaries}\label{sec:preliminaries}
	
	Throughout this section, $(X,d)$ denotes a complete, separable, proper geodesic metric space. Unless otherwise stated, geodesics are globally minimizing and parametrized at constant speed.
	
	A metric measure space is a triple $(X,d,\mathfrak m)$, where $\mathfrak m$ is a non-zero Borel measure with full support and finite mass on bounded subsets. We recall only those structural results from the theories of $\RCD$ spaces and $\CBA$ spaces, as well as from simplicial volume, that will be used in the sequel.
	
	\subsection{Structure of \texorpdfstring{$\RCD(K,N)$}{RCD(K,N)} Spaces}\label{s:essential}
	
	We begin with some ingredients from the structure theory of $\RCD(K,N)$ spaces that enter the proofs. For background on $\RCD$ spaces, see \cite{lott2009ricci,sturm2006geometry,sturm2006geometry2,ambrosio2014metric,ambrosio2014calculus,gigli2015differential}. We use the notation $\RCD(K,N)$; the equivalent notation $\RCD^*(K,N)$ is also common in the literature \cite{cavalletti2021globalization,li2024globalization,erbar2015equivalence}.
	
	\begin{definition}[tangent cone]
		We say that a pointed metric measure space $(Y,d_{Y},\mathfrak m_{Y},y)$ is a tangent cone of $(X,d,\mathfrak m)$ at $x$ if there exists a sequence $r_{i}\to0^{+}$ such that 
		\[(X,r_{i}^{-1}d,\mathfrak m(B_{r_{i}}(x))^{-1}\mathfrak m,x)\xrightarrow{pmGH}(Y,d_{Y},\mathfrak m_{Y},y).\]
		The collection of all tangent cones of $(X,d,\mathfrak m)$ at $x$ is denoted by $\text{Tan}_{x}(X,d,\mathfrak m)$.
	\end{definition}
	
	Compactness for $\RCD(K,N)$ spaces implies that $\text{Tan}_{x}(X,d,\mathfrak m)$ is non-empty; see \cite[Chapter 27]{villani2009optimal}.
	\begin{definition}[$k$-regular set]
		For any integer $k\in[1,N]$, let $\mathcal{R}_{k}$ be the set of points $x\in X$ such that
		\[
		\text{Tan}_x(X,d,\mathfrak m)=\left\lbrace(\mathbb{R}^{k},d_{eucl},(\omega_{k})^{-1}\mathcal{H}^{k},0^{k})\right\rbrace,
		\]
		where $\omega_{k}$ is the volume of the unit ball in $\mathbb{R}^{k}$. We call $\mathcal{R}_{k}$ the $k$-regular set of $X$, and set $\mathcal{R}:=\cup_{k}\mathcal{R}_{k}$.
	\end{definition}
	
	The following constancy theorem is due to Bru\`e--Semola \cite{brue2020constancy}.
	\begin{theorem}\label{essdim}
		Let $(X,d,\mathfrak m)$ be an $\RCD(K,N)$ space. There is a unique integer $k\in[1,N]$, the essential dimension of $(X,d,\mathfrak m)$, denoted by $\dim_{\mathrm{ess}}(X)$, for which $\mathfrak m(X\setminus\mathcal{R}_{k})=0$.
	\end{theorem}
	
	Every $\RCD(K,N)$ space $(X,d,\mathfrak m)$ is semi-locally simply connected and has a simply connected universal cover $\tilde X$ with deck group isomorphic to $\pi_1(X)$ \cite{wang2023rcd}. The lifted metric and measure make $(\tilde X,\tilde d,\tilde{\mathfrak m})$ an $\RCD(K,N)$ space as well \cite{mondino2019universal}.

	A geodesic space $X$ is \emph{non-branching} if any two geodesics $\gamma_1,\gamma_2\colon[0,1]\to X$ that agree on $[0,t]$ for some $t\in(0,1)$ agree on all of $[0,1]$. Deng \cite{deng2020h} proved the following result.

	\begin{theorem}\label{thm:rcd-nonbranching}
		Every $\RCD(K,N)$ space with $1<N<\infty$ is non-branching.
	\end{theorem}
	
	We will use the following $\RCD$ Margulis lemma \cite{deng2023margulis}, which extends the work of Kapovitch--Wilking \cite{kapovitch2011structure} and gives virtual nilpotency for groups generated by short loops.
	
	\begin{theorem}[Generalized Margulis Lemma, {\cite{deng2023margulis}}] \label{margulislem}
		Let $(Y,d_Y,\mathfrak m_Y,y)$ be a pointed $\RCD(K,N)$ space, with $K\in\R$ and $N\ge1$. Then there exist $\mu=\mu(K,N)>0$ and $I=I(K,N)\in\mathbb N$ such that the group
		\[
		Q_\mu(y):=\operatorname{Im}\bigl[\pi_1(B_\mu(y),y)\longrightarrow\pi_1(Y,y)\bigr]
		\]
		contains a normal nilpotent subgroup $H$ of index at most $I$.
	\end{theorem}
	
	Let $(X,d)$ be the universal cover of $(Y,d_Y)$, with deck group $\Gamma$. Suppose $x\in X$ is the lift of $y\in Y$. For $\mu>0$, the \textbf{$\mu$-short subgroup} at $x$ is
	\[
	\Gamma_\mu(x):=\bigl\langle\gamma\in\Gamma : d(x,\gamma x)\le\mu\bigr\rangle.
	\]
	Under $\Gamma\cong\pi_1(Y,y)$, $\Gamma_\mu(x)$ corresponds to the subgroup generated by loops based at $y$ of length $\leq\mu$, so $\Gamma_\mu(x)\le Q_\mu(y)$. For the \emph{Margulis constant} $\mu$ of Theorem~\ref{margulislem}, $H\cap\Gamma_\mu(x)$ is therefore a normal nilpotent subgroup of $\Gamma_\mu(x)$ of index at most $I$.

	\subsection{Upper Curvature Bounds for Metric Spaces}\label{CAT and CBA}
	
	In this subsection, we collect a few standard facts about spaces with upper curvature bounds. Recall that a $\CBA(k)$ space is a locally $\CAT(k)$ space, i.e., an Alexandrov space with curvature bounded above by $k$; we refer to \cite{burago2001course,bridson2013metric,alexander2019alexandrov} for background. When $k<0$, we simply call such a space negatively curved.
	
	A curve $\sigma\colon I\to X$ is called a \emph{local geodesic} if every $t\in I$ has a neighborhood on which $\sigma$ is a geodesic. We say that a $\CBA(k)$ space is \emph{geodesically complete} if every local geodesic can be extended to a local geodesic on $\mathbb R$.
	
	Throughout, $\pi_k$ denotes the diameter of the simply connected model surface $M_k^2$ of constant curvature $k$, namely
	\[
	\pi_k :=
	\begin{cases}
		\pi/\sqrt{k}, & k > 0, \\
		\infty, & k \le 0.
	\end{cases}
	\]
	A fundamental property of $\CAT(k)$ spaces is that every local geodesic of length strictly less than $\pi_k$ is minimizing. In particular, in a $\CAT(0)$ space, every local geodesic is minimizing, and any two points are joined by a unique geodesic.

	We recall the injectivity radius, which controls the size of local $\CAT(k)$ neighborhoods.
	
	\begin{definition}\label{def:injectivity-radius}
		Let $X$ be a geodesic space. The \emph{injectivity radius} at $x\in X$, denoted by $\inj(x)$, is the supremum of all $R>0$ such that $x$ is joined to each $y\in B_R(x)$ by a unique geodesic. Set $\inj(X):=\inf_{x\in X}\inj(x)$.
	\end{definition}
	
	\begin{remark}\label{rem:strongly-convex-balls}
		Let $X$ be a $\CBA(k)$ space. By the radial lemma
		of Alexander and Bishop \cite[Theorem~4.3]{MR1384880},
		the open ball $B_R(x)$, equipped with its intrinsic length
		metric, is $\CAT(k)$ whenever $0<R\leq\min\{\inj(x),\pi_k/2\}$.
		Hence $B_r(x)$ is strongly convex if $0<2r\leq\min\{\inj(x),\pi_k/2\}$: any two of its points are joined by a unique minimizing
		geodesic in $X$, which lies entirely in $B_r(x)$.
	\end{remark}
	
	\begin{remark}
		On a $\CBA(k)$ space, the function $x\mapsto\min\{\pi_k,\inj(x)\}$ is continuous \cite[Corollary~4.21]{mader2023injectivity}. In particular, $\inj(\cdot)$ is continuous when $k\leq0$.
	\end{remark}
	
	For later use, we also recall spaces of directions and tangent spaces in the $\CBA(k)$ setting.
	
	\begin{definition}\label{def tangent cone}
		Let $X$ be a $\CBA(k)$ space and let $p\in X$. We say that two unit-speed geodesics starting at $p$ define the same direction if the angle between them is zero. This defines an equivalence relation, and the angle induces a metric on the set $S_pX$ of equivalence classes. The completion $\Sigma_pX$ of $S_pX$ is called the \emph{space of directions} at $p$. The Euclidean cone $C(\Sigma_pX)=:T_pX$ is called the \emph{tangent space} at $p$.
	\end{definition}
	
	%	\begin{remark}
		%		It is known from \cite{MR1317739} that $T_pX$ is a $\CAT(0)$ space and that $\Sigma_pX$ is a $\CAT(1)$ space.
		%	\end{remark}

	Nagano proved a G\"unther-type volume comparison theorem for geodesically complete $\CBA(k)$ spaces \cite[Proposition~6.1]{nagano2002volume}. This estimate converts lower bounds on injectivity radius into lower bounds on local volume.
	
	\begin{theorem}\label{volumecompare}
		Let $(X,d)$ be a geodesically complete $\CBA(k)$ space, and let $x\in X$ be a
		point such that every sufficiently small ball centered at $x$ has Hausdorff dimension $n$.
		Then, for every $0<r\le \min\{\pi_k/2,\inj(x)\}$,
		\[
		\mathcal H^n(B_r(x))\ge \omega_k^n(r),
		\]
		where $\omega_k^n(r)$ denotes the volume of the radius-$r$ ball in the simply
		connected $n$-dimensional space form of curvature $k$.
	\end{theorem}
	
	\begin{remark}\label{rk:inj-to-zero}
		Let $X$ be a proper, geodesically complete $\CBA(0)$ space whose sufficiently small balls have Hausdorff dimension $n$.
		If $\mathcal H^n(X)<\infty$, then $\inj(X)\to0$. Otherwise, for some $\varepsilon>0$, properness yields a sequence $x_j$ with $\inj(x_j)\geq\varepsilon$ and pairwise disjoint balls $B_\varepsilon(x_j)$.
		Theorem~\ref{volumecompare} gives $\mathcal H^n(B_\varepsilon(x_j))\geq\omega_0^n(\varepsilon)>0$, contradicting $\mathcal H^n(X)<\infty$.
	\end{remark}
	
	Although upper curvature bounds are local conditions, the non-positive regime $k\le 0$ has strong global consequences. The key point is the metric Cartan--Hadamard theorem of Alexander and Bishop \cite{alexander1990hadamard}; see also \cite{bridson2013metric}.
	
	\begin{theorem}[Cartan--Hadamard Theorem]\label{Hadamard}
		Let $k \le 0$ and let $X$ be a simply connected $\CBA(k)$ space. Then $X$ is a $\CAT(k)$ space.
	\end{theorem}
	
	Consequently, if $X$ is $\CBA(k)$ with $k\le 0$, then its universal cover $\tilde{X}$, equipped with the lifted length metric, is a $\CAT(k)$ space. This is the mechanism by which local upper curvature bounds give access to the global geometry of the universal cover.
	
	We recall the convexity of distance in $\CAT(0)$ spaces; see \cite{burago2001course,bridson2013metric}.
	
	\begin{definition}
		A function $f: X \to \mathbb{R}$ is said to be \emph{convex} if, for every geodesic $c: [a, b] \to X$, the composition $f \circ c: [a, b] \to \mathbb{R}$ is a convex function in the classical sense.
	\end{definition}
	
	\begin{proposition}\label{convex}
		Let $(X, d)$ be a $\CAT(0)$ space. For any pair of geodesics $\alpha: [0, 1] \to X$ and $\beta: [0, 1] \to X$ (not necessarily of the same speed), the distance function $h(t) := d(\alpha(t), \beta(t))$ is convex on $[0, 1]$.
	\end{proposition}

	\begin{proposition}[{\cite[Proposition~II.2.4]{bridson2013metric}}]\label{prop:convex-projection}
		Let $C$ be a nonempty closed convex subset of a complete $\CAT(0)$ space $X$. Then the nearest-point projection $\operatorname{Pr}_C:X\to C$ is well defined and $1$-Lipschitz. For every isometry $g$ of $X$ and every $x\in X$,
		\[
		g\operatorname{Pr}_C x=\operatorname{Pr}_{gC}(gx).
		\]
	\end{proposition}

	We next review the ideal boundary of a $\CAT(0)$ space, which is indispensable for the analysis of ends and parabolic isometries. We refer to \cite{bridson2013metric,burago2001course} for details.
	
	Recall that a (geodesic) line in $X$ is a unit-speed geodesic $\sigma:\mathbb{R}\to X$, and a (geodesic) ray is a unit-speed geodesic $\sigma: [0, \infty)\to X$.
	
	\begin{definition}[Ideal Boundary]
		Two geodesic rays $c, c' : [0, \infty) \to X$ in a $\CAT(0)$ space $X$ are said to be \emph{parallel} (or \emph{asymptotic}) if there exists a constant $C > 0$ such that $d(c(t), c'(t)) \le C$ for all $t \ge 0$. The \emph{ideal boundary} of $X$, denoted by $X(\infty)$, is the set of all equivalence classes of geodesic rays.
		
		For a ray $c$, we denote its equivalence class by $c(\infty) \in X(\infty)$. If $c: \mathbb{R} \to X$ is a complete geodesic, then $c(\infty)$ and $c(-\infty)$ denote the classes of the rays $t \mapsto c(t)$ and $t \mapsto c(-t)$ for $t \ge 0$, respectively.
	\end{definition}
	
	It is a well-known property of $\CAT(0)$ spaces that for any point $x \in X$ and any boundary point $\eta \in X(\infty)$, there exists a unique geodesic ray $c_{x, \eta}$ starting at $x$ ($c_{x, \eta}(0) = x$) such that $c_{x, \eta}(\infty) = \eta$.
	
	\begin{definition}[Cone Topology]
		Fix $x_0\in X$. Identify each $x\in X$ with the path $c_x:[0,\infty)\to X$ obtained by extending the unit-speed geodesic segment from $x_0$ to $x$ constantly beyond its endpoint, and each $\xi\in X(\infty)$ with the geodesic ray from
		$x_0$ representing $\xi$. The \emph{cone topology} on $\overline X:=X\cup X(\infty)$ is the topology
		induced by uniform convergence of these paths on compact subsets of $[0,\infty)$.
	\end{definition}
	
	\begin{remark}
		The cone topology is independent of the base point. If $X$ is a proper $\CAT(0)$ space, then $\overline{X}$ is a compactification of $X$.
	\end{remark}
	
	We also use the analogue of metric balls centered at ideal boundary points, namely horoballs.
	
	\begin{definition}[Busemann Functions and Horoballs]
		Let $X$ be a complete $\CAT(0)$ space. For any point $x \in X$ and boundary point $\xi \in X(\infty)$, let $c_{x,\xi} : [0,\infty) \to X$ denote the unique geodesic ray emanating from $x$ that represents the equivalence class $\xi$; that is, $c_{x,\xi}(0) = x$ and $c_{x,\xi}(\infty) = \xi$. The \emph{Busemann function} $b_{x,\xi} : X \to \mathbb{R}$ (also denoted by $b_{c_{x,\xi}}$) is defined by
		\[
		b_{x,\xi}(y) := \lim_{t \to \infty} \left( d(c_{x,\xi}(t), y) - t \right), \quad \forall\, y \in X.
		\]
		The level sets $H_{\xi,t} := \{ y \in X \mid b_{x,\xi}(y) = t \}$ are called \emph{horospheres} centered at $\xi$, while the sublevel sets $B_{\xi, t} := \{ y \in X \mid b_{x,\xi}(y) \le t \}$ are called (closed) \emph{horoballs} centered at $\xi$.
	\end{definition}
	It is a standard result in $\CAT(0)$ geometry (cf.\ \cite{bridson2013metric}) that Busemann functions are convex and $1$-Lipschitz. Consequently, horoballs are closed convex subsets of $X$. Furthermore, if two rays $c$ and $c'$ are asymptotic ($c \sim c'$), their associated Busemann functions differ only by an additive constant; specifically, $b_c(y) - b_{c'}(y) = C$ for all $y \in X$.
	
	%	For later use we also fix the asymptotic-distance notation from \cite{jiwu2024ends}. If $\gamma_1,\gamma_2:[0,\infty)\to X$ are asymptotic geodesic rays in a $\CAT(0)$ space, then the function
	%	\[
	%	t\longmapsto d(\gamma_1(t),\gamma_2)
	%	\]
	%	is non-increasing, where $d(x,\gamma_2)$ denotes the distance from $x$ to the image of $\gamma_2$. We define the \emph{asymptotic distance} between $\gamma_1$ and $\gamma_2$ by
	%	\[
	%	d(\gamma_1,\gamma_2)
	%	:=
	%	\lim_{t\to\infty}d(\gamma_1(t),\gamma_2).
	%	\]
	%	If $\gamma_1$ and $\gamma_2$ are parametrized so that $\gamma_1(t)$ and $\gamma_2(t)$ lie on the same horosphere for all $t\ge0$, then
	%	\[
	%	d(\gamma_1,\gamma_2)=\lim_{t\to\infty}d(\gamma_1(t),\gamma_2(t)).
	%	\]
	%	In particular, if an isometry $\varphi$ fixes $\eta\in X(\infty)$ and preserves all horospheres centered at $\eta$, then for any ray $\gamma$ with $\gamma(\infty)=\eta$,
	%	\[
	%	d(\gamma,\varphi\circ\gamma)
	%	=
	%	\lim_{t\to\infty}d(\gamma(t),\varphi\gamma(t)).
	%	\]

	We conclude this subsection by recalling the notion of visibility, which serves as a flexible substitute for a strictly negative upper curvature bound in the $\CAT(0)$ setting. Visibility was introduced by Eberlein and O'Neill in the smooth setting \cite{eberlein1973visibility}; for the $\CAT(0)$ setting, see \cite{bridson2013metric}.
	
	\begin{definition}\label{visibility}
		A $\CAT(0)$ space $X$ is called a \emph{visibility $\CAT(0)$ space} if, for any two distinct points $x,y\in X(\infty)$, there exists a geodesic line $c\colon (-\infty,\infty)\to X$ such that
		\[
		c(-\infty)=x
		\quad\text{and}\quad
		c(\infty)=y.
		\]
	\end{definition}
	
	\begin{remark}
		For a proper $\CAT(0)$ space, visibility is equivalent to \emph{local visibility}: for every $p\in X$ and $\varepsilon>0$, there is $R=R(p,\varepsilon)>0$ such that $\angle_p(x,y)<\varepsilon$ whenever the geodesic segment $[x,y]$ is disjoint from $B_R(p)$. If $R$ can be chosen independently of $p$, the space is \emph{uniformly visible}. Every $\CAT(k)$ space with $k<0$ is uniformly visible; see \cite{eberlein1973visibility,bridson2013metric}.
	\end{remark}
	
	The following lemma, stated in \cite{jiwu2024ends}, is a consequence of \cite[Proposition 9.35, Chapter II]{bridson2013metric}.
	
	\begin{lemma}\label{lem:converge to boundary}
		Let $(X,d)$ be a proper visibility $\CAT(0)$ space. Fix $x \in X$ and $\xi \in X(\infty)$, and let $B_\xi$ be a horoball centered at $\xi$. Let $\{p_n\} \subset B_\xi$ be a sequence such that $d(x,p_n) \to \infty$ as $n \to \infty$. Then $\{p_n\}$ converges to $\xi$ in the cone topology. 
	\end{lemma}

	\subsection{Isometries of \texorpdfstring{$\CAT(0)$}{CAT(0)} Spaces}
	
	This subsection collects the dynamical facts about isometries of $\CAT(0)$ spaces used later: displacement functions, the classification of isometries, and the interaction between parabolic dynamics and the ideal boundary.
	
	Let $\gamma$ be an isometry of a $\CAT(0)$ space $(X,d)$. The \emph{displacement function} of $\gamma$ is the function
	\[
	d_\gamma\colon X\to\mathbb R,\qquad d_\gamma(x):=d(x,\gamma x).
	\]
	The function $d_\gamma$ is convex by Proposition~\ref{convex}, is $2$-Lipschitz, and is $\gamma$-invariant. Its infimum $\ell(\gamma):=\inf_X d_\gamma$ is the \emph{translation length} of $\gamma$, and its \emph{minimum set} is $\Min(\gamma):=\{x\in X:d_\gamma(x)=\ell(\gamma)\}$. For any isometry $\alpha$ of $X$,
	\[
	\ell(\alpha\gamma\alpha^{-1})=\ell(\gamma),\qquad
	\Min(\alpha\gamma\alpha^{-1})=\alpha\Min(\gamma).
	\]
	If $\Gamma$ is a group of isometries of $X$, we set
	\[
	d_\Gamma(x):=\inf_{\gamma\in\Gamma\setminus\{1\}}d_\gamma(x).
	\]
	
	Let $\pi\colon X\to Y$ be the universal cover of a $\CBA(0)$ space $Y$ with deck transformation group $\Gamma\cong\pi_1(Y)$. By the no-conjugate-point theorem \cite[Theorem~3]{alexander1990hadamard} and Klingenberg's lemma for length spaces \cite[Lemma~4.10]{mader2023injectivity}, we have
	\begin{equation}\label{eq:inj-deck-displacement}
		\inj(\pi(x))=\frac12 d_\Gamma(x)
	\end{equation}
	for all $x\in X$.
	Moreover, for any $m$-sheeted cover $p\colon\widehat Y\to Y$ equipped with the lifted metric,
	\begin{equation}\label{eq:inj-finite-cover}
		\inj_{\widehat Y}(\widehat y)\le m\,\inj_Y(p(\widehat y)).
	\end{equation}
	To see this, note that for any noncontractible loop $c$ based at $p(\widehat y)$, some power $c^k$ ($1\le k\le m$) lifts to a loop based at $\widehat y$. Because $\Gamma$ is torsion free \cite[Corollary~II.2.8]{bridson2013metric}, this lifted loop remains noncontractible. Taking the infimum over $c$ and applying \eqref{eq:inj-deck-displacement} yields \eqref{eq:inj-finite-cover}.
	
	We next recall the standard classification of isometries (cf.\ \cite{bridson2013metric}):
	\begin{itemize}
		\item
		If $\gamma$ fixes a point in $X$, then $\gamma$ is called \emph{elliptic}.
		\item
		If $d_\gamma$ attains a strictly positive minimum, then $\gamma$ is called \emph{hyperbolic}.
		\item
		If $d_\gamma$ does not attain its infimum, then $\gamma$ is called \emph{parabolic}.
	\end{itemize}
	If $\gamma$ is elliptic or hyperbolic, it is called \emph{semi-simple}. We shall use the following standard facts about hyperbolic isometries.
	
	\begin{theorem}\label{hyperbolic}
		Let $X$ be a $\CAT(0)$ space.
		\begin{itemize}
			\item[(1)]
			An isometry $\gamma$ of $X$ is hyperbolic if and only if there exists a geodesic line $c:\mathbb{R}\to X$ which
			is invariant under $\gamma$ and on which $\gamma$ acts by a non-trivial translation, namely $\gamma(c(t))=c(t+a)$ for some $a>0$. The set $c(\mathbb{R})$ is called an axis of $\gamma$.
			\item[(2)]
			Let $\gamma$ be a hyperbolic isometry. The axes of $\gamma$ are parallel to each other and their union is $\Min(\gamma)$. Moreover, $\Min(\gamma)$ is isometric to a product $Y\times\mathbb{R}$.
			\item[(3)]
			Let $\gamma$ be a hyperbolic isometry. Every isometry $\alpha$ that commutes with $\gamma$ leaves $\Min(\gamma)=Y\times\mathbb{R}$ invariant, and its restriction to $Y\times\mathbb{R}$ is of the form $(\alpha_{1},\alpha_{2})$, where $\alpha_{1}$ is an isometry of $Y$ and $\alpha_{2}$ is a translation of $\mathbb{R}$.
		\end{itemize}
	\end{theorem}

	Two geodesic lines are \emph{parallel} if their images have finite Hausdorff distance. Write $P_c$ for the union of all lines parallel to a line $c$.

	\begin{proposition}[Parallel sets, {\cite[Theorem~II.2.14]{bridson2013metric}}] \label{prop:parallel-set-splitting}
		Let $c$ be a geodesic line in a complete $\CAT(0)$ space. Then $P_c$ is closed and convex and splits isometrically as $Y\times\R$, with the lines parallel to $c$ as its $\R$-fibers.
	\end{proposition}

	\begin{proposition}[Flat torus theorem in rank two]\label{prop:rank-two-flat-torus}
		Let $A=\langle a,b\rangle\cong\mathbb Z^2$ act properly by isometries on a complete $\CAT(0)$ space $X$. If $a$ and $b$ are hyperbolic, then $A$ preserves a Euclidean plane $E\subset X$ on which it acts by translations, and
		$\diam(E/A)\le\frac{\ell(a)+\ell(b)}{2}$.
	\end{proposition}
	\begin{proof}
		Since $a$ and $b$ commute, projection onto $\Min(a)$ preserves $\Min(b)$ by Proposition~\ref{prop:convex-projection}. Thus $C=\Min(a)\cap\Min(b)$ is nonempty. Both generators have constant displacement on $C$, and hence so does every element of $A$ by \cite[Theorem~II.6.15(3)]{bridson2013metric}. Applying the flat torus theorem \cite[Theorem~II.7.1]{bridson2013metric} on $C$, we obtain a plane $E\subset C$ on which $a$ and $b$ act by translation vectors $u$ and $v$ of lengths $\ell(a)$ and $\ell(b)$.
		The diameter bound follows.
	\end{proof}

	On a visibility $\CAT(0)$ space, hyperbolic and parabolic isometries can be classified by the number of their fixed points in the ideal boundary. The following result is well known for proper visibility spaces; see \cite{MR0823981,eberlein1973visibility}.
	
	\begin{theorem}\label{classify}
		Let $X$ be a proper visibility $\CAT(0)$ space and $\gamma$ an isometry of $X$.
		\begin{itemize}
			\item[(1)] If $\gamma$ is parabolic, then $\gamma$ fixes exactly one point $z \in X(\infty)$ and leaves every horosphere centered at $z$ invariant.
			\item[(2)] If $\gamma$ is hyperbolic, then $\gamma$ fixes exactly two points in $X(\infty)$.
		\end{itemize}
	\end{theorem}
	
	Every isometry $\phi$ of a proper visibility space $X$ fixes at least one point in the compactification $\overline{X} = X \cup X(\infty)$. We write $\Fix_Z(h)=\{z\in Z:h(z)=z\}$ for the fixed point set of a map $h:Z\to Z$. For the action on $\overline X$, we abbreviate $\Fix_{\overline X}(\phi)$ to $\Fix(\phi)$.
	
	Let $\Gamma$ be a group of isometries of $X$. For any point $x \in \overline{X}$, we denote the \textit{stabilizer} of $x$ in $\Gamma$ by
	\[
	\Gamma_x := \{ \varphi \in \Gamma : \varphi x = x \}.
	\]
	
	The following two lemmas are due to Eberlein and O'Neill
	\cite[Proposition~6.8, Proposition~6.9, Theorem~6.11]{eberlein1973visibility}
	and Eberlein \cite[Lemma~3.1b]{eberlein1980lattices}; see also \cite{ji2025tits}.
	
	\begin{lemma}\label{visible hyperbolic elements}
		Let $\Gamma$ be a group of isometries acting freely and properly discontinuously on a proper visibility $\CAT(0)$ space $X$. If $\Gamma$ contains a hyperbolic element whose axis has endpoints $\eta,\xi\in X(\infty)$, then the stabilizer $\Gamma_\eta$ also fixes $\xi$. Moreover, $\Gamma_\eta$ is infinite cyclic.
	\end{lemma}
	
	\begin{lemma}\label{virtually nilpotent visible}
		Let $X$ be a proper visibility $\CAT(0)$ space, and let $\Gamma$ be a virtually nilpotent group acting freely and properly discontinuously on $X$ by isometries. Then:
		\begin{enumerate}
			\item[(i)] the nontrivial elements of $\Gamma$ are either all hyperbolic or all parabolic;
			\item[(ii)] any two non-trivial elements $\alpha,\beta\in\Gamma$ have the same fixed-point set, namely
			\[
			\Fix(\alpha)=\Fix(\beta)\subset X(\infty).
			\]
		\end{enumerate}
	\end{lemma}

	We shall use the following convergence lemma for isometries \cite[Lemma~3.3]{ji2025tits}.
	
	\begin{lemma}\label{thm:contraction property}
		Let $X$ be a proper visibility $\CAT(0)$ space, and let $\Gamma$ be a group acting on $X$ by isometries. Fix $p\in X$. Assume that $\phi_n(p)\to\eta^+$ and $\phi_n^{-1}(p)\to\eta^-$ as $n\to\infty$, where $\{\phi_n\}\subset\Gamma$ and $\eta^+,\eta^-\in X(\infty)$ are not necessarily distinct. Then
		\[
		\phi_n(x)\to\eta^+
		\]
		for every $x\in\overline X\setminus\{\eta^-\}$. Moreover, the convergence is uniform on compact subsets of $\overline X\setminus\{\eta^-\}$.
	\end{lemma}
	
	A metric space $X$ satisfies the \textbf{bounded packing property} if, for all $r>\delta>0$, there exists a constant $P_X=P_X(r,\delta)$ such that every ball of radius $r$ contains at most $P_X$ pairwise disjoint balls of radius $\delta$. By Bishop--Gromov volume comparison, every $\RCD(K,N)$ space has this property.
	
	Given a group $\Gamma$ of isometries acting on a $\CAT(0)$ space $X$, the \textbf{limit set} $\mathcal{L}(\Gamma)$ is defined as the set of accumulation points of any orbit $\Gamma \cdot p \subset X$ in the ideal boundary $X(\infty)$:
	\[
	\mathcal{L}(\Gamma) := \left\{ x \in X(\infty) \mathrel{}\middle|\mathrel{} \exists \{g_n\} \subset \Gamma \text{ s.t. } \lim_{n \to \infty} g_n(p) = x \text{ for some } p \in X \right\}.
	\]
	The following structure theorem is established in \cite{ji2025tits}:
	
	\begin{theorem}\label{thm:nilpotent in visibility}
		Let $X$ be a proper visibility $\CAT(0)$ space satisfying the bounded packing property, and let $\Gamma_0$ be a finitely generated group acting properly discontinuously on $X$ by isometries. If $|\mathcal{L}(\Gamma_0)| \le 2$, then $\Gamma_0$ is virtually nilpotent.
	\end{theorem}
	
	%	We shall use the following $\CAT(0)$ analogue of Ji--Wu's zero-point theorem \cite[Theorem~4.1]{jiwu2024ends}. Their argument for visibility Hadamard manifolds relies only on $\CAT(0)$ convexity, horospheres, geodesic completeness, and the vanishing of the translation length of parabolic isometries in proper visibility $\CAT(0)$ spaces \cite{wu2018translation}; it therefore applies equally well in the present nonsmooth setting.
	
	%	\begin{theorem}\label{thm:asymtotic to zero}
		%		Let $X$ be a proper geodesically complete visibility $\CAT(0)$ space, and let
		%		$\eta \in X(\infty)$. Assume that $\Gamma_0 < \operatorname{Isom}(X)_\eta$
		%		is a virtually nilpotent subgroup whose non-trivial elements are parabolic isometries and that
		%		$\Gamma_0$ acts freely, properly discontinuously, and cocompactly on every
		%		horosphere centered at $\eta$. Then $\eta$ is a zero point with respect to $\Gamma_0$, i.e.,
		%		\[
		%		d(\gamma,\varphi\circ\gamma)=0
		%		\]
		%		for every geodesic ray $\gamma$ with $\gamma(\infty)=\eta$ and every $\varphi\in\Gamma_0$.
		%	\end{theorem}

	We shall also need the following topological rigidity result to identify compact quotients with virtually nilpotent fundamental group. Kapovitch observes that this statement follows by assembling several dimension-dependent results \cite{kapovitch2021mixed}.
	
	\begin{theorem}[\cite{kapovitch2021mixed}]\label{thm-nil Borel conj}
		Let $M$ be a closed aspherical topological manifold with $\pi_1(M)$ virtually nilpotent. Then $M$ is homeomorphic to an infranilmanifold.
	\end{theorem}
	
	\subsection{Structure Theory of \texorpdfstring{$\RCD+\CBA$}{RCD+CBA} Spaces}\label{s:CD+CBA}
	
	Kapovitch, Kell, and Ketterer show that a space with mixed synthetic curvature bounds is a topological manifold with boundary whose interior admits a $C^1$ distance-coordinate atlas and a $C^0\cap\mathrm{BV}$ Riemannian metric inducing the distance \cite{kapovitch2022structure}. Honda--Zhang improve the metric regularity to local Lipschitz continuity \cite{HondaZhang2026StructureI}. Together, these results give the following.
	
	\begin{theorem}\label{rcd-reg}
		Let $(X,d,\mathfrak m)$ satisfy $\RCD(K,N)$ and $\CBA(k)$, with $K,k\in\R$ and $1<N<\infty$, and set $n=\dim_{\mathrm{ess}}(X)$. Then $X$ is a topological $n$-manifold with boundary $\partial X$, and the following hold:
		\begin{enumerate}
			\item $\Int X=\mathcal R=\mathcal R_n$, and $\mathcal R_j=\varnothing$ for $j\ne n$.
			\item $\mathcal{R}$ is geodesically convex.
			\item $\mathcal{R}$ is locally geodesically complete.
			\item For every $p\in\mathcal{R}$, $\Sigma_pX=\SS^{n-1}$ and $T_pX=\R^n$.
			\item $\mathcal R$ admits a smooth structure, and $d|_{\mathcal R}$ is induced by a Riemannian metric $g$ with locally Lipschitz coefficients in distance charts.
		\end{enumerate}
	\end{theorem}
	
	On an open set $U\subset\mathcal R$, a \emph{distance chart} is a bi-Lipschitz map of the form
	\[
	x=(x^1,\ldots,x^n):U\longrightarrow x(U)\subset\mathbb R^n,
	\qquad
	x^i(q):=d(q,a_i),
	\]
	with $a_1,\ldots,a_n\in X$ chosen as in \cite[Section~5]{kapovitch2022structure}. Because the construction is purely metric, isometries pull back distance charts to distance charts. By \cite[proof of Theorem~1.2]{HondaZhang2026StructureI}, these charts form a $C^{1,1}$ atlas on $\mathcal R$, and Whitney smoothing \cite{whitney1936differentiable} then induces a $C^{1,1}$-compatible smooth structure.
	
	Throughout the paper, by an $n$-dimensional $\RCD(K,N)\cap\CBA(k)$ manifold we mean a metric measure space $(M,d,\mathfrak m)$ satisfying both curvature bounds, with $\partial M=\varnothing$ and $\dim_{\mathrm{ess}}(M)=n$. By Theorem~\ref{rcd-reg}, we then have $\mathcal R=M$; in particular, $M$ is geodesically complete and $g$ induces $d$ on all of $M$.
	
	We will also use the following smoothing result due to Honda and Zhang \cite{HondaZhang2026StructureI}.
	
	\begin{theorem}[{\cite[Corollary~5.6]{HondaZhang2026StructureI}}]\label{smoothing thm}
		Let $(M,d,\mathfrak m)$ be an $\RCD(K,N)\cap\CBA(k)$ manifold with
		induced Riemannian metric $g$. Then for every $\varepsilon>0$, there
		exists a smooth Riemannian metric $g_\varepsilon$ on $M$ such that
		$e^{-\varepsilon}g \le g_\varepsilon \le e^\varepsilon g$, and
		$|\sec_{g_\varepsilon}| \le C(K,N,k,\varepsilon)$.
	\end{theorem}
	
	By \cite[Proposition~3.21]{HondaZhang2026StructureI}, functions $\varphi$ in the local $L^2$-Laplacian domain satisfy
	\begin{equation}\label{eq:coordinate-hessian}
		\partial_i\partial_j\varphi=(\Hess\varphi)_{ij}+\Gamma^\ell_{ij}\partial_\ell\varphi
		\qquad\mathfrak m\text{-a.e.},
	\end{equation}
	where $\Gamma^\ell_{ij}\in L^\infty_{\mathrm{loc}}$ are the Christoffel symbols of the locally Lipschitz metric $g$.
	
	In the $\CAT(0)$ case, where the injectivity radius is infinite, the following uniform distance-coordinate estimates are implicit in the arguments of Honda--Zhang \cite{HondaZhang2026StructureI}.
	
	\begin{theorem}\label{thm:uniform-distance-coordinate-control}
		Let $(M,d,\mathfrak m)$ be an $n$-dimensional $\RCD(K,N)\cap\CAT(0)$ manifold with metric $g$ as in Theorem~\ref{rcd-reg}. Then there exist constants $R=R(K,N)>0$ and $\Lambda=\Lambda(K,N)\ge 1$ such that every $x\in M$ admits a distance chart $z:B_R(x)\to\R^n$ satisfying
		\[
		\Lambda^{-1}I\le (g_{ij})\le\Lambda I,
		\qquad \max_{i,j}\|g_{ij}\|_{C^{0,1}}\le\Lambda.
		\]
		Moreover, for any $q\notin B_{2R}(x)$, the distance function $d_q=d(q,\cdot)$ satisfies
		\[
		0\le\Hess d_q\le\Lambda g
		\qquad \mathfrak m\text{-a.e.\ on }B_R(x),
		\]
		and $\|d_q-d_q(x)\|_{C^{1,1}(B_R(x))}\le\Lambda$.
	\end{theorem}
	
	\begin{proof}
		Since every geodesic segment extends to a line, the cut locus is empty. By \cite[Definition~2.24 and Theorem~3.35]{HondaZhang2026StructureI}, we can find $R=R(K,N)>0$ and points $a_1,\ldots,a_n\notin B_{2R}(x)$ such that $z=(d_{a_1},\ldots,d_{a_n})$ defines a uniformly bi-Lipschitz distance chart on $B_R(x)$.
		
		Write $\mathfrak m=\theta\,\mathcal H^n$, where $\log\theta$ is $C(K,N)$-Lipschitz along every unit-speed line by \cite[Proposition~6.8 and Corollary~6.10]{kapovitch2022structure}. Now fix $q\notin B_{2R}(x)$. It follows from \cite[Proposition~3.31]{HondaZhang2026StructureI} that $d_q\in D_{\mathrm{loc}}(\Delta_{\mathfrak m},M\setminus\{q\})$. Since $d_q\ge R$ on $B_R(x)$, combining the Laplacian comparison with \cite[Proposition~2.35]{HondaZhang2026StructureI} yields
		\[
		\operatorname{tr}_g\Hess d_q
		=\Delta_{\mathfrak m}d_q-\langle\nabla\log\theta,\nabla d_q\rangle
		\le C(K,N,R)
		\]
		$\mathfrak m$-a.e.\ on $B_R(x)$, with a constant independent of $q$. Because $d_q$ is convex, $\Hess d_q\ge 0$, and this trace bound immediately implies
		\begin{align}\label{eq:hess-bound}
			0\le\Hess d_q\le \Lambda(K,N)g \qquad \mathfrak m\text{-a.e.\ on } B_R(x).
		\end{align}
		
		Applying \eqref{eq:coordinate-hessian} to each coordinate function $z^k=d_{a_k}$ gives $\Gamma^k_{ij}=-(\Hess z^k)_{ij}$. By \eqref{eq:hess-bound}, the Christoffel symbols are uniformly bounded, $|\Gamma^k_{ij}|\le C(K,N)$, which implies that the metric coefficients $g_{ij}$ are uniformly Lipschitz. Finally, since $d_q$ is $1$-Lipschitz, applying \eqref{eq:coordinate-hessian} once more to $d_q$ yields the desired uniform $C^{1,1}$ bound on $d_q-d_q(x)$ for all $q\notin B_{2R}(x)$.
	\end{proof}
	
	To analyze the displacement function $d_f(x)=d(x,f(x))$, we also need the $C^{1,1}$ regularity of isometries and of the distance function off the diagonal.
	
	\begin{lemma}\label{lem:isometry-c1-distance-coordinates}
		Let $(M,d,\mathfrak m)$ be an $\RCD(K,N)\cap\CBA(k)$ manifold and $f$ an isometry of $(M,d)$. Then $f$ is a $C^{1,1}$ diffeomorphism. If, in addition, $M$ is $\CAT(0)$, then $d$ is locally $C^{1,1}$ off the diagonal in product distance charts, and $d_f$ is locally $C^{1,1}$ whenever $f$ has no fixed points.
	\end{lemma}
	
	\begin{proof}
		Fix $x\in M$ and choose distance charts $\phi$ at $x$ and $\psi=(d_{a_1},\ldots,d_{a_n})$ at $f(x)$. Since $d_{a_i}\circ f=d_{f^{-1}(a_i)}$, the map $\psi\circ f$ is also a distance chart at $x$. The change of coordinates $\psi\circ f\circ\phi^{-1}$ and its inverse are therefore $C^{1,1}$. Thus, $f$ is a $C^{1,1}$ diffeomorphism.
		
		Now suppose $M$ is $\CAT(0)$. Fix two distinct points in $M$ and choose sufficiently small distance-coordinate neighborhoods $U$ and $V$ around them. For each $(y,z)\in U\times V$, let $m$ be the midpoint of $[y,z]$, and extend $[z,y]$ past $y$ to a point $a$ with $d(a,y)=d(y,z)$. By the triangle inequality, for all $(u,v)\in U\times V$ we have
		\begin{equation}\label{eq:joint-distance-bounds}
			d(a,v)-d(a,u)\le d(u,v)\le d(u,m)+d(m,v),
		\end{equation}
		with equality at $(u,v)=(y,z)$. In the product coordinates induced by the distance charts on $U$ and $V$, both sides of \eqref{eq:joint-distance-bounds} are $C^{1,1}$ functions of $(u,v)$, with $C^{1,1}$ bounds independent of $(y,z)$ by the estimates in the proof of Theorem~\ref{thm:uniform-distance-coordinate-control}. It follows that $d$ is both semiconvex and semiconcave in these coordinates, and hence locally $C^{1,1}$ on $\{(u,v)\in M\times M : u\ne v\}$. In particular, if $f$ has no fixed points, then $d_f=d\circ(\mathrm{id},f)$ is locally $C^{1,1}$.
	\end{proof}
	
	The same regularity holds for totally geodesic isometric immersions.
	
	\begin{proposition}\label{prop:totally-geodesic-immersion-regularity}
		Let $(P^m,h)$ be a smooth Riemannian manifold, and let $M$ be an
		$\RCD(K,N)\cap\CBA(0)$ manifold with induced Riemannian metric $g$.
		If $f\colon (P,h)\to M$ is a totally geodesic isometric immersion,
		then $f$ is locally $C^{1,1}$ in distance charts on $M$ and
		$f^*g=h$ on $P$.
	\end{proposition}
	
	\begin{proof}
		Fix $p\in P$. On a small neighborhood $U$ of $p$, we can lift $f$ to
		an isometric embedding $F\colon U\to\widetilde M$. Choose points
		$a_1,\ldots,a_m\in U$ so that the gradients of $r_i=d_h(a_i,\cdot)$
		form a smooth frame near $p$, and let $\rho_i$ be the distance
		function to $F(a_i)$ in $\widetilde M$. By
		Lemma~\ref{lem:isometry-c1-distance-coordinates} and the local
		Lipschitz regularity of $g$, each $\nabla\rho_i$ is locally
		Lipschitz near $F(p)$. Since $\rho_i$ is $C^1$ and $1$-Lipschitz,
		we have $|\nabla\rho_i|_g\le 1$ near $F(p)$.
		
		At any point $x$ where $F$ is differentiable, $dF_x$ preserves
		lengths, and differentiating $\rho_i\circ F=r_i$ gives
		$d\rho_i(dF_x(\nabla r_i(x)))=1$. Consequently,
		\[
		dF_x(\nabla r_i(x))=\nabla\rho_i(F(x))
		\qquad\text{for almost every }x\text{ near }p.
		\]
		Since the vector fields $\nabla r_i$ form a smooth frame, this shows
		that the weak first derivatives of $F$ admit locally Lipschitz
		representatives. It follows that $f$ is locally $C^{1,1}$, and
		$f^*g=h$ holds everywhere by continuity.
	\end{proof}

	\subsection{Simplicial Volume of Compact and Non-Compact Manifolds}
	\label{subsec:simplicial_volume}
	
	We use relative simplicial volume for compact manifolds with boundary and locally finite simplicial volume for non-compact manifolds without boundary. When a metric is specified, we also consider Lipschitz simplicial volume. For background, see \cite{gromov1982volume,Loeh2007l1Homology}.
	
	Throughout our discussion of simplicial volume, we use real coefficients. Let $X$ be a topological space and let $A \subset X$ be a subspace. For a relative singular chain $c = \sum_i a_i \sigma_i \in C_*(X,A;\mathbb{R})$, its $\ell^1$-norm is defined by
	\[
	\|c\|_1 := \sum_i |a_i|.
	\]
	This induces an $\ell^1$-seminorm (called Gromov norm) on the relative homology $H_*(X,A;\mathbb{R})$ given by
	\[
	\|\alpha\| := \inf \left\{ \|c\|_1 \;\middle|\; c \in C_*(X, A; \mathbb{R}), \, [c] = \alpha \right\}.
	\]
	
	\begin{definition}[Simplicial Volume]
		We use the following conventions.
		\begin{enumerate}
			\item Let $M$ be a compact oriented $n$-manifold with boundary $\partial M$. The \emph{relative simplicial volume} of $(M,\partial M)$ is the $\ell^1$-seminorm of the relative fundamental class $[M, \partial M] \in H_n(M, \partial M; \mathbb{R}) \cong \R$:
			\[
			\|M, \partial M\| := \|[M, \partial M]\|.
			\]
			If $\partial M = \varnothing$, we write $\|M\|$ for the simplicial volume of the closed manifold.
			\item Let $M$ be a non-compact oriented $n$-manifold without boundary. A \emph{locally finite singular chain} on $M$ is a sum $\sum_i a_i\sigma_i$ such that each compact subset of $M$ meets only finitely many simplices $\sigma_i$ with $a_i\ne 0$. Write $C_*^{\mathrm{lf}}(M;\mathbb{R})$ for the resulting chain complex. The \emph{simplicial volume} of $M$ is the $\ell^1$-seminorm of its locally finite fundamental class $[M]\in H_n^{\mathrm{lf}}(M;\mathbb{R}) \cong \R$:
			\[
			\|M\| := \|[M]\| = \inf \left\{ \|c\|_1 \;\middle|\; c \in C_n^{\mathrm{lf}}(M; \mathbb{R}), \, [c] = [M] \right\} \in [0, \infty].
			\]
		\end{enumerate}
	\end{definition}
	
	For nonorientable $M$, we follow Gromov \cite[Section~0.2]{gromov1982volume} and set $\|M\|:=\tfrac12\|\widehat M\|$, where $\widehat M$ is its orientation double cover. The same convention applies to relative simplicial volume using the pair $(\widehat M,\partial\widehat M)$.
	
	We recall the following basic properties of simplicial volume \cite{gromov1982volume,Loeh2007l1Homology}.
	
	\begin{proposition}\label{prop:simplicial_volume_properties}
		Let $M$ and $N$ be oriented $n$-manifolds.
		\begin{enumerate}
			\item \textbf{Compact case.} If $M$ and $N$ are compact and $f \colon (M,\partial M) \to (N,\partial N)$ is a continuous map, then
			\[
			\|M,\partial M\| \ge |\deg(f)| \cdot \|N,\partial N\|.
			\]
			In particular, relative simplicial volume is invariant under homotopy equivalences of pairs.
			
			\item \textbf{Non-compact case.} If $M$ and $N$ are open and $f \colon M \to N$ is a proper continuous map, then
			\[
			\|M\| \ge |\deg(f)| \cdot \|N\|.
			\]
			In particular, simplicial volume is invariant under proper homotopy equivalences.
		\end{enumerate}
	\end{proposition}
	
	The following theorem of Gromov bounds simplicial volume from above in terms of Riemannian volume.
	\begin{theorem}[Gromov, \cite{gromov1982volume}]\label{thm:gromov_ricci_bound}
		Let $M$ be a complete Riemannian $n$-manifold with $n\geq2$ and $\Ric_M\geq -(n-1)$. Then
		\[
		\|M\| \leq n! (n - 1)^n \vol(M).
		\]
		In particular, for any smooth $n$-manifold $M$ with $n\ge 2$,
		$\|M\|\leq n!(n-1)^n\operatorname{Minvol}(M)$.
	\end{theorem}

	Under two-sided sectional curvature bounds, Gromov's injectivity radius estimate
	involves only the volume of the thick part.

	\begin{theorem}[Gromov, {\cite{gromov1982volume}}]\label{thm:gromov-thick-part}
		For every $n\ge2$ there are constants $C_n,\varepsilon_n>0$ such that every
		complete Riemannian $n$-manifold $(M,h)$ with $|\sec_h|\le1$ satisfies
		\[
		\|M\|\le C_n\,\vol_h\bigl(\{x\in M:\inj_h(x)\ge\varepsilon_n\}\bigr).
		\]
	\end{theorem}

	\begin{corollary}\label{cor:simplicial-volume-thick-part}
		Let $M$ be an $n$-dimensional $\RCD(K,N)\cap\CBA(k)$ manifold with $n\ge2$.
		Then there are constants $C=C(K,N,k)>0$ and $\delta=\delta(K,N,k)>0$ such that
		\[
		\|M\|\le C\,\vol\bigl(M(\delta)\bigr).
		\]
	\end{corollary}

	\begin{proof}
		By Theorem~\ref{smoothing thm}, after rescaling we obtain a complete smooth metric
		$h$ with $|\sec_h|\le1$ and $L^{-2}g\le h\le L^2g$ for some $L=L(K,N,k)\ge1$.
		We claim that for every $x\in M$,
		\begin{equation}\label{eq:inj-comparison}
			\inj_M(x)\ge\min\left\{\frac{\inj_h(x)}{L},\frac{\pi_k}{L^2}\right\}.
		\end{equation}
		Let $\gamma\colon[0,1]\to M$ be a constant-speed $g$-geodesic from $x$ to $y$ of length $\ell$ less than the right-hand side of \eqref{eq:inj-comparison}. For each $s\in[0,1]$, replace $\gamma|_{[0,s]}$ by the unique minimizing $h$-geodesic from $x$ to $\gamma(s)$. Since $d_h(x,\gamma(s))\le Ls\ell<\inj_h(x)$, this defines a homotopy relative to the endpoints from $\gamma$ to the unique minimizing $h$-geodesic joining $x$ to $y$. Each curve in the homotopy has $g$-length at most $L^2s\ell+(1-s)\ell\le L^2\ell<\pi_k$. Consequently, any two minimizing $g$-geodesics from $x$ to $y$ are homotopic with fixed endpoints through curves of $g$-length less than $\pi_k$. By \cite[Lemma~6.5]{ballmann2004geometry}, they must coincide, proving \eqref{eq:inj-comparison}.
		
		Set $\delta=\min\{\varepsilon_n/L,\pi_k/L^2\}$, where $\varepsilon_n$ is the constant from Theorem~\ref{thm:gromov-thick-part}. By \eqref{eq:inj-comparison}, we have $\{\inj_h\ge\varepsilon_n\}\subseteq M(\delta)$, so applying Theorem~\ref{thm:gromov-thick-part} to $(M,h)$ yields
		\[
		\|M\|\le C_n\,\vol_h\bigl(M(\delta)\bigr)\le C_n L^n\,\vol\bigl(M(\delta)\bigr).
		\]
		Because $2\le n\le N$, both constants can be chosen uniformly in $n$.
	\end{proof}

	To relate simplicial volume to metric geometry, one restricts to singular simplices with controlled Lipschitz constants. Let $\Delta^k$ denote the standard Euclidean $k$-simplex, and let $X$ be a metric space. A singular simplex $\sigma\colon \Delta^k\to X$ is called \emph{Lipschitz} if it is a Lipschitz map, and we denote its Lipschitz constant by $\Lip(\sigma)$.
	
	\begin{definition}[Lipschitz simplicial volume]
		Let $M$ be an oriented metric $n$-manifold. For a locally finite chain $c=\sum_i a_i\sigma_i$, set
		\[
		\Lip(c):=\sup_i \Lip(\sigma_i).
		\]
		The \emph{Lipschitz simplicial volume} of $M$ is
		\[
		\|M\|_{\mathrm{Lip}}
		:=
		\inf\left\{
		\|c\|_1 \;\middle|\;
		\begin{array}{l}
			c=\sum_i a_i\sigma_i\in C_n^{\mathrm{lf}}(M;\mathbb R)
			\text{ is a cycle representing } [M],\\
			\text{each } \sigma_i \text{ is Lipschitz and } \Lip(c)<\infty
		\end{array}
		\right\}.
		\]
		If $M$ is nonorientable, we set $\|M\|_{\mathrm{Lip}}:=\frac12\|\widehat M\|_{\mathrm{Lip}}$,
		where $\widehat M$ is the orientation double cover equipped with the lifted metric.
	\end{definition}
	When the metric is specified explicitly, we also write
	$\|(M,d)\|_{\mathrm{Lip}}$ or $\|(M,g)\|_{\mathrm{Lip}}$. By definition, $\|M\| \le \|M\|_{\mathrm{Lip}}$.
	
	\begin{proposition}[Properties of Lipschitz simplicial volume, \cite{loehsauer2009degree}]
		\label{prop:lipschitz_properties}
		Let $(M,g)$ be an oriented Riemannian $n$-manifold. Then the following holds:
		\begin{enumerate}
			\item If $M$ is compact, then
			$\|M\| = \|M\|_{\mathrm{Lip}}$.
			
			\item If $(M,g)$ has infinite Riemannian volume, then
			$\|M\|_{\mathrm{Lip}}=\infty$.
			
			\item If $f \colon (N,g_N) \to (M,g_M)$ is a proper Lipschitz map of oriented Riemannian $n$-manifolds, then
			\[
			\|N\|_{\mathrm{Lip}} \ge |\deg(f)| \cdot \|M\|_{\mathrm{Lip}}.
			\]
		\end{enumerate}
	\end{proposition}
	
	The Lipschitz analogue of Theorem~\ref{thm:gromov_ricci_bound} is implicit in the seminal work of Gromov \cite{gromov1982volume}, as explicitly formalized by L\"oh and Sauer \cite[Theorem 1.8]{loehsauer2009degree}.
	
	\begin{theorem}\label{thm:gromov_lip}
		For every $n \geq 1$, there exists a constant $C(n) > 0$ such that every complete $n$-dimensional Riemannian manifold $M$ with $|\sec_M| \leq 1$ satisfies
		\[
		\|M\|_{\mathrm{Lip}} \leq C(n) \vol(M).
		\]
	\end{theorem}
	
	The following theorem of Kim and Kuessner identifies a useful class of tame manifolds for which the ordinary, relative, and Lipschitz simplicial volumes agree \cite{KimKuessner2015}.
	
	\begin{theorem}\label{thm:amenable boundary}
		Let $V$ be an oriented compact $n$-manifold with $n\ge 2$, and let $M=\operatorname{int}(V)$. If the fundamental group of each connected component of $\partial V$ is amenable, then
		\[
		\|V,\partial V\|=\|M\|.
		\]
		If, in addition, $M$ is equipped with a Riemannian metric $g_M$ such that $\|M\|_{\mathrm{Lip}}<\infty$, then
		\[
		\|V,\partial V\|=\|M\|=\|(M,g_M)\|_{\mathrm{Lip}}.
		\]
	\end{theorem}

	\section{Betti Numbers and Finite Topological Type}\label{sec:proof1.2}
	
	In this section we prove Theorems~\ref{main thm-betti halfstrip},
	\ref{thm:finite-topological-type}, and~\ref{thm:end-count} on Betti numbers,
	finite topological type, and the number of ends. When $\inj(M)\to0$, the Betti number bound has a sharper form in terms of essential volume.
	
	Let $M$ be a complete, geodesically complete $\CBA(0)$ $n$-manifold without boundary and let $\varepsilon>0$. Following \cite[Section~10]{MR0823981}, we define the \emph{$\varepsilon$-essential volume} of $M$ by
	\[
	\varepsilon\text{-}\operatorname{essvol}(M)
	:=\sup\bigl\{|P|: P\subset M(\varepsilon)\text{ is }2\varepsilon\text{-separated}\bigr\}.
	\]
	This number is finite if $M(\varepsilon)$ is compact. For each such set $P$, the open $\varepsilon$-balls centered at its points are disjoint. By \cite[Theorem~1.1]{lytchak2019geodesically} and Theorem~\ref{volumecompare}, each ball has $\mathcal H^n$-measure at least $\omega_0^n(\varepsilon)=\omega_n\varepsilon^n$, where $\omega_n$ is the volume of the Euclidean unit $n$-ball. Hence
	\begin{equation}\label{eq:essvol}
		\varepsilon\text{-}\operatorname{essvol}(M)\le\frac{\mathcal H^n(M)}{\omega_n\varepsilon^n}.
	\end{equation}
	Moreover, one can easily check that the essential volumes at different scales satisfy
	\begin{equation}\label{eq:essvol-scale}
		\lfloor t/s\rfloor\, t\text{-}\operatorname{essvol}(M)
		\le s\text{-}\operatorname{essvol}(M),\qquad 0<s<t.
	\end{equation}
	
	For the rest of this section, let $M=X/\Gamma$ be an $n$-dimensional $\RCD(K,N)\cap\CBA(0)$ manifold, $n\ge2$, with universal covering map $\pi:X\to M$. The space $X$ is geodesically complete and $\CAT(0)$, and $\Gamma$ acts freely and properly on $X$. In particular, $\Gamma$ is torsion free by \cite[Corollary II.2.8]{bridson2013metric}.

	\subsection{The Betti Number Bound}\label{subsec:negative-betti}

	Throughout this subsection we assume that $X$ contains no flat plane.
	We begin with two lemmas on virtually nilpotent subgroups of $\Gamma$. We say that two hyperbolic elements $\alpha, h \in \Gamma$ are \emph{equivalent} if $\alpha^i = h^j$ for some nonzero integers $i, j$.
	
	\begin{lemma}\label{lem:short-group-plane}
		Let $G \le \Gamma$ be a nontrivial, finitely generated, virtually nilpotent subgroup. Then:
		\begin{enumerate}[(1)]
			\item Any two hyperbolic elements of $G$ are equivalent.
			\item Unless $G$ is generated by a single hyperbolic element, $G$ contains a parabolic element whose $G$-conjugacy class is finite and consists of pairwise commuting elements.
		\end{enumerate}
	\end{lemma}
	
	\begin{proof}
		Let $L$ be a normal nilpotent subgroup of finite index in $G$. If $G$ contains a hyperbolic element, some positive
		power of it lies in $L$. By \cite[Lemma~7.4]{MR0823981}, there is a hyperbolic element $\beta\in Z(L)$. For any hyperbolic
		$\alpha\in G$, take $k\ge1$ with $\alpha^k\in L$. Then $\langle \beta,\alpha^k\rangle$ is a free abelian group. By the flat torus theorem
		(Proposition~\ref{prop:rank-two-flat-torus}), $\langle \beta,\alpha^k\rangle$ is infinite cyclic, since $X$ contains no flat plane. Thus $\alpha$ is equivalent to $\beta$, which proves (1).
		
		If $L$ contains no parabolic element, then $L$ is abelian by \cite[Lemma~7.4]{MR0823981} and infinite cyclic by (1).
		In this case $G$ is torsion free and virtually cyclic, hence infinite cyclic, and its generator is hyperbolic. In the
		remaining case, the center $Z(L)$ contains a parabolic element $\gamma$ by \cite[Section~7.6]{MR0823981}. The conjugacy class of $\gamma$ in $G$ is finite and lies in $Z(L)$, since $L$ is a normal subgroup of finite index in $G$. This proves (2).
	\end{proof}
	
	\begin{lemma}\label{lem:strict-displacement-projection}
		Let $G \le \Gamma$ be a finitely generated virtually nilpotent subgroup, and suppose there is a nontrivial element $\beta \in G$ such that $x \in X \setminus \Min(\beta)$. Then there exist an element $\gamma \in G$ and a nonempty closed convex $G$-invariant subset $C \subset X$ such that
		\[
		d_\gamma(\operatorname{Pr}_C x) < d_\gamma(x).
		\]
	\end{lemma}
	
	\begin{proof}
		If $G = \langle\alpha\rangle$ for a hyperbolic element $\alpha$, take $\gamma = \beta$ and let $C$ be an axis of $\alpha$. Since $\beta$ is a nonzero power of $\alpha$, it is also hyperbolic with axis $C$, so
		$d_\beta(\operatorname{Pr}_C x) = \ell(\beta) < d_\beta(x)$.
		
		Otherwise, by Lemma~\ref{lem:short-group-plane}(2), there is a parabolic element $\gamma\in G$ whose conjugacy class $\mathcal O$ in $G$ is finite and consists of pairwise commuting elements. Choose $t$ with $\ell(\gamma)<t<d_\gamma(x)$ and set
		\[
		C=\bigcap_{h\in\mathcal O}\{d_h\le t\}.
		\]
		Each sublevel set $\{d_h\le t\}$ is closed, convex, and nonempty (since $\ell(h)=\ell(\gamma)<t$), so $C$ is closed and convex. To see that $C$ is nonempty, observe that any two elements $h_1,h_2\in\mathcal O$ commute, so projecting onto $\{d_{h_1}\le t\}$ does not increase $d_{h_2}$ by Proposition~\ref{prop:convex-projection}. Successively projecting any point onto the finitely many sets $\{d_h\le t\}$ therefore yields a point in $C$. Moreover, $G$ permutes these sublevel sets and hence preserves $C$. Finally, since $\gamma\in\mathcal O$, we have $C\subset\{d_\gamma\le t\}$, and thus $d_\gamma(\operatorname{Pr}_C x)\le t<d_\gamma(x)$.
	\end{proof}
		
	Let $\mu=\mu(K,N)$ be the Margulis constant from Theorem~\ref{margulislem}, and set $\lambda=\mu/8$ and $\eta=\mu/2$. Define
	\[
	\mathcal G_\lambda=\{\alpha\in\Gamma:\alpha\text{ is hyperbolic},\ \ell(\alpha)\le\lambda\},\qquad
	\widetilde Z=\bigcup_{\alpha\in\mathcal G_\lambda}\Min(\alpha),\qquad
	Z=\widetilde Z/\Gamma.
	\]
	In Gromov's negatively curved setting \cite[Section~10]{MR0823981}, each $\Min(\alpha)$ is a single axis, so $Z$ is the union of closed geodesics of length at most $\lambda$. In our setting, however, $\Min(\alpha)$ may have a nontrivial transverse factor. 
	
	Note that the family $\{\Min(\alpha) : \alpha\in\mathcal G_\lambda\}$ is locally finite: if $\Min(\alpha)\cap B_R(x)\ne\varnothing$, then $d_\alpha(x)\le\lambda+2R$, which holds for only finitely many $\alpha\in\Gamma$. In particular, $\widetilde Z$ and $Z$ are closed.
	
	Throughout this section, homology is taken with coefficients in a fixed field $\mathbb{F}$ unless stated otherwise. We write
	$\operatorname{rank}H_*(B,A)=\sum_q\dim_{\mathbb F}H_q(B,A;\mathbb F)$. Consider the exact sequence
	\begin{align}\label{eq:short-minset-exact-sequence}
		H_*(M\setminus Z)\xrightarrow{i_*}H_*(M)\longrightarrow H_*(M,M\setminus Z).
	\end{align}
	Here $\operatorname{rank}i_*=\sum_q\dim_{\mathbb F}\operatorname{Im}i_{*,q}$. By \eqref{eq:short-minset-exact-sequence}, the total Betti number of $M$ is at most $\operatorname{rank}i_*+\operatorname{rank}H_*(M,M\setminus Z)$.

	To estimate $\operatorname{rank}i_*$, we follow Gromov's idea in \cite[proof of Theorem~10.5]{MR0823981} and deform $M\setminus Z$ into the thick part $M(\lambda/2)$ using a Morse-type function. Since we only assume that $X$ contains no flat plane, we modify Gromov's construction to also include the displacements of products of short elements, thereby ruling out critical points in the thin part of $M\setminus Z$.
	
	\begin{theorem}\label{lem:short-minset-deformation}
		If $\inj(M)\to0$, then
		\(
		\operatorname{Im} i_*\subseteq
		\operatorname{Im}\bigl(H_*(M(\lambda/2))\to H_*(M)\bigr).
		\)
	\end{theorem}
	\begin{proof}
		Let $\Lambda=\{s\in\Gamma\setminus\{1\}:\ell(s)\le\lambda\}$. Choose $\chi\in C^\infty((0,\infty))$ with $\chi'\le0$ and
		\[
		\chi(t)=1\quad(0<t\le\lambda),\qquad
		\chi(t)>0\quad(\lambda<t<\eta),\qquad
		\chi(t)=0\quad(t\ge\eta).
		\]
		On $X\setminus\widetilde Z$, put $w_s=\chi(d_s)/(d_s-\ell(s))$ for $s\in\Lambda$, and define
		\begin{equation}\label{eq:short-minset-potential}
			F=\sum_{j\ge1}\frac{1}{j!}\sum_{(s_1,\ldots,s_j)\in\Lambda^j}
			w_{s_1}\cdots w_{s_j}\,e^{-d_{s_1\cdots s_j}}.
		\end{equation}
		Each summand in \eqref{eq:short-minset-potential} is locally $C^{1,1}$ by Lemma~\ref{lem:isometry-c1-distance-coordinates}. On any compact subset, only finitely many $w_s$ occur, and the $C^1$ norms of $e^{-d_g}$ are bounded uniformly over all $g\in\Gamma$.
		Thus \eqref{eq:short-minset-potential} converges locally in $C^1$. Notice that $F$ is $\Gamma$-invariant. It descends to a function $f$ on $M\setminus Z$ with $F=f\circ\pi$.
		
		If $s\in\Gamma\setminus\{1\}$ satisfies $d_s(x)\le\lambda$, from \eqref{eq:short-minset-potential} we have
		\begin{equation}\label{eq:short-minset-lower-bound}
			F(x)\ge\frac{e^{-d_s(x)}}{d_s(x)-\ell(s)}
			\ge\frac{e^{-d_s(x)}}{d_s(x)}\ge\frac{e^{-\lambda}}{\lambda}.
		\end{equation}
		Choose $0<\delta<e^{-\lambda}/\lambda$. It follows that $\{f\le\delta\}\subset M(\lambda/2)$. Since $2\inj(\pi x)=\min_{s\in\Gamma\setminus\{1\}}d_s(x)$,
		\eqref{eq:short-minset-lower-bound} also shows that $f(\pi x)\to\infty$ as $\inj(\pi x)\to0$. If $x$ approaches a point of $\Min(\alpha)$ for $\alpha\in\mathcal G_\lambda$, the term
		$w_\alpha e^{-d_\alpha}$ tends to infinity. Since $\inj(M)\to0$, the sublevels of $f$ are compact in $M\setminus Z$.
		
		\begin{claim}
			If $x\in X\setminus\widetilde Z$ and $F(x)>0$, then $dF_x\ne0$.
		\end{claim}
		
		\begin{proof}[Proof of the claim]
			Suppose $x\in X\setminus\widetilde Z$ satisfies $F(x)>0$, and put
			\[
			S_x=\{s\in\Lambda:d_s(x)<\eta\}=\{s\in\Lambda:w_s(x)>0\}.
			\]
			By \eqref{eq:short-minset-potential}, $S_x$ is nonempty. Put $G=\langle S_x\rangle$.
			Theorem~\ref{margulislem} implies that $G$ is virtually nilpotent. Since
			$x\notin\widetilde Z$, we have $d_s(x)>\ell(s)$ for every $s\in S_x$. Let $C$ and $\gamma$ be as in
			Lemma~\ref{lem:strict-displacement-projection}, and let $c:[0,1]\to X$ be the constant-speed geodesic from $x$ to
			$\operatorname{Pr}_C x$. By Proposition~\ref{prop:convex-projection} and convexity of $d_g\circ c$
			on $[0,1]$,
			\[
			(d_g\circ c)'(0+)\le d_g(\operatorname{Pr}_C x)-d_g(x)\le0
			\qquad(g\in G).
			\]
			Moreover, $(d_\gamma\circ c)'(0+)<0$.
			
			For any $s\in S_x$ and $g\in G$, it follows that $(w_s\circ c)'(0+)\ge0$ and $(e^{-d_g}\circ c)'(0+)\ge0$. Since $S_x$ is symmetric, we may write
			$\gamma=s_1\cdots s_j$ with $s_i\in S_x$. As $w_{s_i}(x)>0$ and $(d_\gamma\circ c)'(0+)<0$, we have $(e^{-d_\gamma}\circ c)'(0+)>0$, so \eqref{eq:short-minset-potential} gives
			\[
			(F\circ c)'(0+)\ge
			\frac{1}{j!}\Bigl(\prod_{i=1}^j w_{s_i}(x)\Bigr)(e^{-d_\gamma}\circ c)'(0+)>0.
			\]
			Because $c$ is Lipschitz in distance charts, it follows that $dF_x\ne0$.
		\end{proof}
		By the claim, $df\ne0$ on $D:=\{p\in M\setminus Z:f(p)\ge\delta\}$. We can pick a smooth vector field $V$ on $M\setminus Z$ such that $df(V)<0$ on $D$.
		Let $\Phi_t$ be the flow of $V$. For $f(p)>\delta$, define
		\[
		\tau(p)=\inf\{t\ge0:f(\Phi_t(p))\le\delta\},
		\]
		and set $\tau(p)=0$ for $f(p)\le\delta$.
		Whenever $f(p)>\delta$, the trajectory starting at $p$ hits $\{f=\delta\}$ in finite time because $-df(V)$ is bounded away from zero on the compact set $\{\delta\le f\le f(p)\}$.
		The flow crosses $\{f=\delta\}$ transversely, so $\tau$ is continuous.
		Thus the homotopy $H(p,s)=\Phi_{s\tau(p)}(p)$, $0\le s\le1$, is a deformation retraction of $M\setminus Z$ onto $\{f\le\delta\}$, which lies in $M(\lambda/2)$. Thus, $\operatorname{Im} i_*\subseteq\operatorname{Im}\bigl(H_*(M(\lambda/2))\to H_*(M)\bigr)$.
	\end{proof}
	
	To bound the rank of $H_*(M,M\setminus Z)$, we begin with a technical lemma.
	
	\begin{lemma}\label{lem:ray-compactification}
		Let $Y$ be an unbounded finite-dimensional proper $\CAT(0)$ space with no line. Then the one-point compactifications $Y^+$ and $(Y\times\R)^+$ are contractible.
	\end{lemma}
	\begin{proof}
		Fix $\xi\in Y(\infty)$ and write $T_t(y)$ for the point at time $t$ on the unit-speed ray $c_{y,\xi}$. We claim that for every compact $K\subset Y$,
		\begin{equation}\label{eq:transverse-ray-escape}
			T_t(Y)\cap K=\varnothing\qquad\text{for all sufficiently large }t.
		\end{equation}
		Otherwise there are $t_i\to\infty$ and $y_i\in Y$ with $T_{t_i}(y_i)\in K$. The shifted rays $s\mapsto T_{t_i+s}(y_i)$ meet $K$ at $s=0$ and are defined on $[-t_i,\infty)$, so there exists a subsequence converging on compact intervals to a line in $Y$, a contradiction.
		
		Since $d(T_t(y),T_s(z))\le d(y,z)+|t-s|$, the map $(y,t)\mapsto T_t(y)$ is a continuous homotopy starting at $T_0=\mathrm{id}_Y$. Define $H \colon Y^+ \times [0,\infty] \longrightarrow Y^+$ by
		\[
		H(y,t) =
		\begin{cases}
			T_t(y), & y \in Y,\ t < \infty,\\
			\infty, & y = \infty \text{ or } t = \infty.
		\end{cases}
		\]
		For finite $t$, continuity of $H$ at $(\infty,t)$ is immediate from $d\bigl(y,T_t(y)\bigr) = t$, while continuity as $t \to \infty$ follows from \eqref{eq:transverse-ray-escape}. Hence $H$ is a homotopy contracting $Y^+$ to $\infty$.
		
		For $t < \infty$, extend the product map $T_t \times \mathrm{id}_{\R}$ to $(Y \times \R)^+$ by fixing the point at infinity. Given any compact subset $K \subset Y \times \R$, applying \eqref{eq:transverse-ray-escape} to the projection of $K$ onto $Y$ shows that
		\(
		(T_t(Y) \times \R) \cap K = \varnothing
		\)
		for all sufficiently large $t$. Thus the homotopy $(T_t \times \mathrm{id}_{\R})_{0 \le t < \infty}$ extends continuously to $t = \infty$, contracting $(Y \times \R)^+$ to its point at infinity.
	\end{proof}
	
	Given a hyperbolic element $\alpha\in\Gamma$, write $\Min(\alpha)=Y_\alpha\times\R$ as in Theorem~\ref{hyperbolic}(2).
	The next lemma shows that whether $Y_\alpha$ is bounded or unbounded depends only on the equivalence class of $\alpha$.
	
	\begin{lemma}\label{lem:transverse-powers}
		For every integer $j\ne0$, $Y_{\alpha^j}$ is bounded if and only if $Y_\alpha$ is bounded.
	\end{lemma}
	\begin{proof}
		Since $\Min(\alpha^{-j})=\Min(\alpha^j)$, we only need to consider the case $j>0$. 
		Write $Y=Y_{\alpha^j}$. After orienting the line factor of $\Min(\alpha^j)=Y\times\R$, we have
		\[
		\alpha(y,r)=(u(y),r+\ell(\alpha)),\qquad u^j=1,\qquad Y_\alpha\cong\Fix_Y(u)
		\]
		for some isometry $u$ of $Y$. Notice that $Y$ is a finite-dimensional proper $\CAT(0)$ space with no line, since a line in $Y$ would give a flat plane in $X$. It suffices to show that if $Y$ is unbounded, then every finite-order isometry $u$ of $Y$ has unbounded fixed point set.
		
		The set $\Fix_Y(u)$ is nonempty by \cite[Corollary~II.2.8(1)]{bridson2013metric}. By Lemma~\ref{lem:ray-compactification}, $Y^+$ is contractible. Extend $u$ to a homeomorphism $u^+$ of $Y^+$ by setting $u^+(\infty)=\infty$.
		Suppose first that $u$ has prime order $p$. By Smith theory \cite[Theorem~III.7.11]{bredonCompact}, $\Fix_{Y^+}(u^+)=\Fix_Y(u)\cup\{\infty\}$ is mod-$p$ acyclic, hence connected.
		If $\Fix_Y(u)$ were bounded, the point $\infty$ would be an isolated point of this set, a contradiction.
		
		We now argue by induction on the order $m$ of $u$. If $m=1$, then $\Fix_Y(u)=Y$. It remains to consider composite $m$. Choose a prime divisor $p$ of $m$ and set $k=m/p$. Then $u^k$ has order $p$, so $C=\Fix_Y(u^k)$ is unbounded.
		The set $C$ is closed and convex in $Y$, and $u$ preserves $C$ because it commutes with $u^k$. Since $(u|_C)^k=\mathrm{id}_C$ and $k<m$, the restriction $u|_C$ has order less than $m$. By induction, its fixed point set $\Fix_C(u|_C)=\Fix_Y(u)$ is unbounded.
	\end{proof}
	
	Suppose the minimum sets of $\alpha_1,\ldots,\alpha_k\in\mathcal G_\lambda$ all contain $x$.
	Then all the $\alpha_i$ lie in $\Gamma_\mu(x)$, which is virtually nilpotent by Theorem~\ref{margulislem}.
	By Lemma~\ref{lem:short-group-plane}(1), these $\alpha_i$ are pairwise equivalent and hence have a common nonzero power $a$.
	The axis of each $\alpha_i$ through $x$ is an axis of $a$. Since $a$ has a unique axis through $x$, all the $\alpha_i$ translate
	the same line. The $\Gamma$-action is free and proper, so restriction to this line identifies $\langle\alpha_1,\ldots,\alpha_k\rangle$ with $\mathbb Z$. Thus $\langle\alpha_1,\ldots,\alpha_k\rangle =\langle u\rangle$ for some hyperbolic $u\in\Gamma$. In particular, all $\alpha_i$ belong to the same equivalence class. Moreover, we have
	\begin{equation}\label{eq:short-minset-intersection}
		\bigcap_{i=1}^k\Min(\alpha_i)=\Min(u).
	\end{equation}
	
	We split $\mathcal G_\lambda$ into two cases according to whether $Y_\alpha$ is bounded:
	\[
	\begin{aligned}
		\mathcal G_\lambda^{\mathrm b}&=\{\alpha\in\mathcal G_\lambda:Y_\alpha\text{ is bounded}\},
		&\qquad \mathcal G_\lambda^\infty&=\{\alpha\in\mathcal G_\lambda:Y_\alpha\text{ is unbounded}\},\\
		\widetilde Z_{\mathrm b}&=\bigcup_{\alpha\in\mathcal G_\lambda^{\mathrm b}}\Min(\alpha),
		&\qquad \widetilde Z_\infty&=\bigcup_{\alpha\in\mathcal G_\lambda^\infty}\Min(\alpha).
	\end{aligned}
	\]
	As shown above, if $\alpha,\beta\in\mathcal G_\lambda$ and $\Min(\alpha)\cap\Min(\beta)\ne\varnothing$, then $\alpha$ and $\beta$ are equivalent. By Lemma~\ref{lem:transverse-powers}, boundedness of the transverse factor only depends on the equivalence class, yielding the disjoint union $\widetilde Z=\widetilde Z_{\mathrm b}\sqcup\widetilde Z_\infty$. Both sets are closed by local finiteness. Also, $\widetilde Z_{\mathrm b}$ and $\widetilde Z_\infty$ are $\Gamma$-invariant, since conjugate elements have the same translation length and isometric minimum sets. Hence $Z_{\mathrm b}:=\pi(\widetilde Z_{\mathrm b})$ and $Z_\infty:=\pi(\widetilde Z_\infty)$ are closed and disjoint in $M$.

	\begin{lemma}\label{lem:short-minset-unbounded}
		$H_*(M,M\setminus Z_\infty)=0$.
	\end{lemma}
	
	\begin{proof}
		For a closed subset $D \subset X$, write $H_q^D = H_q(X, X \setminus D)$. For each nonempty finite subset $J \subset \mathcal{G}_\lambda^\infty$, set
		\[
		E_J = \bigcap_{\alpha \in J} \Min(\alpha),
		\]
		and let $\mathcal{E}$ be the family of nonempty intersections $E_J$. Note that $\mathcal{E}$ is locally finite.
		
		Take any $E = E_J \in \mathcal{E}$. By \eqref{eq:short-minset-intersection}, there is a hyperbolic $u\in\Gamma$ such that $E = \Min(u) = Y_u \times \R$, where every $\alpha \in J$ is a nonzero power of $u$.
		The factor $Y_u$ is unbounded by Lemma~\ref{lem:transverse-powers}, and contains no line (as any line in $Y_u$ would span a flat in $X$). Lemma~\ref{lem:ray-compactification} then implies that the one-point compactification $E^+$ is contractible.
		
		Since $E$ is closed in the orientable $n$-manifold $X$, combining Alexander duality with the one-point compactification identity \cite[Theorem~6.9.10 and Corollary~6.6.12]{spanierAlgebraicTopology} yields
		\[
		H_q^E \cong \check H_c^{\,n-q}(E) \cong \widetilde{\check H}^{\,n-q}(E^+) = 0,
		\]
		where $\check H_c^*$ and $\widetilde{\check H}^*$ denote compactly supported and reduced \v Cech cohomology, respectively.
		
		We now pass to the union $\widetilde{Z}_\infty = \bigcup_{E \in \mathcal{E}} E$. Notice that $\mathcal{E}$ is closed under nonempty finite intersections because $E_J \cap E_K = E_{J \cup K}$; applying the Mayer--Vietoris sequence to the open complements and arguing by induction then gives $H_*^{E_1 \cup \cdots \cup E_k} = 0$ for any $E_1, \ldots, E_k \in \mathcal{E}$.
		
		For a subfamily $\mathcal{F} \subseteq \mathcal{E}$, set $D = \bigcup_{E \in \mathcal{F}} E$. We prove that $H_q^D = 0$ by downward induction on $q$, simultaneously for all $\mathcal{F} \subseteq \mathcal{E}$. For $q > n+1$, this follows immediately from $H_q(X) = H_{q-1}(X \setminus D) = 0$.
		
		Choose a finite singular chain $z\in C_q(X;\mathbb F)$ representing a given class in $H_q^D$. Its support is the union of the images of its simplices with nonzero coefficient. Since this support is compact and $\mathcal{F}$ is locally finite, the collection
		\[
		\mathcal{F}_z = \{E \in \mathcal{F} : E \cap \operatorname{supp}(z) \neq \varnothing\}
		\]
		is finite. Define $A = \bigcup_{E \in \mathcal{F}_z} E$ and $B = \bigcup_{E \in \mathcal{F} \setminus \mathcal{F}_z} E$. Because $A \cap B$ is again a union of elements of $\mathcal{E}$, the induction hypothesis gives $H_{q+1}^{A \cap B} = 0$, and the Mayer--Vietoris sequence yields an injection
		\[
		H_q^D \hookrightarrow H_q^A \oplus H_q^B.
		\]
		Under this map, the image of $[z]$ vanishes: we have $H_q^A = 0$ by the finite-union case, while $\operatorname{supp}(z) \cap B = \varnothing$ implies that the image of $[z]$ in $H_q^B$ is zero. Thus $H_q^D = 0$, and taking $\mathcal{F} = \mathcal{E}$ gives $H_q^{\widetilde{Z}_\infty} = 0$.
		
		Let $U=M\setminus Z_\infty$. The preceding argument also gives $H_*(X,\pi^{-1}(U);\mathbb Z)=0$.
		Thus $\pi^{-1}(U)\hookrightarrow X$ induces an isomorphism on integral homology. In particular, this shows that $\pi^{-1}(U)$, and hence $U$, is path connected.
		By \cite[(1.2)(d)$\Rightarrow$(b)]{hausmannHusemollerAcyclic}, $H_*(M,U;\mathbb F)=0$.
	\end{proof}
	
	To describe $Z_{\mathrm b}$, write $[\alpha]$ for the equivalence class of a hyperbolic element $\alpha\in\Gamma$ and set
	\[
	\mathcal{C}_\lambda = \{[\alpha] : \alpha \in \mathcal{G}_\lambda^{\mathrm{b}}\}.
	\]
	For each equivalence class $C \in \mathcal{C}_\lambda$, we define
	\[
	A_C = \bigcup_{\beta \in C \cap \mathcal{G}_\lambda} \operatorname{Min}(\beta).
	\]
	These sets $A_C$ form a locally finite family of pairwise disjoint closed subsets, so grouping the minimum sets by equivalence class yields the disjoint union
	\[
	\widetilde{Z}_{\mathrm{b}} = \bigsqcup_{C \in \mathcal{C}_\lambda} A_C.
	\]
	Define a left action of $\Gamma$ on $\mathcal C_\lambda$ by $\gamma\cdot[\alpha]=[\gamma\alpha\gamma^{-1}]$. Then $\gamma A_C=A_{\gamma\cdot C}$ for every $C\in\mathcal C_\lambda$. To estimate the rank of $H_*(M,M\setminus Z_{\mathrm b})$, we first bound the number of $\Gamma$-orbits in $\mathcal C_\lambda$.
	
	\begin{lemma}\label{lem:short-minset-marking}
		The stabilizer $\operatorname{Stab}_\Gamma(C)$ is infinite cyclic for every $C\in\mathcal C_\lambda$. Moreover,
		\[\big|\Gamma\backslash\mathcal C_\lambda\big| \le(\mu/6)\text{-}\operatorname{essvol}(M).\]
	\end{lemma}
	\begin{proof}
		Fix an orbit $\mathcal O\in\Gamma\backslash\mathcal C_\lambda$, and pick $\alpha\in\mathcal G_\lambda$ so that its equivalence class $C=[\alpha]$ lies in $\mathcal O$. Let $H=\operatorname{Stab}_\Gamma(C)$. For each $j\ge1$, the normalizer $N_j:=N_\Gamma(\langle\alpha^j\rangle)$ conjugates $\alpha^j$ to $\alpha^{\pm j}$, so it permutes the axes of $\alpha^j$. Since $Y_{\alpha^j}$ is bounded by Lemma~\ref{lem:transverse-powers}, $N_j$ fixes a point of $Y_{\alpha^j}$ by \cite[Corollary~II.2.8(1)]{bridson2013metric}. The corresponding axis $L_j$ is therefore $N_j$-invariant. Because $\alpha\in N_j$ and $N_j$ acts freely and properly on $L_j$, the group $N_j$ is infinite cyclic.
		
		Now take any $\gamma\in H$. Since $\gamma\alpha\gamma^{-1}$ and $\alpha$ are equivalent with the same translation length, we have $\gamma\alpha^j\gamma^{-1}=\alpha^{\pm j}$ for some $j\ge1$. Thus $\gamma$ and $\alpha$ both belong to the cyclic group $N_j$, and hence they commute. Consequently, $\langle\alpha\rangle\le H\le N_1$. Since $N_1$ is infinite cyclic, it follows that $H=\langle v\rangle$ for some element $v$ with axis $L=L_1$.
		
		To construct $p_{\mathcal O}$, take $z\notin L$ and extend the segment $[\operatorname{Pr}_L z,z]$ beyond $z$ to a unit-speed ray $c$ with $c(0)=\operatorname{Pr}_L z$. Since $c$ is perpendicular to $L$ at $c(0)$, we have $d(c(t),L)=t$ for all $t\ge0$.
		Since $\alpha$ is a nonzero power of $v$, Lemma~\ref{lem:transverse-powers}
		implies that $Y_{v^k}$ is bounded for every $k\ne0$. Thus each $\Min(v^k)$ lies within bounded distance of $L$, and $c$ eventually leaves $\Min(v^k)$. It follows that the convex function $t\mapsto d_{v^k}(c(t))$ attains its minimum at $t=0$ and
		is nonconstant, hence $d_{v^k}(c(t))\to\infty$.
		
		For any fixed $R>0$, only finitely many powers $v^k$ can move a point by at most $R$, since $d_{v^k}\ge |k|\ell(v)$. Since the function $t\mapsto\min_{k\ne0}d_{v^k}(c(t))$ tends to infinity and equals $\ell(v)\le\ell(\alpha)<\mu/3$ at $t=0$, we can therefore choose a point $y$ on the ray $c$ and an integer $j\ne0$ such that
		\begin{equation}\label{eq:short-minset-displacement}
			d_{v^j}(y)=\min_{k\ne0}d_{v^k}(y)=\mu/3.
		\end{equation}
		For $\gamma\in\Gamma_\mu(y)$, the elements $v^j$ and $\gamma v^j\gamma^{-1}$ both lie in $\Gamma_\mu(y)$.
		By Lemma~\ref{lem:short-group-plane}(1) they are equivalent, so $\gamma\cdot C=[\gamma v^j\gamma^{-1}]=[v^j]=C$.
		Thus $\Gamma_\mu(y)\le H=\langle v\rangle$. By \eqref{eq:short-minset-displacement}, the point $p_{\mathcal O}=\pi (y)$ has injectivity radius $\mu/6$.
		
		Suppose $d(p_{\mathcal O_1},p_{\mathcal O_2})<\mu/3$, and choose lifts $y_1,y_2\in X$ realizing this distance.
		The corresponding conjugates $u_i$ of the chosen powers satisfy $[u_i]\in\mathcal O_i$ and by \eqref{eq:short-minset-displacement}, $d_{u_i}(y_i)=\mu/3$.
		Thus $u_1,u_2\in\Gamma_\mu(y_1)$, since $d_{u_2}(y_1)\le\mu/3+2d(y_1,y_2)<\mu$.
		Lemma~\ref{lem:short-group-plane}(1) then gives $[u_1]=[u_2]$, hence $\mathcal O_1=\mathcal O_2$.
		Thus by the definition of essential volume,
		$\big|\Gamma\backslash\mathcal C_\lambda\big| \le(\mu/6)\text{-}\operatorname{essvol}(M)$.
	\end{proof}
	
	In particular, $\Gamma\backslash\mathcal C_\lambda$ is finite when $\inj(M)\to0$.
	
	\begin{lemma}\label{lem:short-minset-relative}
		$\operatorname{rank}H_*(M,M\setminus Z)\le 2\big|\Gamma\backslash\mathcal C_\lambda\big|$.
	\end{lemma}
	
	\begin{proof}
		Since $Z_{\mathrm b}$ and $Z_\infty$ are disjoint closed sets, by excision theorem and Lemma~\ref{lem:short-minset-unbounded} we obtain
		\[
		H_q(M,M\setminus Z)\cong H_q(M,M\setminus Z_{\mathrm b})\oplus H_q(M,M\setminus Z_\infty)\cong H_q(M,M\setminus Z_{\mathrm b}).
		\]
		Applying Alexander duality \cite[Chapter~V, Section~9]{bredonSheaf} then gives
		\begin{align}\label{eq:duality-isomorphism}
			H_q(M,M\setminus Z)\cong\check H_c^{\,n-q}(Z_{\mathrm b};\mathcal O_M),
		\end{align}
		where $\mathcal O_M$ denotes the orientation local system of $M$ over $\mathbb F$.
		
		Fix $C\in\mathcal C_\lambda$, let $H=\operatorname{Stab}_\Gamma(C)=\langle v\rangle$, and choose an axis $L$ of $v$ as in Lemma~\ref{lem:short-minset-marking}.
		Every $\alpha\in C\cap\mathcal G_\lambda$ stabilizes $C$, so it has the form $\alpha=v^j$ for some integer $j$ satisfying $0<|j|\ell(v)\le\lambda$.
		As $\ell(v)>0$, only the finitely many integers $j$ with $1\le |j|\le\lambda/\ell(v)$ can occur. Since each $\Min(v^j)$ contains $L$ and has bounded transverse factor by Lemma~\ref{lem:transverse-powers}, the union $A_C$ lies within a bounded distance of $L$.
		
		Since $H$ acts cocompactly on $L$ and $A_C$ is closed in the proper space $X$, the quotient $A_C/H$ is compact. Moreover, $\gamma A_C \cap A_C = \varnothing$ for all $\gamma \notin H$, so we obtain a homeomorphism $A_C/H \to \pi(A_C)$. Take $x \in \Min(v^j)$: by convexity, the segment $[x,\operatorname{Pr}_L x]$ lies in $\Min(v^j)$. Sliding each point $x \in A_C$ along this segment defines a deformation retraction onto $L$. Because $H$ leaves $L$ invariant, this homotopy is $H$-equivariant and therefore descends to a deformation retraction of $\pi(A_C)$ onto the circle $L/H$.
		
		For each orbit $\mathcal O \in \Gamma\backslash\mathcal C_\lambda$, choose a representative $C \in \mathcal O$ and set $K_{\mathcal O} = \pi(A_C)$. Since $Z_{\mathrm b} = \bigsqcup_{\mathcal O} K_{\mathcal O}$ is a locally finite union of compact pieces, the isomorphism~\eqref{eq:duality-isomorphism} yields
		\[
		H_q(M,M\setminus Z) \cong
		\bigoplus_{\mathcal O \in \Gamma\backslash\mathcal C_\lambda}
		\check H^{\,n-q}(K_{\mathcal O}; \mathcal O_M|_{K_{\mathcal O}}).
		\]
		As each $K_{\mathcal O}$ deformation retracts onto a circle, we conclude that $\operatorname{rank} H_*(M,M\setminus Z) \le 2\big|\Gamma\backslash\mathcal C_\lambda\big|$.
	\end{proof}
	
	\begin{theorem}\label{thm:negative-betti}
		Let $(M,d,\mathfrak m)$ be an $n$-dimensional $\RCD(K,N)\cap\CBA(0)$ manifold, $n\ge2$, whose universal cover
		contains no flat plane. If $\inj(M)\to0$, there is a constant $\varepsilon=\varepsilon(K,N)>0$ such that for
		every field $\mathbb F$,
		\[
		\sum_{i=0}^n b_i(M;\mathbb F)\le\varepsilon\text{-}\operatorname{essvol}(M).
		\]
	\end{theorem}
	\begin{proof}
		Put $\tau=\mu/32$ and $r=\mu/512$, and let $\{x_1,\ldots,x_k\}$ be a maximal $r$-separated set in the compact set $M(\tau)$. By maximality, every point of $M(\tau)$ lies within $r$ of some $x_i$.
		
		Let $B_i=B_{3r}(x_i)$ and $U=\bigcup_{i=1}^k B_i$. Since $M(\lambda/2)\subset M(\tau)\subset U$,
		Theorem~\ref{lem:short-minset-deformation} gives
		\[
		\operatorname{Im}i_*\subseteq\operatorname{Im}\bigl(H_*(U)\to H_*(M)\bigr).
		\]
		Since $6r<\inj(x_i)$, each ball $B_i$ is strongly convex by Remark~\ref{rem:strongly-convex-balls}. Hence every nonempty finite intersection of the $B_i$ is contractible.
		
		For fixed $i$, the centers of the balls meeting $B_i$ form an $r$-separated subset of $B_{6r}(x_i)$; Bishop--Gromov comparison thus bounds their number in terms of $K$ and $N$.
		The Mayer--Vietoris argument in the proof of \cite[Lemma~12.12(ii)]{MR0823981} therefore gives
		\[
		\operatorname{rank}i_*\le\operatorname{rank}H_*(U)\le C(K,N)k.
		\]
		
		Since the points $x_i$ are $r$-separated in $M(r/2)$, we have $k\le(r/2)\text{-}\operatorname{essvol}(M)$.
		By the exact sequence of $(M,M\setminus Z)$ and Lemmas~\ref{lem:short-minset-marking} and \ref{lem:short-minset-relative}, we obtain
		\[
		\begin{aligned}
			\operatorname{rank}H_*(M)
			&\le \operatorname{rank}i_*+\operatorname{rank}H_*(M,M\setminus Z)\\
			&\le C(K,N)k+2\big|\Gamma\backslash\mathcal C_\lambda\big|\\
			&\le \bigl(C(K,N)+2\bigr)(r/2)\text{-}\operatorname{essvol}(M).
		\end{aligned}
		\]
		Choose $0<\varepsilon<r/2$ such that
		$\lfloor r/(2\varepsilon)\rfloor\ge C(K,N)+2$. The estimate follows from
		\eqref{eq:essvol-scale} with $s=\varepsilon$ and $t=r/2$.
	\end{proof}
	
	If $\vol(M)<\infty$, we have $\inj(M)\to0$ by Remark~\ref{rk:inj-to-zero}. Theorem~\ref{main thm-betti halfstrip}
	now follows from Theorem~\ref{thm:negative-betti} and \eqref{eq:essvol}. For infinite volume the bound is immediate.
	
	\subsection{Finite Topological Type}\label{subsec:finite-type}
	
	We prove Theorem~\ref{thm:finite-topological-type} following Schroeder's arguments \cite[Appendix~2]{MR0823981}. Assume that $\inj(M)\to0$ and let $\delta>0$ be the lower bound on the intrinsic diameters of totally geodesically immersed flat $2$-tori. It suffices to construct a proper $C^1$ function $f$ on $M$ whose critical points lie in a compact set.
	
	Let $I=I(K,N)$ be the index bound in Theorem~\ref{margulislem}. For this subsection decrease the Margulis constant $\mu$, if necessary, so that $2I\mu<\delta$.
	
	As in \cite[Appendix~2, p.~194]{MR0823981}, the diameter bound implies that for commuting hyperbolic elements $a,b\in\Gamma$,
	\begin{equation*}\tag{*}\label{eq:finite-type-short-translations}
		\max\{\ell(a),\ell(b)\}<\delta\quad\Longrightarrow\quad\langle a,b\rangle\cong\mathbb Z.
	\end{equation*}
	Indeed, if $\langle a,b\rangle\cong\mathbb Z^2$, the invariant plane in Proposition~\ref{prop:rank-two-flat-torus} descends to a totally geodesically immersed flat torus in $M$ of intrinsic diameter at most $(\ell(a)+\ell(b))/2<\delta$.
	
	\begin{lemma}\label{lem:finite-type-short-group}
		Let $x\in X$ and $0<r\le\mu$. If $\Gamma_r(x)$ is nontrivial, then the following hold.
		\begin{enumerate}[(1)]
			\item Any two hyperbolic elements of $\Gamma_r(x)$ of translation length at most $\mu$ are equivalent.
			\item If $\Gamma_r(x)$ contains a parabolic element, then it contains one whose $\Gamma_r(x)$-conjugacy class is finite and consists of pairwise commuting elements.
		\end{enumerate}
	\end{lemma}
	\begin{proof}
		Since $\Gamma_r(x)\le\Gamma_\mu(x)$, Theorem~\ref{margulislem} gives a normal nilpotent subgroup $L$ of $\Gamma_r(x)$ of index $d\le I$. Since $L$ acts freely, its semisimple elements form a subgroup of the center $Z(L)$ by \cite[Lemma~7.4]{MR0823981}. For $u,v$ as in (1), the powers $u^d,v^d$ lie in $L$ and commute. Their translation lengths are at most $\mu d<\delta$, so they generate a cyclic group by \eqref{eq:finite-type-short-translations}. Thus $u$ and $v$ are equivalent, proving (1).
		
		For (2), let $\gamma\in\Gamma_r(x)$ be parabolic. If $L$ is abelian, then $z=\gamma^d$ is a parabolic element of $Z(L)$.
		Otherwise, since $L$ is nilpotent, we can choose $1\ne z\in Z(L)\cap[L,L]$.
		If $z$ were hyperbolic, $L$ would act by translations on the $\R$-factor of $\Min(z)$ by Theorem~\ref{hyperbolic}(3).
		The resulting homomorphism $L\to\R$ would be nonzero on $z$, contradicting $z\in[L,L]$. Thus $z$ is a parabolic element.

		In either case, since $L$ is normal and has index $d$, the conjugacy class of $z$ in $\Gamma_r(x)$ lies in $Z(L)$ and has at most $d$ elements.
	\end{proof}
	
	Following \cite[Appendix~2, p.~199]{MR0823981}, we call a hyperbolic element $\alpha\in\Gamma$ \emph{stable} if
	\[
	\Min(\alpha^j)=\Min(\alpha)\qquad(1\le j\le I).
	\]
	Let $c$ be an axis of $\alpha$. Since all axes of $\alpha$ are parallel, the union $P_c$ of all lines parallel to $c$ is independent of the choice of axis. We denote this set by $P_\alpha$. Since $c$ is also an axis of every nonzero power of $\alpha$, equivalent hyperbolic elements have the same parallel set. In the splitting $P_\alpha=Y\times\R$ of Proposition~\ref{prop:parallel-set-splitting}, $\alpha$ acts by an isometry $u$ on $Y$ and by a translation on $\R$. The axes of $\alpha^j$ are precisely the $\R$-fibers over the fixed points of $u^j$, hence
	\[
	\Min(\alpha^j)=\Fix_Y(u^j)\times\R \qquad (j\ne0).
	\]
	
	\begin{lemma}\label{lem:finite-type-stable}
		Let $\alpha\in\Gamma$ be hyperbolic. Then the following hold.
		\begin{enumerate}[(1)]
			\item There exists an integer $1\le j\le I^{n-1}$ such that $\alpha^j$ is stable.
			\item If $\alpha$ is stable and $x\in X$ satisfies $d_\alpha(x)<\mu$, then $\Gamma_\mu(x)$ preserves both $\Min(\alpha)$ and $P_\alpha$.
		\end{enumerate}
	\end{lemma}
	\begin{proof}
		For (1), fix $v\in\Fix_Y(u)$. By Theorem~\ref{rcd-reg}, $T_vY$ lies in the hyperplane of $T_{(v,0)}X=\R^n$ perpendicular to the axis. Let $E=\operatorname{span}(T_vY)$. The map induced by $u$ on $T_vY$ preserves inner products and hence extends uniquely to an orthogonal transformation $U:E\to E$.
		
		For $y\in Y\setminus\{v\}$, let $\xi_y$ denote the initial direction of $[v,y]$. For each $m\ge1$, we have $y\in\Fix_Y(u^m)$ if and only if $\xi_y\in\Fix_E(U^m)$: the segments $[v,y]$ and $[v,u^m y]$ have the same length, and their initial directions are $\xi_y$ and $U^m\xi_y$. If $\xi_y=U^m\xi_y$, then the two segments coincide, since $X$ is geodesically complete and non-branching (Theorem~\ref{thm:rcd-nonbranching}).
		
		If $\alpha^k$ is not stable, pick an integer $1\le j\le I$ and a point $y\in\Fix_Y(u^{kj})\setminus\Fix_Y(u^k)$. Then $\xi_y\in\Fix_E(U^{kj})\setminus\Fix_E(U^k)$, so replacing $k$ with $kj$ strictly increases $\dim\Fix_E(U^k)$. Starting from $k=1$, this step can occur at most $n-1$ times. Multiplying by at most $I$ at each step yields a stable power of $\alpha$ with exponent at most $I^{n-1}$.
		
		For~(2), take $h\in\Gamma_\mu(x)$. By the proof of Lemma~\ref{lem:finite-type-short-group}(1), there is some $1\le d\le I$ such that $\alpha^d$ and $h\alpha^dh^{-1}$ generate a cyclic group. Since they have the same translation length, we get $h\alpha^dh^{-1}=\alpha^{\pm d}$. Thus $h$ preserves $\Min(\alpha^d)=\Min(\alpha)$ as well as the unordered pair of endpoints of the axis $c$, and hence also preserves $P_\alpha$.
	\end{proof}
	
	Set $\lambda=\mu/8$ and $\eta=\mu/2$. Fix $o\in X$ and choose $0<s<T<\min\{\eta,2\inj(\pi o)\}$. Put
	\[
	m(x)=\inf\{d_g(x):g\in\Gamma\ \text{parabolic}\},
	\]
	with the convention $m=+\infty$ if $\Gamma$ contains no parabolic elements; otherwise $m$ is $2$-Lipschitz.
	
	With the present values of $\lambda$ and $\eta$, choose $\chi$ as in the proof of Theorem~\ref{lem:short-minset-deformation}. Set $\Lambda=\Gamma\setminus\{1\}$ and $w_g=\chi(d_g)/d_g$ for $g\in\Lambda$. As in \eqref{eq:short-minset-potential}, define $F:X\to\R$ by
	\begin{equation}\label{eq:finite-type-potential}
		F(x)=\sum_{j\ge1}\frac{1}{j!}\sum_{(s_1,\ldots,s_j)\in\Lambda^j}
		w_{s_1}(x)\cdots w_{s_j}(x)\,e^{-d_{s_1\cdots s_j}(x)}.
	\end{equation}
	Similarly, the series converges locally in $C^1$ and its sum is $\Gamma$-invariant, so $F=f\circ\pi$ for a $C^1$ function $f$ on $M$. If $g\in\Lambda$ and $d_g(x)\le\lambda$, we similarly have $F(x)\ge e^{-d_g(x)}/d_g(x)$. Since $\inj(M)\to0$, the sublevel sets of $f$ are compact.
	
	For $x\in X$, write $S_x=\{g\in\Gamma\setminus\{1\}:d_g(x)<\eta\}$ and $H_x=\langle S_x\rangle$.
	
	\begin{lemma}\label{lem:finite-type-descent}
		Assume either $m(x)<\eta$, or $x\notin\Min(\alpha)$ for some stable hyperbolic $\alpha\in S_x$. Then a neighborhood $U$ of $x$ admits a locally Lipschitz unit vector field $v$ satisfying $\langle\nabla F,v\rangle<0$ on $U$. Moreover, $\langle\nabla d_g(y),v(y)\rangle\ge0$ for every $y\in U$ and every $g\in\Gamma$ with $d_g(y)\le T$.
	\end{lemma}
	
	\begin{proof}
		We first assume $m(x)<\eta$. Then the finite set $S_x$ contains a parabolic element. Set $H_x=\Gamma_{r_x}(x)$ with $r_x=\max_{g\in S_x}d_g(x)<\eta$, and apply Lemma~\ref{lem:finite-type-short-group}(2) to $H_x$. For the resulting parabolic element $\gamma$, the proof of Lemma~\ref{lem:strict-displacement-projection} gives a nonempty closed convex $H_x$-invariant set $C\subset X$ satisfying $d_\gamma(\operatorname{Pr}_C x)<d_\gamma(x)$.
		
		Suppose now that $x\notin\Min(\alpha)$ for some stable hyperbolic element $\alpha\in S_x$. Set $\gamma=\alpha$ and $C=\Min(\alpha)$. By Lemma~\ref{lem:finite-type-stable}(2), $C$ is again $H_x$-invariant, and $d_\alpha(\operatorname{Pr}_C x)=\ell(\alpha)<d_\alpha(x)$.
		
		In either case, $x\notin C$. For $y$ near $x$, put $p=\operatorname{Pr}_C y$ and $v(y)=\left.\nabla_z d(z,p)\right|_{z=y}$. By Lemma~\ref{lem:isometry-c1-distance-coordinates}, the distance function is locally $C^{1,1}$ off the diagonal. Since the metric coefficients are locally Lipschitz and $\operatorname{Pr}_C$ is $1$-Lipschitz, $v$ is a locally Lipschitz unit vector field near $x$. Furthermore, as $C$ is $H_x$-invariant, Proposition~\ref{prop:convex-projection} gives $d_g(p)\le d_g(y)$ for all $g\in H_x$. By convexity of $d_g$ along the geodesic segment $[p,y]$, we have
		\begin{equation}\label{eq:finite-type-displacement-derivative}
			\langle\nabla d_g(y),v(y)\rangle\ge\frac{d_g(y)-d_g(p)}{d(y,p)}\ge0
			\qquad(g\in H_x).
		\end{equation}
		
		At $y=x$ and $g=\gamma$, the second inequality in \eqref{eq:finite-type-displacement-derivative} is strict because $d_\gamma(\operatorname{Pr}_C x)<d_\gamma(x)$. Since $\chi(t)/t$ is nonincreasing, every factor in \eqref{eq:finite-type-potential} corresponding to a word in $S_x$ has nonpositive directional derivative along $v(x)$. As in the proof of Theorem~\ref{lem:short-minset-deformation}, it follows that $\langle\nabla F(x),v(x)\rangle<0$.
		
		By continuity, $\langle\nabla F,v\rangle<0$ on a ball $U$ around $x$, which we may choose of radius less than $(\eta-T)/2$. For any $y\in U$ with $d_g(y)\le T$, we then have $d_g(x)\le d_g(y)+2d(x,y)<\eta$, so $g\in H_x$ and \eqref{eq:finite-type-displacement-derivative} yields $\langle\nabla d_g(y),v(y)\rangle\ge0$.
	\end{proof}
	
	We use the vector fields constructed above to deform paths in $X$.
	
	\begin{lemma}\label{lem:finite-type-flow}
		Any path in $X$ with endpoints in $\{m\ge s\}$ can be homotoped, keeping the endpoints fixed, into $\{m>s/2\}$.
	\end{lemma}
	\begin{proof}
		Since $m$ is $\Gamma$-invariant, we keep the same notation for the induced function on $M$. On $\{m < s\} \subset X$, take the local vector fields from Lemma~\ref{lem:finite-type-descent} on neighborhoods where $\pi$ is injective and push them forward to $M$. Using a locally Lipschitz partition of unity, patch these pushforwards together with the zero field on $\{m > s/2\}$. Denote the resulting field on $M$ by $V$, and let $\phi_r$ denote the flow of its lift to $X$. Because the lift has norm at most $1$, $\phi_r$ is defined for all $r$ and fixes $\{m \ge s\}$ pointwise.
		Since $d_g\circ h=d_{h^{-1}gh}$ for $g,h\in\Gamma$, Lemma~\ref{lem:finite-type-descent} gives
		$\frac{d}{dr}d_g(\phi_r x)\ge0$ whenever $d_g(\phi_r x)\le T$.
		Thus $\min(d_g,T)$ is nondecreasing along $\phi_r$ for every $g\in\Gamma$, and so is $\min(m,T)$.
		
		For the given path $\sigma$, the inequality $df(V)\le0$ implies that $\pi\circ\phi_r\circ\sigma$ lies in a single compact sublevel $K$ of $f$ for all $r\ge0$.
		On $K\cap\{m\le s/2\}$, $-df(V)$ has a positive lower bound, so all points of $\sigma$ reach $\{m>s/2\}$ in uniformly bounded time and remain there because $\min(m,T)$ is nondecreasing.
	\end{proof}
	
	For $s<t<T$, set
	\[
	A_x(t)=\{\alpha\in\Gamma:\alpha\text{ is stable and hyperbolic},\ d_\alpha(x)<t\}.
	\]
	We say that $x$ is \emph{critical at level $t$} if $m(x)\ge t$ and $x\in\Min(\alpha)$ for all $\alpha\in A_x(t)$. For such a point $x$, define
	\[
	W_x(t)=\bigcap_{\alpha\in A_x(t)}\Min(\alpha),
	\]
	with the convention $W_x(t)=X$ when $A_x(t)=\varnothing$. We call $W_x(t)$ the \emph{critical set} of $x$ at level $t$. When $t$ is fixed, we simply write $A_x$ and $W_x$. By Lemma~\ref{lem:finite-type-descent}, every critical point of $F$ is critical at each level $s<t<T$.
	
	\begin{lemma}\label{lem:critical-basepoints}
		Suppose a family of critical sets $W_x(t)$, with $s < t < T$, lies in finitely many $\Gamma$-orbits. Then there exists $\varepsilon>0$ such that $\inj(\pi x)\ge\varepsilon$ whenever $W_x(t)$ belongs to this family.
	\end{lemma}
	
	\begin{proof}
		Suppose by contradiction that there is a sequence of critical sets $W_{x_i}(t_i)$ with $$r_i = 2\inj(\pi x_i) \to 0.$$ 
		Passing to a subsequence, we may assume all of these sets lie in a single $\Gamma$-orbit. Since $W_{\gamma x}(t) = \gamma W_x(t)$, we can adjust the lifts $x_i$ so that $W_{x_i}(t_i) = W$ for all $i$. Fix a basepoint $w \in W$.
		
		For $i$ large enough, any element realizing the displacement $r_i$ at $x_i$ is hyperbolic, as $r_i < s < t_i \le m(x_i)$. By Lemma~\ref{lem:finite-type-stable}(1), it admits a stable power $\alpha_i$ with $d_{\alpha_i}(x_i) \le I^{n-1}r_i < s$. Hence $\alpha_i \in A_{x_i}(t_i)$, and $W \subseteq \Min(\alpha_i)$. Looking at $w$, we get
		\[
		2\inj(\pi w) \le d_{\alpha_i}(w) = \ell(\alpha_i) \le I^{n-1}r_i \longrightarrow 0,
		\]
		which is a contradiction with $\inj(\pi w) > 0$.
	\end{proof}

	For a closed subset $P\subset X$, write $\partial_X P$ for its topological boundary in $X$.

	\begin{lemma}\label{lem:parallel-boundary-compactness}
		There exist a compact set $K\subset X$ and finitely many parallel sets $P_1,\ldots,P_k$ such that for every stable hyperbolic element $\alpha$ and every $y\in\partial_X P_\alpha$ with $d_\alpha(y)\le T$ and $m(y)\ge s/2$, there exists $\gamma\in\Gamma$ satisfying
		\[
		\gamma y\in K \quad\text{and}\quad \gamma P_\alpha\in\{P_1,\ldots,P_k\}.
		\]
	\end{lemma}
	
	\begin{proof}
		Write $P=P_\alpha$. Our goal is to find $z\in X$ with $\operatorname{Pr}_P z=y$ such that $\operatorname{Injrad}(\pi z)$ has a positive lower bound independent of $y$ and $P$. First, pick $y_i\notin P$ converging to $y$ and extend each segment $[\operatorname{Pr}_P y_i,y_i]$ to a geodesic ray, which projects to $\operatorname{Pr}_P y_i$. Since $X$ is proper, a subsequence converges to a ray $c$ starting at $y$ with $\operatorname{Pr}_P c(r)=y$ for all $r\ge 0$.

		Let $A$ be the finite set of stable hyperbolic elements $\beta$ with $d_\beta(y)\le T$. Clearly $\alpha\in A$, and every $\beta\in A$ is equivalent to $\alpha$ by Lemma~\ref{lem:finite-type-short-group}(1). Thus $P_\beta=P$ for every $\beta\in A$. We claim that $d_\beta(c(r))\to\infty$ as $r\to\infty$ for every $\beta\in A$. Indeed, if $d_\beta$ remained bounded along $c$, then $\beta$ would fix $\xi=c(\infty)$ by convexity of $d_\beta$. Along any ray from a point of $\Min(\beta)$ to $\xi$, the displacement function $d_\beta$ is convex, bounded, and attains its minimum $\ell(\beta)$ at the starting point, so it must be constant. This forces $\xi\in P(\infty)$, and hence the entire ray $c$ from $y$ to $\xi$ lies in $P$, contradicting $\operatorname{Pr}_P c(r)=y$.
		
		Since $\min_{\alpha'\in A} d_{\alpha'}(c(r))$ is at most $T$ at $r=0$ and diverges as $r\to\infty$, we can choose a point $z$ on $c$ and an element $\beta\in A$ such that
		\[
		d_\beta(z)=\min_{\alpha'\in A}d_{\alpha'}(z)=T.
		\]
		Set $\varepsilon=\min\{s/2,T/I^{n-1}\}$. We claim that $2\inj(\pi z)\ge\varepsilon$. Suppose to the contrary that $d_g(z)<\varepsilon$ for some nontrivial $g\in\Gamma$. By Lemma~\ref{lem:finite-type-stable}, $g$ leaves $P_\beta=P$ invariant, so $d_g(y)\le d_g(z)<\varepsilon\le s/2$. Because $m(y)\ge s/2$, the element $g$ must be hyperbolic. It therefore admits a stable power of exponent at most $I^{n-1}$, which then moves both $y$ and $z$ by strictly less than $T$, contradicting our choice of $z$.
		
		Because the thick part $M(\varepsilon/2)$ is compact, there is a fixed compact set $K_0\subset X$ (independent of $y$ and $P$) and an element $\gamma\in\Gamma$ such that $\gamma z\in K_0$. Only finitely many hyperbolic elements displace some point of $K_0$ by at most $T$; let $P_1,\ldots,P_k$ be their parallel sets. Since $d_{\gamma\beta\gamma^{-1}}(\gamma z)=T$, we have $\gamma P\in\{P_1,\ldots,P_k\}$. Finally, $\gamma y=\operatorname{Pr}_{\gamma P}(\gamma z)$, so taking $K=\bigcup_{i=1}^k\operatorname{Pr}_{P_i}(K_0)$ completes the proof.
	\end{proof}

	\begin{lemma}\label{lem:finite-type-critical-sets}
		The family of all critical sets $W_x(t)$ with $s<t<T$ has finitely many $\Gamma$-orbits.
	\end{lemma}
	
	\begin{proof}
		Let $W_1\subsetneq\cdots\subsetneq W_k\subsetneq X$ be a chain of critical sets, with $W_i=W_{x_i}(t_i)$ and $A_i=A_{x_i}(t_i)$, and fix $p\in W_1$.
		Then $d_\alpha(p)=\ell(\alpha)<T$ for every $\alpha\in\bigcup_i A_i$.
		By Lemma~\ref{lem:finite-type-short-group}(1), these elements are pairwise equivalent and therefore have parallel axes.
		By Proposition~\ref{prop:parallel-set-splitting}, their common parallel set splits as $P=Y\times\R$.
		Denoting by $u_\alpha$ the isometry induced by $\alpha$ on $Y$, we have
		\[
		W_i=E_i\times\R,\qquad E_i=\bigcap_{\alpha\in A_i}\Fix_Y(u_\alpha).
		\]
		
		Let $v$ be the $Y$-coordinate of $p$ and set $V_i=\operatorname{span}(T_vE_i)\subset T_pX$.
		For each $i<k$, pick $y\in E_{i+1}\setminus E_i$ and choose $\alpha\in A_i$ with $u_\alpha(y)\ne y$.
		As in the proof of Lemma~\ref{lem:finite-type-stable}(1), the orthogonal transformation induced by $u_\alpha$ fixes $V_i$ pointwise but moves the initial direction of $[v,y]$.
		Hence $V_i\subsetneq V_{i+1}$, which yields
		\[
		\dim V_1<\cdots<\dim V_k\le n-1.
		\]
		It follows that any chain of critical sets has at most $n$ strict inclusions.
		
		Considering all levels $t\in(s,T)$ simultaneously, we proceed by induction on the maximal number of strict inclusions in a chain of critical sets starting at $W=W_x(t)$.
		The case $W=X$ is trivial.
		Assume $W\ne X$, and let $P$ be the common parallel set of the elements in $A=A_x(t)$.
		
		\emph{(A) $W=P$.} Pick any $\alpha\in A$. On $P$ we have $d_\alpha=\ell(\alpha)<t$, whereas $d_\alpha(o)\ge 2\inj(\pi o)>T$, so $o\notin P$. Since $m(x)\ge t$ and $m(o)>T$, Lemma~\ref{lem:finite-type-flow} provides a path from $x$ to $o$ inside $\{m>s/2\}$. This path must cross $\partial_X P$ at some point $y$, where $d_\alpha(y)=\ell(\alpha)<T$. By Lemma~\ref{lem:parallel-boundary-compactness}, there are only finitely many possibilities for $P$ up to the $\Gamma$-action.
		
		\emph{(B) $W\subsetneq P$.} Choose a subfamily $A_0\subseteq A$ maximal with respect to the condition
		\[
		D:=\bigcap_{\alpha\in A_0}\Min(\alpha)\supsetneq W,
		\]
		where the intersection defining $D$ is taken in $P$. Then $B:=A\setminus A_0$ is nonempty, and maximality gives
		\begin{equation}\label{eq:critical-minset-at-stop}
			W=D\cap\Min(\beta)=\bigcap_{\alpha\in A_0\cup\{\beta\}}\Min(\alpha)
			\qquad(\beta\in B).
		\end{equation}
		For each $\alpha\in A$, $\Min(\alpha)$ is the fixed-point set of $u_\alpha\times\mathrm{id}_{\R}$ in $P=Y\times\R$. Since $X$ is non-branching (Theorem~\ref{thm:rcd-nonbranching}), any geodesic in $P$ that agrees with its image under this isometry on an initial interval of positive length must coincide with it everywhere. Consequently, any segment from $x$ to a point in $D\setminus W$ meets $W$ only at $x$.

		Choose $t'\in(s,t)$ with $\ell(\alpha)<t'$ for all $\alpha\in A$.
		Take $w\in D\setminus W$ so close to $x$ that $x_*=\operatorname{Pr}_W w$ satisfies $2d(x,x_*)<t-t'$.
		Since $x_*\in W$ and the displacement functions are $2$-Lipschitz,
		\[
		m(x_*)\ge t'\qquad\text{and}\qquad A_{x_*}(t')=A.
		\]
		Extend $[x_*,w]$ to a ray $c$ starting at $x_*$. Then $\operatorname{Pr}_W c(r)=x_*$ for all $r\ge0$.
		Since $[x_*,w]\subset D$, the same non-branching argument shows that $c$ stays in $D$ as long as it lies in $P$.

		By \eqref{eq:critical-minset-at-stop}, $d_\beta(w)>d_\beta(x_*)=\ell(\beta)$ for every $\beta\in B$.
		Since $B$ is finite, convexity gives $\min_{\beta\in B}d_\beta(c(r))\to\infty$ as $r\to\infty$.
		Let $y$ be the first point on $c$ where this minimum reaches $t'$, or the last point of $c$ in $P$ if $c$ leaves $P$ earlier.

		Choose $\beta\in B$ with $d_\beta(y)=\min_{\alpha\in B}d_\alpha(y)\le t'$.
		Since $y\in D$, every element of $A_0\cup\{\beta\}$ moves $y$ by at most $t'$.
		By Lemma~\ref{lem:finite-type-stable}(2) and \eqref{eq:critical-minset-at-stop}, $\Gamma_\mu(y)$ preserves $W$.
		Since $x_*=\operatorname{Pr}_W y$, we have $d_g(x_*)\le d_g(y)$ for all $g\in\Gamma_\mu(y)$.
		Hence $m(y)\ge t'$ and $A_y(t')\subseteq A$.
		
		\emph{(i) $d_\beta(y)=t'$.} In this case every element of $B$ displaces $y$ by at least $t'$, so $A_y(t')\subseteq A_0$. Combined with $m(y)\ge t'$ and $y\in D\subseteq\Min(\alpha)$ for all $\alpha\in A_0$, this shows that $y$ is critical at level $t'$ and $W\subsetneq D\subseteq W_y(t')$. By the induction hypothesis and Lemma~\ref{lem:critical-basepoints}, $\pi y$ lies in a fixed compact subset of the thick part.
		
		\emph{(ii) $d_\beta(y)<t'$.} Here $y$ must lie on $\partial_X P_\beta$. Since $m(y)\ge t'$, Lemma~\ref{lem:parallel-boundary-compactness} again places $\pi y$ in a fixed compact set.
		
		In either case, some $\Gamma$-translate of $y$ lands in a fixed compact set $K\subset X$ independent of $W$. Because only finitely many elements of $\Gamma$ displace a point of $K$ by at most $T$, and the translate of $W$ is completely determined by the minimum sets of such elements via \eqref{eq:critical-minset-at-stop}, there are only finitely many $\Gamma$-orbits of such $W$.
	\end{proof}

	\begin{proof}[Proof of Theorem~\ref{thm:finite-topological-type}]
		Fix $s<t<T$. Every critical point of $F$ is critical at level $t$ by Lemma~\ref{lem:finite-type-descent}. By Lemmas~\ref{lem:finite-type-critical-sets} and~\ref{lem:critical-basepoints}, there is an $\varepsilon>0$ such that all critical points of $f$ lie in $M(\varepsilon)$. This set is compact.
		
		We may assume $M$ is noncompact. Choose $b$ larger than every critical value of $f$. By fine $C^1$ approximation in the compatible smooth structure \cite[Chapter~2, Theorem~2.6]{hirsch1976differential}, there is a smooth function $G$ such that $|G-f|<1$ on $M$ and $dG\ne0$ on $\{f\ge b\}$. Then $G$ is proper and has no critical points on $\{G\ge b+1\}$. By Morse theory, $\{G\ge b+1\}$ is diffeomorphic to $G^{-1}(b+1)\times[0,\infty)$, so $M$ is diffeomorphic to the interior of the compact manifold $\{G\le b+1\}$.
	\end{proof}
	
	\begin{proof}[Proof of Theorem~\ref{thm:end-count}]
		The bound is immediate if $\vol(M)=\infty$. Assume that $\vol(M)<\infty$, so $\inj(M)\to0$ by Remark~\ref{rk:inj-to-zero}.
		Let $m$ be the number of ends of $M$. We may assume $m>0$. Write $\partial\overline M=N_1\sqcup\cdots\sqcup N_m$ for the boundary of the
		compactification in Corollary~\ref{cor:finite-type-no-flat-plane}, and take homology with coefficients in
		$\mathbb F_2$. In the long exact sequence of $(\overline M,\partial\overline M)$, the boundary map sends the fundamental class $[\overline M,\partial\overline M]$ to $[N_1]+\cdots+[N_m]$. Hence the image of
		$H_{n-1}(\partial\overline M)\to H_{n-1}(\overline M)$ has dimension $m-1$.
		Since $\overline M$ is homotopy equivalent to $M$ and $b_0(M)=1$, we obtain
		\[
		m\le 1+b_{n-1}(M;\mathbb F_2)\le \sum_{k=0}^n b_k(M;\mathbb F_2).
		\]
		Theorem~\ref{main thm-betti halfstrip} bounds the last sum by $C(K,N)\vol(M)$.
	\end{proof}

	\begin{remark}\label{rmk:end-count-essential-volume}
		If $M$ in Theorem~\ref{thm:end-count} satisfies $\inj(M)\to0$, the same argument gives
		\[
		m\le\varepsilon\text{-}\operatorname{essvol}(M),
		\]
		with $\varepsilon=\varepsilon(K,N)$ as in Theorem~\ref{thm:negative-betti}.
		Since $M(\varepsilon)$ is compact, this bound is finite even when $\vol(M)=\infty$.
	\end{remark}

	\section{Geometry and Topology of the Ends}\label{sec:visibility}
	
	In this section, we prove Theorem~\ref{main thm-finite ends} on the ends of manifolds with visible universal cover. Adapting Eberlein's construction in~\cite{eberlein1980lattices}, we first build neighborhoods of the ends, and then combine results of Ji--Wu~\cite{ji2025tits} and Naber--Zhang~\cite{naber2016topology} to show that their cross-sections are infranilmanifolds. In dimension three, we prove the end structure and hyperbolization theorems (Theorems~\ref{thm:three-dimensional-ends} and~\ref{thm:three-dimensional-hyperbolization}) without assuming visibility.
	
	We start by using Busemann functions to give product structure on the universal cover.
	
	\begin{proposition}\label{prop:busemann_fcn_C1}
		Let $(X,d,\mathfrak m)$ be an $\RCD(K,N)\cap\CAT(0)$ manifold with Riemannian metric $g$ as in Theorem~\ref{rcd-reg}. Then every Busemann function $b$ is $C^{1,1}$ with $|\nabla b|_g=1$ on $X$, and there is a constant $A=A(K,N)>0$ such that
		\[
		0\le\Hess b\le Ag \quad \mathfrak m\text{-a.e. on } X.
		\]
		Moreover, each horosphere $H=b^{-1}(a)$ is a contractible $C^{1,1}$ hypersurface and admits a $C^{1,1}$ diffeomorphism
		\[
		\Psi\colon H\times\mathbb R\longrightarrow X,
		\qquad b(\Psi(x,t))=a+t.
		\]
		If a group $G$ acts freely and properly discontinuously on $X$ by isometries preserving $b$, then $\Psi$ can be taken to be $G$-equivariant with respect to the action $\gamma(x,t)=(\gamma x,t)$.
	\end{proposition}
	
	\begin{proof}
		Fix $x\in X$ and assume that $b(x)=0$. Let $c$ be the ray from $x$ to the center at infinity of $b$, and set $p_j=c(j)$. The functions $b_j=d(p_j,\cdot)-j$ converge locally uniformly to $b$. On a fixed coordinate ball about $x$, Theorem~\ref{thm:uniform-distance-coordinate-control} gives a uniform $C^{1,1}$ bound for $b_j$ and the estimate $0\le\Hess b_j\le Ag$ for all sufficiently large $j$.
		
		By the Arzel\`a--Ascoli theorem, after passing to a subsequence we have $b_j\to b$ in $C^1$ on a smaller ball, so $|\nabla b|_g=1$. By the Banach--Alaoglu theorem, up to a further subsequence, $\Hess b_j\overset{*}{\rightharpoonup}T$ weakly-$*$ in $L^\infty$. Since $Db_j\to Db$ uniformly and $D^2b_j\to D^2b$ in the sense of distributions, \eqref{eq:coordinate-hessian} identifies the limit $T$ with $\Hess b$. Hence $0\le\Hess b\le Ag$ almost everywhere on $X$.
		
		By the implicit function theorem, $H$ is a $C^{1,1}$ hypersurface. In a compatible smooth structure, choose a smooth vector field $Y$ satisfying $|Y-\nabla b|_g<1/2$, and let $\psi_s$ denote its flow. Along each flow line,
		\[
		\frac{d}{ds}b(\psi_s(p)) = db(Y) > \frac{1}{2},
		\]
		so every flow line crosses each level set of $b$ transversely and meets it exactly once. 
		
		The flow is smooth in the chosen smooth structure and hence \(C^{1,1}\) in the compatible distance charts. The implicit function theorem then gives a $C^{1,1}$ function $\tau$ on $H\times\R$ satisfying $b(\psi_{\tau(x,t)}(x))=a+t$. The same argument gives a $C^{1,1}$ inverse for the map $\Psi(x,t):=\psi_{\tau(x,t)}(x)$. Thus $\Psi\colon H\times\R\to X$ is a $C^{1,1}$-diffeomorphism. In particular, $H$ is homotopy equivalent to $X$ and hence contractible.
		
		For equivariance, use the $C^{1,1}$ atlas on $X/G$ supplied by Lemma~\ref{lem:isometry-c1-distance-coordinates}. Choose the smoothing and approximating vector field on $X/G$, then lift them to $X$; the resulting construction is $G$-equivariant.
	\end{proof}
	
	We next control the weak harmonic norm $\|\cdot\|^{\mathrm{W,h}}_{C^{0,\alpha},s}$ of horosphere quotients, using the definition of Petersen--Wei--Ye~\cite[Definition~2]{petersen1999controlled}, so that we can smooth the metric on the horosphere quotients.
	
	\begin{proposition}\label{prop:horosphere-uniform-geometry}
		In the setting of Proposition~\ref{prop:busemann_fcn_C1}, assume $\dim X=n\ge 2$ and let $G$ be a group acting freely and properly discontinuously on $X$ by isometries preserving the horosphere $H$. Let $h$ be the metric on $H/G$ induced by $g$. Then for every $\alpha\in(0,1)$, there exist $r=r(K,N,\alpha)>0$ and $C=C(K,N,\alpha)>0$ such that
		\begin{equation}\label{eq:horosphere-weak-harmonic-control}
			\|(H/G,h)\|^{\mathrm{W,h}}_{C^{0,\alpha},s}
			\le C s^\alpha \qquad \text{for all } 0<s\le r.
		\end{equation}
		Moreover, if $H/G$ is compact, then it admits a smooth metric $\bar h$ satisfying
		\[
		\frac12 h\le\bar h\le 2h
		\qquad\text{and}\qquad
		|\sec_{\bar h}|\le C_0(K,N).
		\]
	\end{proposition}
	
	\begin{proof}
		Let $b$ be a Busemann function with $H=b^{-1}(0)$. Fix $x\in H$ and also write $h$ for the lift of the metric to $H$. From the proof of Proposition~\ref{prop:busemann_fcn_C1}, $b$ admits a uniform $C^{1,1}$ bound in a distance chart centered at $x$. After relabeling the coordinates if necessary, we have $|\partial_n b(0)|\ge c(K,N)>0$. By the quantitative implicit function theorem, we can write $H$ near $x$ as a graph:
		\[
		F(z')=(z',\phi(z')),\qquad z'\in B_\rho^{n-1}(0),
		\]
		where $\phi(0)=0$ and $\|\phi\|_{C^{1,1}}\le\Lambda$, and the coefficients $h_{ij}=(F^*g)_{ij}$ of $h$ in these coordinates satisfy
		\[
		\Lambda^{-1}I\le (h_{ij})\le\Lambda I,
		\qquad \max_{i,j}\|h_{ij}\|_{C^{0,1}(B_\rho^{n-1})}\le\Lambda,
		\]
		for some constant $\rho=\rho(K,N)>0$ and $\Lambda=\Lambda(K,N)\ge1$.
		
		If $n=2$, both conclusions follow in arclength coordinates, where $h=ds^2$.
		For $n\ge3$ and any $\alpha\in(0,1)$, the construction in the proof of
		\cite[Theorem~1.1]{julin2017harmonic} with $p=2$ yields a $C^{1,\alpha}$ harmonic chart
		$v_x\colon B_{2r}^{n-1}(0)\to H$ centered at $x$, with $r=r(K,N,\alpha)>0$.
		After a linear change of coordinates, the
		pullback metric $\widetilde h=v_x^*h$ satisfies $\widetilde h(0)=I$ and
		\begin{equation}\label{eq:horosphere-pullback-estimate}
			\|\widetilde h-I\|_{L^\infty(B_s)}
			+s^\alpha[\widetilde h]_{C^{0,\alpha}(B_s)}
			\le C s^\alpha,\qquad 0<s\le r.
		\end{equation}
		
		Let $\pi\colon H\to H/G$ be the quotient map. Since $\pi$ is a local isometry, $\pi\circ v_x$ pulls back the quotient metric to $\widetilde h$, and the coordinate functions are still harmonic. Notice that $B^{H/G}_{s/2}(\pi(x))\subset(\pi\circ v_x)(B_s)$ for $0<s\le r$. Together with \eqref{eq:horosphere-pullback-estimate}, we obtain \eqref{eq:horosphere-weak-harmonic-control} in the sense of \cite[Definition~2]{petersen1999controlled}.
		
		When $H/G$ is compact, finitely many projected graph parametrizations cover it by the images of $B_{\rho/4}^{n-1}$. In the compatible smooth structure, mollify the Lipschitz metric $h$ to obtain a smooth metric $h'$ that is $C^{0,1/2}$-close to $h$ on the corresponding balls $B_{\rho/2}^{n-1}$. The metric $h'$ retains uniform ellipticity and $C^{0,1/2}$ bounds, so the same harmonic coordinate construction gives \eqref{eq:horosphere-weak-harmonic-control} for $h'$ with $\alpha=1/2$. Applying \cite[Theorem~1.1]{petersen1999controlled} yields the desired $\bar h$.
	\end{proof}
	
	\begin{remark}
		Although $h$ satisfies \eqref{eq:horosphere-weak-harmonic-control}, the Petersen--Wei--Ye smoothing theorem \cite[Theorem~1.1]{petersen1999controlled} is not stated for Lipschitz metrics.
	\end{remark}
	
	\subsection{Ends under the visibility assumption}\label{subsec:visible-ends}
	
	For the remainder of this subsection, let $(M,d_M,\mathfrak m_M)$ be an $n$-dimensional $\RCD(K,N)\cap\CBA(0)$ manifold with $\inj(M)\to0$, and assume that its universal cover $X$ is a visibility space. Let $\Gamma\cong\pi_1(M)$ be the deck-transformation group of $X$, and let $\mu=\mu(K,N)$ be the Margulis constant from Theorem~\ref{margulislem}.
	
	In Lemmas~\ref{lem:fix}--\ref{lem:compact quotient}, we adapt Eberlein's cusp analysis \cite{eberlein1980lattices} to this setting.
	
	\begin{lemma}\label{lem:fix}
		Let $A \subseteq X$ be a path-connected set with $d_\Gamma \le \mu/2$ at every point of $A$. If $\varphi, \psi \in \Gamma\setminus\{1\}$ satisfy $d_\varphi(a) \le \mu/2$ and $d_\psi(a') \le \mu/2$ for some $a, a' \in A$, then \[\Fix(\varphi) = \Fix(\psi).\]
	\end{lemma}
	
	\begin{proof}
		Fix $x\in A$. Since $d_\Gamma(x)\le\mu/2<\mu$, we can choose $\alpha\ne1$ with $d_\alpha(x)<\mu$. By Theorem~\ref{margulislem}, $\Gamma_\mu(x)$ is virtually nilpotent, and by Lemma~\ref{virtually nilpotent visible}, its nontrivial elements have the same fixed point set. Denote this set by $F(x)$.
		
		By continuity of $d_\alpha$, the same element $\alpha$ belongs to $\Gamma_\mu(y)$ for all $y\in A$ near $x$. Hence $F(y)=\Fix(\alpha)=F(x)$. Since $A$ is path-connected, it follows that $\Fix(\varphi)=F(a)=F(a')=\Fix(\psi)$, completing the proof.
	\end{proof}
	
	\begin{lemma}\label{lem:finite-geodesics}
		Let $p \in X$ and let 
		\[
		R_p :=\{x\in X \mid d(x, p) \le d(x, \varphi(p)), \ \text{for all } \varphi \in \Gamma\}
		\]
		be the Dirichlet fundamental domain for $\Gamma$ centered at $p$. Only finitely many geodesic rays from $p$ lie in $R_p$. For each such ray $\gamma$ with ideal endpoint $\xi = \gamma(\infty)$, every non-trivial element of the stabilizer $\Gamma_\xi$ is parabolic. In particular, $\Gamma_\xi$ leaves every horosphere centered at $\xi$ invariant.
	\end{lemma}
	
	\begin{proof}
		Since $\inj(M)\to0$, the $\mu/4$-thick part is compact. Hence there is $R>0$ such that
		\[
		d_\Gamma(q) < \mu/2 \quad \text{for all } q \in X \setminus \Gamma \cdot \bar{B}_R(p).
		\]
		
		For a ray $\gamma\subset R_p$ from $p$, the covering projection $\pi:X\to M$ satisfies $d_M(\pi p,\pi\gamma(t))=t$. Hence
		\begin{equation}\label{eq4.1}
			d_\Gamma(\gamma(t)) < \mu/2 \quad \text{for all } t > R.
		\end{equation}
		Since $\pi\gamma$ escapes every compact set, $\inj(M)\to0$ also gives $d_\Gamma(\gamma(t))\to0$ as $t\to\infty$.
		
		Define the set
		\[
		S = \left\{ \varphi \in \Gamma \setminus \{1\} \mid d_\varphi(\gamma(t)) < \mu/2 \text{ for some } t > R \right\}.
		\]
		By Lemma~\ref{lem:fix}, all elements of $S$ have the same fixed point set. If $S$ contained a hyperbolic element, Lemma~\ref{visible hyperbolic elements} would place $S$ in an infinite cyclic group generated by a hyperbolic isometry. Thus $d_\psi\ge\tau>0$ for every $\psi\in S$, where $\tau$ is the generator's translation length. Since every element realizing $d_\Gamma(\gamma(t))$ belongs to $S$ for $t>R$, this contradicts $d_\Gamma(\gamma(t))\to0$. Therefore all elements of $S$ are parabolic with a common fixed point $\xi\in X(\infty)$. By Theorem~\ref{classify} and Lemma~\ref{visible hyperbolic elements}, the stabilizer $\Gamma_\xi$ contains no hyperbolic elements.
		
		We claim that $\xi=\gamma(\infty)$. Otherwise, there is a line
		$c$ with $c(-\infty)=\xi$ and $c(\infty)=\gamma(\infty)$. Since $c$
		and $\gamma$ are asymptotic in the positive direction, there exists $D>0$
		such that for all $t\ge0$, we have
		\[d(c(t),\gamma(t))\le D.\]
		For each integer $k>R$, choose $\varphi_k\in S$ with
		$d_{\varphi_k}(\gamma(k))<\mu/2$. Since $\varphi_k$ fixes $c(-\infty)$,
		the convex function $t\mapsto d_{\varphi_k}(c(t))$ is bounded on
		$(-\infty,0]$ and hence is nondecreasing. Thus
		\[
		d_{\varphi_k}(c(0))\le d_{\varphi_k}(c(k))
		\le 2D+\mu/2.
		\]
		By proper discontinuity, there are $\varphi\in S$ and a
		subsequence $k_j\to\infty$ such that $\varphi_{k_j}=\varphi$ for all $j$.
		Thus $d_\varphi(\gamma(k_j))<\mu/2$ for every $j$. By convexity of $d_\varphi$,
		the same bound holds throughout each interval $[k_j,k_{j+1}]$.
		Hence the rays $\gamma$ and $\varphi\circ\gamma$ are asymptotic, and
		$\varphi$ fixes $\gamma(\infty)$, contradicting $\Fix(\varphi)=\{\xi\}$.
		
		It remains to prove finiteness. Suppose that there is an infinite sequence of distinct rays $\{\gamma_n\}$ emanating from $p$ and contained in $R_p$. By properness and Arzel\`a--Ascoli, a subsequence of $\gamma_n$ converges locally uniformly to a geodesic ray $\gamma\subset R_p$ with $\gamma(0)=p$. By \eqref{eq4.1}, we may choose $\phi\in\Gamma\setminus\{1\}$ with $d_\phi(\gamma(R+1))<\mu/2$.
		By continuity, $d_\phi(\gamma_n(R+1))<\mu/2$ for all sufficiently large $n$.
		The preceding argument gives
		\[
		\{\gamma_n(\infty)\}=\Fix(\phi)=\{\gamma(\infty)\}.
		\]
		Since these rays start at $p$, we obtain $\gamma_n=\gamma$ for all sufficiently large $n$,
		a contradiction.
	\end{proof}

	A subset $U\subset X$ is \emph{precisely invariant} under $\Gamma$ if
	\[
	\varphi(U) \cap U = \emptyset \quad \text{for all } \varphi \in \Gamma \setminus \Gamma_U,
	\]
	where $\Gamma_U := \{ \varphi \in \Gamma : \varphi(U) = U \}$.
	
	\begin{lemma}\label{lem:precisely invariant}
		Let $p\in X$ and let $\xi$ be the endpoint of a ray from $p$ contained in $R_p$.
		Then for every $\delta>0$, there is a precisely invariant closed horoball $B$ centered at $\xi$
		with $d_\Gamma<\delta$ on $B$. Moreover, if $\psi\in\Gamma\setminus\{1\}$ satisfies
		$d_\psi(x)\leq\mu/2$ for some $x\in B$, then $\Fix(\psi)=\{\xi\}$.
	\end{lemma}
	
	\begin{proof}
		Let $\gamma$ be the ray from $p$ to $\xi$. After decreasing $\delta$, assume $\delta<\mu$. Let $\pi:X\to M=X/\Gamma$ be the covering map. Since $\inj(M)\to0$, choose $R>0$ with $M(\delta/4)\subset B_R(\pi p)$. Put $b=b_{p,\xi}$. Since $\gamma\subset R_p$,
		\[
		b(\varphi p)=\lim_{s\to\infty}\bigl(d(\gamma(s),\varphi p)-s\bigr)\ge0
		\qquad(\varphi\in\Gamma).
		\]
		For the closed horoball $B=\{x\in X:b(x)\le-R-1\}$, it follows that
		\begin{equation}\label{eq:horoball-depth-distance}
			d_M(\pi x,\pi p)=\inf_{\varphi\in\Gamma}d_X(x,\varphi p)
			\ge-b(x)\ge R+1
			\qquad(x\in B).
		\end{equation}
		Thus $\inj(\pi x)<\delta/4$ and $d_\Gamma(x)<\delta/2$ on $B$.
		
		A tail of $\gamma$ lies in $B$. By the proof of Lemma~\ref{lem:finite-geodesics}, there is a parabolic element $\alpha\in\Gamma_\xi$ with $d_\alpha(z)<\mu/2$ for some $z$ on this tail. The set $B$ is convex, and $d_\Gamma(x)<\mu/2$ for every $x\in B$. By Lemma~\ref{lem:fix}, we have $\Fix(\psi)=\{\xi\}$ for every $\psi\in\Gamma\setminus\{1\}$ satisfying $d_\psi(y)\le\mu/2$ at some $y\in B$.
		
		Now suppose $x,\varphi x\in B$ for some $\varphi\in\Gamma$. Choose $\beta\in\Gamma\setminus\{1\}$ with $d_\beta(\varphi x)<\mu/2$. The conjugate $\varphi^{-1}\beta\varphi$ has the same displacement at $x$, so both elements have fixed point set $\{\xi\}$. It follows that $\varphi\xi=\xi$. By Lemma~\ref{lem:finite-geodesics}, $\varphi B=B$, proving precise invariance.
	\end{proof}
	
	\begin{lemma}\label{lem:point}
		Let $\xi$ be as in Lemma~\ref{lem:precisely invariant}. Then every geodesic line $c \subset X$ with $c(\infty)=\xi$ has a point $c(t)$ such that $d_\Gamma(c(t))>\mu/2$.
	\end{lemma}
	
	\begin{proof}
		Suppose that $d_\Gamma\le\mu/2$ on the line $c$. Choose a horoball $B$ centered at $\xi$ as in Lemma~\ref{lem:precisely invariant} with $d_\Gamma<\mu/2$ on $B$. Notice that the union $c\cup B$ is path-connected. By Lemmas~\ref{lem:fix} and~\ref{lem:precisely invariant}, $\Fix(\psi)=\{\xi\}$ whenever $\psi\in\Gamma\setminus\{1\}$ satisfies $d_\psi(c(t))\le\mu/2$ for some $t\in\mathbb R$.
		
		For each integer $n\ge1$, choose $\psi_n\in\Gamma\setminus\{1\}$ with $d_{\psi_n}(c(-n))\le\mu/2$. Since $\psi_n$ fixes $\xi$, the function $t\mapsto d_{\psi_n}(c(t))$ is convex and bounded as $t\to\infty$, hence non-increasing. Thus $d_{\psi_n}(c(t))\le\mu/2$ for all $t\ge-n$. Proper discontinuity makes the set
		$\{\psi\in\Gamma : d_\psi(c(0))\leq\mu/2\}$ finite, so
		$\psi_{n_j}=\psi$ for some fixed $\psi\ne 1$ along a subsequence
		$n_j\to\infty$. Thus the bound $d_\psi(c(t))\leq\mu/2$ holds on all of $\mathbb R$. It follows that $\psi$ fixes both endpoints of $c$, contrary to $\Fix(\psi)=\{\xi\}$.
	\end{proof}
	
	\begin{lemma}\label{lem:compact quotient}
		Let $\xi$ be as in Lemma~\ref{lem:precisely invariant}, and let $H$ be a horosphere centered at $\xi$. Then $H/\Gamma_\xi$ is a compact manifold.
	\end{lemma}
	
	\begin{proof}
		Since $\Gamma_\xi$ acts freely and properly discontinuously on $H$, Proposition~\ref{prop:busemann_fcn_C1} implies that $H/\Gamma_\xi$ is a $C^{1,1}$ manifold. The equivariant splitting in the same proposition identifies all such quotients, so it suffices to prove compactness for one of them.
		
		By Lemma~\ref{lem:precisely invariant}, choose a precisely invariant closed horoball $B$ centered at $\xi$, bounded by a horosphere $H$, such that $d_\Gamma < \mu/4$ pointwise on $B$.
		
		Suppose $H/\Gamma_\xi$ is noncompact. Fix $q\in H$ and choose $q_n\in H$ such that $d(\varphi q_n,q)\ge n$ for all $\varphi\in\Gamma_\xi$. Let $\ell_n$ be a geodesic line through $q_n=\ell_n(0)$ with $\ell_n(\infty)=\xi$. Its forward ray lies in $B$, where $d_\Gamma<\mu/4$. By Lemma~\ref{lem:point} and continuity, there is a time $t_n<0$ such that $d_\Gamma(\ell_n(t_n))=\mu/2$, and $d_\Gamma(\ell_n(t))<\mu/2$ for all $t>t_n$. Put $q_n^*=\ell_n(t_n)$ and choose $\psi_n^*\in\Gamma\setminus\{1\}$ with $d_{\psi_n^*}(q_n^*)=\mu/2$. Applying Lemma~\ref{lem:fix} to $\ell_n([t_n,\infty))\cup B$ and using Lemma~\ref{lem:precisely invariant}, we obtain $\Fix(\psi_n^*)=\{\xi\}$.
		
		The compactness argument in Lemma~\ref{lem:finite-geodesics} gives a compact set $C \subset X$ with $d_\Gamma < \mu/2$ on $X \setminus \Gamma \cdot C$, and hence $q_n^* \in \Gamma \cdot C$. Choose $\zeta_n \in \Gamma$ such that $y_n := \zeta_n(q_n^*) \in C$. Passing to a subsequence, we can assume $y_n \to y \in C$. Let $\alpha_n = \zeta_n \psi_n^* \zeta_n^{-1}$. Since $d_{\alpha_n}(y_n) = \mu/2$, for sufficiently large $n$ we have $d_{\alpha_n}(y) < \mu$. Proper discontinuity of the $\Gamma$-action implies, after passing to a subsequence, that $\alpha_n\equiv \alpha\neq 1$. Since $\alpha=\alpha_n$ is parabolic with unique fixed point $\zeta_n(\xi)$, all points $\zeta_n(\xi)$ coincide; hence $\zeta_n = \zeta_0 \theta_n$ for some $\zeta_0 \in \Gamma$ and $\theta_n \in \Gamma_\xi$.
		
		Finally, since $q_n\in H$ lies on the ray $c_{q_n^*,\xi}$, we have $d(q_n,q_n^*)=d(q_n^*,H)$. Using $\zeta_nH=\zeta_0H$, we obtain
		\[
		d(q,\theta_nq_n)=d(\zeta_0q,\zeta_nq_n)
		\le d(\zeta_0q,y_n)+d(y_n,\zeta_0H).
		\]
		The right-hand side is uniformly bounded because $y_n\in C$, contradicting $d(q,\theta_nq_n)\ge n$.
	\end{proof}
	
	To construct short generating loops with a common basepoint on horosphere quotients, we first prove the following lemma.
	
	\begin{lemma}\label{lem:almost-fixed-points}
		Let $G$ be a finitely generated virtually nilpotent group acting by isometries on a proper visibility $\CAT(0)$ space $X$. Suppose that $G$ fixes a point $\xi\in X(\infty)$ and preserves every horosphere centered at $\xi$. Then, for every finite nonempty set $S\subset G$,
		\[
		\inf_{x\in X}\max_{\gamma\in S}d_\gamma(x)=0.
		\]
	\end{lemma}
	
	\begin{proof}
		Choose a finite symmetric generating set $T$ of $G$ containing $S$. Fix $p\in X$ and let $A_k=\{\gamma\in G:|\gamma|_T\le k\}$ be the balls under word metric. By \cite[Proposition~5.3]{ji2025tits},
		\begin{align}\label{eq:Ji-Wu}
			R_k:=\max_{\gamma\in A_k}d_\gamma(p)=o(k).
		\end{align}
		Since $G$ is finitely generated and virtually nilpotent, $|A_k|=O(k^D)$ for some $D>0$. Hence there are integers $k_j\to\infty$ such that
		\[
		|A_{k_j+1}|\le\left(1+\frac{D+1}{k_j}\right)|A_{k_j}|;
		\]
		otherwise, multiplying the reverse inequalities would contradict the polynomial bound.
		
		Let $x_j$ be the barycenter of $\nu_j=|A_{k_j}|^{-1}\sum_{\varphi\in A_{k_j}}\delta_{\varphi p}$; see \cite[Proposition~4.3]{sturm2003probability}. For $\gamma\in T$, $\gamma x_j$ is the barycenter of
		\(
		\gamma_*\nu_j=|A_{k_j}|^{-1}\sum_{\varphi\in\gamma A_{k_j}}\delta_{\varphi p}.
		\)
		
		Set $A=A_{k_j}$ and choose a bijection $\sigma\colon A\to\gamma A$ with $\sigma|_{A\cap\gamma A}=\mathrm{id}$. Since $A\cup\gamma A\subset A_{k_j+1}$, we have $|A\setminus\gamma A|=|\gamma A\setminus A|\le |A_{k_j+1}|-|A|$, and $d_X(\varphi p,\sigma(\varphi)p)\le 2R_{k_j+1}$ for every $\varphi\in A$.
		Writing $W_1$ for the $L^1$ Wasserstein distance, the coupling induced by $\sigma$ and \cite[Theorem~6.3]{sturm2003probability} imply that
		\[
		\begin{aligned}
			d_\gamma(x_j)
			&\le W_1(\nu_j,\gamma_*\nu_j)
			\le \frac1{|A|}\sum_{\varphi\in A\setminus\gamma A}d_X(\varphi p,\sigma(\varphi)p)\\
			&\le 2R_{k_j+1}\frac{|A_{k_j+1}|-|A|}{|A|}
			\le\frac{2(D+1)R_{k_j+1}}{k_j}\longrightarrow0,
		\end{aligned}
		\]
		where the convergence follows from \eqref{eq:Ji-Wu}. The bound is uniform for $\gamma\in T$, and $S\subset T$, proving the assertion.
	\end{proof}
	
	\begin{lemma}\label{lem:infranil-homeo}
		Let $\xi\in X(\infty)$ and $H$ be as in Lemma~\ref{lem:compact quotient}. Then $H/\Gamma_\xi$ is diffeomorphic to an infranilmanifold. In particular, $\Gamma_\xi$ is infinite, finitely generated and virtually nilpotent.
	\end{lemma}
	
	\begin{proof}
		Set $m=n-1$ and $\Gamma_0=\Gamma_\xi$. By Proposition~\ref{prop:busemann_fcn_C1} and Lemma~\ref{lem:compact quotient}, $N_0:=H/\Gamma_0$ is a closed aspherical $m$-manifold with $\pi_1(N_0)\cong\Gamma_0$. In particular, $\Gamma_0$ is finitely generated. By Lemma~\ref{lem:converge to boundary}, $\mathcal L(\Gamma_0)=\{\xi\}$. Theorem~\ref{thm:nilpotent in visibility} then implies that $\Gamma_0$ is virtually nilpotent. Theorem~\ref{thm-nil Borel conj} now shows that $N_0$ is homeomorphic to an infranilmanifold, and hence $\Gamma_0$ has rank $m$. When $m=1$, $N_0$ is a circle. It remains to consider $m\ge2$.
		
		Fix a finite generating set $S$ of $\Gamma_0$. Since $\Gamma_0$ preserves every horosphere centered at $\xi$ (Lemma~\ref{lem:finite-geodesics}), Lemma~\ref{lem:almost-fixed-points} gives a sequence of points $x_j\in X$ such that
		\[
		\epsilon_j:=\max_{\gamma\in S}d_X(x_j,\gamma x_j)\longrightarrow0.
		\]
		Let $H_j$ be the horosphere centered at $\xi$ through $x_j$, and let $h_j$ be the induced metric on the compact quotient $N_j=H_j/\Gamma_0$.
		
		For large $j$ and each $\gamma\in S$, we can join $x_j$ to $\gamma x_j$ by a straight segment in the uniform graph coordinates from the proof of Proposition~\ref{prop:horosphere-uniform-geometry}. This path projects to a loop based at $p_j=[x_j]$ representing $\gamma$, with $h_j$-length at most $L(K,N)\epsilon_j$. Also, Proposition~\ref{prop:horosphere-uniform-geometry} gives a smooth metric $\bar h_j$ on $N_j$ satisfying
		\[
		\frac12h_j\le\bar h_j\le2h_j,
		\qquad |\sec_{\bar h_j}|\le C_0=C_0(K,N).
		\]
		
		Set $g_j=(1+C_0)\bar h_j$; then $|\sec_{g_j}|<1$. If $\operatorname{diam}_{g_j}(N_j)\not\to0$, we may pass to a subsequence for which
		\[
		(N_j,d_{g_j},p_j)\xrightarrow{\mathrm{pGH}}(Z,d_Z,z),
		\qquad k:=\dim_{\mathrm{ess}} Z\ge1.
		\]
		By \cite[Theorem~2.27]{naber2016topology}, there is $\varepsilon=\varepsilon(m,B_1(z))>0$ such that, for all large $j$, the group
		\[
		G_j=\operatorname{Im}\bigl[\pi_1(B_\varepsilon^{g_j}(p_j),p_j)
		\longrightarrow\pi_1(B_2^{g_j}(p_j),p_j)\bigr]
		\]
		is virtually nilpotent of rank at most $m-k$. The generators in $S$ have representative loops based at $p_j$ whose $g_j$-lengths tend to zero. Thus the natural map $G_j\to\Gamma_0$ is surjective for large $j$, and
		\[
		m=\operatorname{rank}\Gamma_0\le\operatorname{rank}G_j\le m-k<m,
		\]
		a contradiction. Thus $\operatorname{diam}_{g_j}(N_j)\to0$.
		
		The Gromov--Ruh almost flat theorem \cite{gromov1978almostflat,ruh1982almost} shows that $N_j$ is diffeomorphic to an infranilmanifold for large $j$. Proposition~\ref{prop:busemann_fcn_C1} identifies $N_j$ and $N_0$ by $C^{1,1}$-diffeomorphisms, which preserve the smooth diffeomorphism type of their compatible smoothings \cite[Chapter~2, Theorem~2.10(b)]{hirsch1976differential}. Hence $N_0$ is diffeomorphic to an infranilmanifold.
	\end{proof}
	
	We now prove a more precise version of Theorem~\ref{main thm-finite ends}, describing the end neighborhoods as quotients of horoballs. We deduce the finiteness of the ends directly from Lemma~\ref{lem:finite-geodesics}, without using Theorem~\ref{thm:finite-topological-type}.
	
	\begin{theorem}\label{thm:visibility-end-structure}
		Let $(M,d_M,\mathfrak m_M)$ be an $n$-dimensional $\RCD(K,N)\cap\CBA(0)$ manifold with $\inj(M)\to0$, and let $\pi\colon X\to M$ be its universal covering. If $X$ is a visibility space, then $M$ has finitely many ends $E_1,\ldots,E_m$, with pairwise disjoint neighborhoods $W_i=\pi(\operatorname{Int}B_i)$, where each $B_i$ is a precisely invariant closed horoball centered at $\xi_i\in X(\infty)$. 
		
		Moreover, each $W_i$ is diffeomorphic to $N_i\times(0,\infty)$ for some closed infranilmanifold $N_i$. In particular, $M$ is diffeomorphic to the interior of a compact manifold $\overline M$ whose boundary components are diffeomorphic to infranilmanifolds.
	\end{theorem}
	
	\begin{proof}
		Fix a basepoint $p \in M$ and a lift $\tilde{p} \in X$. Every end of $M$ can be represented by a geodesic ray $\gamma$ starting at $p$. Lifting $\gamma$ to a ray $\tilde{\gamma}$ from $\tilde{p}$, we see that $\tilde{\gamma}$ lies in the fundamental domain $R_{\tilde{p}}$, as $d_X(\tilde{p}, \tilde{\gamma}(t)) = t = d_M(p, \gamma(t))$. By Lemma~\ref{lem:finite-geodesics}, there are only finitely many such lifted rays, so $M$ has finitely many ends, say $E_1, \ldots, E_m$.
		
		Choose a ray $\gamma_i$ starting at $p$ to represent each end $E_i$, and pick a compact set $V \subset M$ that separates them. Write $\xi_i = \tilde{\gamma}_i(\infty)$ and $b_i = b_{\tilde{p}, \xi_i}$. Using Lemma~\ref{lem:precisely invariant} and \eqref{eq:horoball-depth-distance}, we can find $a_i < 0$ such that the closed horoball $B_i = \{b_i \le a_i\}$ is precisely invariant and satisfies $\pi(B_i) \cap V = \varnothing$. Let $W_i = \pi(\operatorname{Int} B_i)$. Since $b_i(\tilde{\gamma}_i(t)) = -t$, each $W_i$ contains a tail of $\gamma_i$. Because the $W_i$ are disjoint from $V$, they must be pairwise disjoint and contained in different connected components of $M \setminus V$.
		
		Let $N_i=\partial B_i/\Gamma_{\xi_i}$. By Lemma~\ref{lem:infranil-homeo},
		$N_i$ is diffeomorphic to a closed infranilmanifold. The equivariant
		splitting in Proposition~\ref{prop:busemann_fcn_C1} identifies
		$B_i/\Gamma_{\xi_i}$ with $N_i\times[0,\infty)$. By the proof of
		Lemma~\ref{lem:precisely invariant}, $\gamma B_i\cap B_i\ne\varnothing$ if and only if $\gamma\in\Gamma_{\xi_i}$. Hence $\pi$ identifies
		$N_i\times(0,\infty)$ with $W_i$. We also write $N_i$ for the
		embedded cross-section $\pi(\partial B_i)\subset M$.
		
		We notice that every path in $M\setminus N_i$ that starts in $W_i$ lies entirely in $W_i$. Otherwise, the lifted path would go through $\partial B_i$, which projects to $N_i$. Thus $W_i$ is the component of $M\setminus N_i$ containing a tail of $\gamma_i$. Since $N_i$ is compact, $W_i$ is a neighborhood of $E_i$.
		
		Thus the complement $\overline M:=M\setminus\bigcup_{i=1}^{m}W_i$ is a compact manifold with boundary $\bigsqcup_{i=1}^{m}N_i$. In a compatible smooth structure, its interior is diffeomorphic to $M$.
	\end{proof}
	
	Following Eberlein~\cite[Lemma~3.3]{eberlein1980lattices}, we next use these end neighborhoods to identify the parabolic fixed points of $\Gamma$.
	\begin{lemma}\label{lem:parabolic-fixed-points-cuspidal}
		Under the hypotheses of Theorem~\ref{thm:visibility-end-structure}, let $\xi_1,\ldots,\xi_m\in X(\infty)$ be the centers of the corresponding horoballs. Then every parabolic fixed point $\eta\in X(\infty)$ of $\Gamma$ lies in the $\Gamma$-orbit of some $\xi_i$.
	\end{lemma}
	
	\begin{proof}
		Let $\varphi\in\Gamma$ be parabolic with fixed point $\eta\in X(\infty)$. Put $K=M\setminus\bigcup_i W_i$, which is compact by Theorem~\ref{thm:visibility-end-structure}. Choose $\delta>0$ such that $\inj\ge\delta$ on $K$. By \cite[Theorem~1.3]{wu2018translation}, $\ell(\varphi)=0$, and hence there exists $x\in X$ with $d_\varphi(x)<2\delta$.
		
		Since $\varphi \ne 1$, the segment $[x, \varphi x]$ projects to a noncontractible loop of length strictly less than $2\delta$. If this loop met $K$ at some point $y \in K$, its length would be at least $2\inj(y) \ge 2\delta$ by \eqref{eq:inj-deck-displacement}, a contradiction. Hence the projected loop lies inside some $W_i$, so its lift $[x, \varphi x]$ is contained in $\gamma \operatorname{Int} B_i$ for some $\gamma \in \Gamma$. Notice that the horoballs $\gamma B_i$ and $\varphi \gamma B_i$ both contain $\varphi x$ and therefore coincide by precise invariance. Consequently, $\varphi$ fixes $\gamma \xi_i$, and Theorem~\ref{classify}(1) gives $\eta = \gamma \xi_i$.
	\end{proof}
	
	Under a strictly negative upper bound on curvature, Eberlein~\cite[Corollary~3.3]{eberlein1980lattices} showed that maximal virtually nilpotent subgroups coincide with non-trivial stabilizers at infinity. In the visibility setting, Theorem~\ref{thm:visibility-end-structure} gives the same picture.
	
	\begin{corollary}
		\label{cor:maximal-virtually-nilpotent}
		In the setting of Theorem~\ref{thm:visibility-end-structure}, the maximal virtually nilpotent subgroups of $\Gamma$ are precisely the non-trivial stabilizers $\Gamma_\eta$, $\eta\in X(\infty)$. Moreover, each such stabilizer is finitely generated.
	\end{corollary}
	
	\begin{proof}
		Fix \(\eta\in X(\infty)\) with \(\Gamma_\eta\ne\{1\}\). We first show that $\Gamma_\eta$ is finitely generated and virtually nilpotent. If $\Gamma_\eta$ contains a hyperbolic element, it is infinite cyclic by Lemma~\ref{visible hyperbolic elements}. Otherwise, all non-trivial elements of $\Gamma_\eta$ are parabolic. Lemma~\ref{lem:parabolic-fixed-points-cuspidal} then gives $\eta=\gamma\xi_i$ for some $\gamma\in\Gamma$ and some $i$. Hence $\Gamma_\eta=\gamma\Gamma_{\xi_i}\gamma^{-1}$, and the claim follows from Lemma~\ref{lem:infranil-homeo}.
		
		By Lemma~\ref{virtually nilpotent visible}, $\Gamma_\eta$ is a maximal virtually nilpotent subgroup. Conversely, let $A$ be a maximal virtually nilpotent subgroup. Pick a nontrivial element $a\in A$ and a point $\eta\in\Fix(a)$. Then Lemma~\ref{virtually nilpotent visible} yields $A\subseteq\Gamma_\eta$. Since $\Gamma_\eta$ is virtually nilpotent, the maximality of $A$ forces $A=\Gamma_\eta$, which completes the proof.
	\end{proof}

	\subsection{Ends and hyperbolization in dimension 3} \label{subsec:three-dimensional-ends}
	
	Throughout this subsection, let $M$ be a $3$-dimensional $\RCD(K,N)\cap\CBA(0)$ manifold with $\inj(M)\to 0$.
	Let $\pi\colon X\to M$ be its universal covering with deck transformation group $\Gamma$.
	
	We start with a quick observation on translation lengths in end subgroups.
	
	\begin{lemma}\label{lem:end-subgroup-lengths}
		Let $E\subset M$ be a closed, unbounded, path-connected set with compact boundary.
		Let $\widetilde E$ be a connected component of $\pi^{-1}(E)$ and let
		$P=\{\gamma\in\Gamma : \gamma\widetilde E=\widetilde E\}$ be its stabilizer. Then every finite-index subgroup $A\le P$ satisfies
		\begin{equation}\label{eq:end-subgroup-lengths}
			\inf_{a\in A\setminus\{1\}}\ell(a)=0.
		\end{equation}
	\end{lemma}
	
	\begin{proof}
		Pick a sequence $q_j\to\infty$ in $E$. By \eqref{eq:inj-deck-displacement}, there exist noncontractible loops $c_j$ based at $q_j$ with $\length(c_j)\to 0$.
		Since $\partial E$ is compact, $d_M(q_j,\partial E)\to\infty$, so $c_j$ is contained in $E$ for all sufficiently large $j$.
		Lifting $c_j$ to a path starting in $\widetilde E$ yields a nontrivial element $g_j\in P$.
		Because $A$ has finite index in $P$, for each large $j$ we can find $1\le k_j\le [P:A]$ with $g_j^{k_j}\in A$; since $\Gamma$ is torsion-free, $g_j^{k_j}\neq 1$.
		It follows that
		\[
		\ell(g_j^{k_j})\le k_j\,\length(c_j)\le [P:A]\,\length(c_j)\to 0,
		\]
		completing the proof.
	\end{proof}

	Recall that a $3$-manifold is \emph{irreducible} if every embedded $2$-sphere
	bounds a $3$-ball, and that a torus or Klein bottle in its boundary is \emph{incompressible}
	if its inclusion induces an injection on fundamental groups.

	\begin{lemma}\label{lem:three-dimensional-boundary}
		The following hold:
		\begin{enumerate}[(1)]
			\item If $M$ is noncompact, then $\Gamma$ is not virtually abelian.
			\item If $M$ is orientable, then $M$ is irreducible and $\|M\|<\infty$.
			\item If $M$ is homeomorphic to the interior of a compact $3$-manifold $\overline M$, then every
			component of $\partial\overline M$ is an incompressible torus or Klein bottle.
		\end{enumerate}
	\end{lemma}
	
	\begin{proof}
		For (1), suppose for contradiction that $M$ is noncompact and $\Gamma$ contains a finite-index
		abelian subgroup $A$. Since $X/A\to M$ is a finite cover, $\inj(X/A)\to0$
		by \eqref{eq:inj-finite-cover}. Thus there is an element $a\in A$ whose displacement
		function $d_a$ is nonconstant. Fix a nonempty proper closed sublevel set $C$ of $d_a$; because
		$A$ is abelian, $C$ is $A$-invariant. Pick $x\notin C$, set $o=\operatorname{Pr}_C x$, and extend
		the segment $[o,x]$ to a unit-speed ray $c$ starting at $o$. Along this ray, $\operatorname{Pr}_C c(t)=o$
		and $d(c(t),C)=t$ for all $t\ge 0$. Since $d(\cdot,C)$ descends to $X/A$, the projection of $c$
		escapes to infinity in $X/A$. On the other hand, the $A$-equivariance of $\operatorname{Pr}_C$
		yields $d_A(c(t))\ge d_A(o)>0$ for all $t\ge 0$, contradicting \eqref{eq:inj-deck-displacement}
		and $\inj(X/A)\to 0$.
		
		For (2), assume $M$ is orientable. By Proposition~\ref{prop:busemann_fcn_C1}, $X$ is homeomorphic
		to $H\times\R$ for some contractible surface $H$ without boundary. Hence $H\cong\R^2$ and
		$X\cong\R^3$, so $M$ is irreducible \cite[Proposition~1.6]{hatcher3manifolds}, as is any compact
		$3$-manifold with interior homeomorphic to $M$. Since $\inj(M)\to0$,
		Corollary~\ref{cor:simplicial-volume-thick-part} gives $\|M\|<\infty$.
		
		For (3), suppose that $M$ is homeomorphic to the interior of a compact $3$-manifold $\overline M$.
		In the orientable case, $\|M\|<\infty$ by (2), so the finiteness criterion
		\cite[Theorem~6.4]{loeh2008isomorphisms} implies that each component of $\partial\overline M$ has
		vanishing simplicial volume and must therefore be a sphere or a torus. A spherical boundary
		component would admit a simply connected end collar, which is ruled out by
		\eqref{eq:end-subgroup-lengths}. Likewise, if a torus boundary component were compressible, the
		irreducible manifold $\overline M$ would be a solid torus \cite[Section~1.2]{hatcher3manifolds},
		contradicting (1).
		
		If $M$ is nonorientable, the orientable case applies to its orientation double cover.
		Each boundary component of $\overline M$ is then covered by an incompressible torus and is
		therefore a torus or Klein bottle. Incompressibility follows by lifting a null-homotopy to the cover.
	\end{proof}

	\begin{proof}[Proof of Theorem~\ref{thm:three-dimensional-ends}]
		The implication $(2)\Rightarrow(3)$ is given by Theorem~\ref{thm:finite-topological-type},
		while $(3)\Rightarrow(1)$ is immediate since a compact smooth manifold is homotopy equivalent to its interior.
		
		To prove $(1)\Rightarrow(2)$, suppose that $\Gamma$ is finitely generated, and assume first
		that $M$ is open and orientable. By Lemma~\ref{lem:three-dimensional-boundary}, $M$ is
		irreducible, $\|M\|<\infty$, and $\Gamma$ is not virtually abelian. Choose a compact submanifold $K$ in the exhaustion given by \cite[Proposition~3.5]{bargagnati2022simplicial} large enough that $\pi_1(K)\to\Gamma$ is surjective. Since $\Gamma$ is not cyclic, $K$ cannot be a solid torus, so $\partial K$ consists of incompressible tori in $M$. By the definition of an exhaustion in \cite{bargagnati2022simplicial}, every component of $M\setminus\operatorname{Int}K$ is unbounded.
		
		Let $\widetilde E$ be a component of $\pi^{-1}(M\setminus\operatorname{Int}K)$, and let $\widetilde S$ be a boundary component of $\widetilde E$. Because the torus $\pi(\widetilde S)$ is incompressible in $M$, $\widetilde S$ is its universal cover, hence a properly embedded topological plane in $X\cong\R^3$. In particular, $\widetilde S$ separates $X$. Since $\pi_1(K)\to\Gamma$ is surjective, $\pi^{-1}(\operatorname{Int}K)$ is connected and therefore lies on one side of $\widetilde S$. The other side is disjoint from $\pi^{-1}(K)$ and must coincide with $\operatorname{Int}\widetilde E$, so $\partial\widetilde E=\widetilde S$. Any deck transformation preserving $\widetilde S$ also preserves the side containing $\pi^{-1}(\operatorname{Int}K)$, which shows that $\widetilde S$ and $\widetilde E$ have the same stabilizer $P\cong\pi_1\bigl(\pi(\widetilde S)\bigr)\cong\Z^2$.
		
		Now let $f\colon(\mathbb T^2,h)\to M$ be a totally geodesic isometric immersion of a flat torus. Its lift $\widetilde f\colon\R^2\to X$ is an isometric embedding, so $f_*$ is injective and $A=f_*\pi_1(\mathbb T^2)$ acts by translations on the flat plane $F=\widetilde f(\R^2)$. By Proposition~\ref{prop:convex-projection}, $\operatorname{Pr}_F$ is $A$-equivariant and $1$-Lipschitz. Consequently, every $a\in A$ attains its translation length on $F$, and in particular $\ell(a)\ge 2\inj(\mathbb T^2,h)$ for all $a\ne 1$. We claim that $f(\mathbb T^2)\cap K\neq\varnothing$. Otherwise, $F$ is contained in some component $\widetilde E$ of $\pi^{-1}(M\setminus\Int K)$. Since $A$ preserves $F$, it also preserves $\widetilde E$, so $A\le P$. Because $A\cong P\cong\Z^2$, the subgroup $A$ has finite index in $P$, contradicting \eqref{eq:end-subgroup-lengths}.
		
		If $M$ is closed, we simply set $K=M$. In either case, we can pick a point $x\in\mathbb T^2$ with $f(x)\in K$. A shortest noncontractible loop in $(\mathbb T^2,h)$ based at $x$ has length at most $2\diam(\mathbb T^2,h)$, and its image under $f$ remains noncontractible in $M$. Therefore,
		\[
		\diam(\mathbb T^2,h)\ge\inj_M(f(x))\ge\min_{q\in K}\inj_M(q)>0.
		\]
		
		If $M$ is nonorientable, we pass to its orientation double cover $\widehat M$, which still
		has finitely generated fundamental group and satisfies $\inj(\widehat M)\to 0$. Let
		$\widehat\delta>0$ be the diameter lower bound just established for $\widehat M$. Given any
		totally geodesic isometric immersion $f\colon(\mathbb T^2,h)\to M$, write $(\mathbb T^2,h)=\R^2/\Lambda$.
		Since $f_*(2\Lambda)$ preserves orientation, the composite $\R^2/(2\Lambda)\to\mathbb T^2\xrightarrow{f}M$ lifts to $\widehat M$. This lift is still a totally geodesic isometric immersion, and its domain has twice the diameter of $(\mathbb T^2,h)$, so $\widehat\delta/2$ gives the desired bound on $M$.
		
		Finally, the assertion about $\partial\overline M$ follows directly from
		Lemma~\ref{lem:three-dimensional-boundary}, as the boundary of an orientable manifold is
		orientable.
	\end{proof}

	\begin{lemma}\label{lem:peripheral-tori}
		Let $M$ be the interior of a compact $3$-manifold $\overline{M}$, and let $A \le \Gamma$ be a subgroup isomorphic to $\Z^2$. 
		Then $A$ is conjugate to $f_*\pi_1(\mathbb T^2)$ for some totally geodesic isometric immersion
		$f\colon(\mathbb T^2,h)\to M$ of a flat torus if and only if $A$ is not conjugate into
		$\pi_1(S)$ for any boundary component $S$ of $\overline M$.
	\end{lemma}
	
	\begin{proof}
		By Lemma~\ref{lem:three-dimensional-boundary}(3), each boundary
		component $S$ is an incompressible torus or Klein bottle.
		We thus regard $\pi_1(S)$ as a subgroup of $\Gamma$ up to conjugacy.
		For any collar $E \subset M$ of the corresponding end,
		each component of $\pi^{-1}(E)$ has stabilizer conjugate to $\pi_1(S)$.
		
		Suppose first that $A$ is conjugate into $\pi_1(S)$ for some boundary component $S$, and let $E \subset M$ be a closed collar of the corresponding end. Let $P$ be the stabilizer of a component of $\pi^{-1}(E)$.
		After conjugating $A$, we may assume $A\le P$. Since $A\cong\Z^2$ and $P$ is virtually $\Z^2$,
		$A$ has finite index in $P$. By~\eqref{eq:end-subgroup-lengths}, $A$ contains nontrivial elements of arbitrarily small translation length. As in the proof of Theorem~\ref{thm:three-dimensional-ends}, this rules out a totally geodesic flat torus realizing $A$, which would give a positive lower bound on the translation lengths.
		
		Conversely, suppose $A$ is not realized by such a torus. By Proposition~\ref{prop:rank-two-flat-torus}, $A$ contains a parabolic element $g$. For each $u > \ell(g)$, the sublevel set $C_u = \{d_g \le u\}$ is nonempty, convex, and $A$-invariant. We claim that the projection of $C_u$ to $M$ leaves every compact subset as $u \downarrow \ell(g)$. Otherwise, there exist a sequence $\{x_n\}$ in $X$ with $d_g(x_n) \to \ell(g)$ and elements $\gamma_n \in \Gamma$ such that $y_n = \gamma_n x_n$ stays in a compact subset $K \subset X$. Setting $g_n = \gamma_n g \gamma_n^{-1}$, we have $d_{g_n}(y_n) = d_g(x_n) \to \ell(g)$. Since $\Gamma$ acts properly, $\{g_n\}$ takes only finitely many values. Passing to a subsequence, $g_n = \alpha$ is constant and $y_n \to y \in K$, so $d_\alpha(y) = \ell(\alpha)$, contradicting that $g$ is parabolic.
		
		In particular, $M$ is noncompact. Fix disjoint open collars of the ends of $M$ whose complement is compact. For $u$ sufficiently close to $\ell(g)$, the connected set $C_u$ lies in a component of the preimage of these collars. Since $C_u$ is $A$-invariant, $A$ preserves this component and is therefore conjugate into $\pi_1(S)$ for the corresponding boundary component $S$.
	\end{proof}

	We are ready to prove our hyperbolization theorem (Theorem~\ref{thm:three-dimensional-hyperbolization}). The proof  uses two results on
	hyperbolic $3$-manifolds from \cite{aschenbrenner2015groups}.
	Recall that a compact $3$-manifold $N$ is \emph{atoroidal} if every
	$\pi_1$-injective map $\mathbb T^2\to N$ is homotopic into $\partial N$.
	
	\begin{proof}[Proof of Theorem~\ref{thm:three-dimensional-hyperbolization}]
		Suppose that $M$ admits no totally geodesic, isometrically immersed flat $2$-torus.
		The diameter condition in Theorem~\ref{thm:three-dimensional-ends} then holds vacuously, so $M$ admits a smooth compactification $\overline M$.
		Assume first that $M$ is orientable. By Lemma~\ref{lem:three-dimensional-boundary}, $\overline M$ is irreducible and every boundary component is an incompressible torus.
		Moreover, $\Gamma$ is infinite: if $M$ is closed, its universal cover $X \cong \R^3$ is noncompact; if $\partial\overline M \ne \varnothing$, then $\Gamma$ contains the fundamental group of a boundary torus.
		
		To see that $\overline M$ is atoroidal, let $f \colon \mathbb T^2 \to \overline M$ be a $\pi_1$-injective map.
		By Lemma~\ref{lem:peripheral-tori}, a conjugate of $f_*\pi_1(\mathbb T^2)$
		is contained in $\pi_1(T)$ for some boundary torus $T$.
		Choose a map $g\colon\mathbb T^2\to T$ inducing the resulting homomorphism
		$\pi_1(\mathbb T^2)\to\pi_1(T)$. Viewed as maps into $\overline M$, $f$ and $g$
		induce conjugate homomorphisms on fundamental groups. Since $\overline M$ is
		aspherical, $f$ is homotopic to $g$, whose image lies in $T\subset\partial \overline M$.
		
		Finally, the exceptional cases in the hyperbolization theorem \cite[Theorem~1.7.5]{aschenbrenner2015groups} all have noncompact interior and virtually abelian fundamental group, which is ruled out by Lemma~\ref{lem:three-dimensional-boundary}(1).
		Hence $M$ admits a complete finite-volume hyperbolic metric.
		
		If $M$ is nonorientable, let $\widehat M \to M$ be its orientation double cover.
		Then $\inj(\widehat M) \to 0$, and any totally geodesic, isometrically immersed flat $2$-torus in $\widehat M$ projects to one in $M$, so the orientable case applies to $\widehat M$.
		Since this cover extends to $\overline M$, it follows from \cite[Theorems~H and~5.5]{dinkelbach2009equivariant} that $\widehat M$ admits a complete finite-volume hyperbolic metric invariant under the deck transformation, which descends to $M$.
		
		Conversely, suppose that $M$ admits a complete finite-volume hyperbolic metric. We may assume that $M$ is
		orientable, since any totally geodesic isometric immersion of a flat $2$-torus for the given metric lifts to the
		orientation double cover after passing to a cover of the torus of degree $\le2$. By \cite[Theorem~1.7.2]{aschenbrenner2015groups}, if $A\le\Gamma$ is isomorphic to $\Z^2$,
		then a conjugate of $A$ is contained in $\pi_1(T)$ for some cusp torus $T$.
		Applying Lemma~\ref{lem:peripheral-tori} to the compactification
		by cusp tori rules out a totally geodesic isometric immersion of a flat torus.
	\end{proof}

	\section{Simplicial Volume of Non-positively Curved RCD Spaces}\label{sec:simplicial volume}
	
	In this section, we prove our results on simplicial volume (Theorems~\ref{main thm-visibility simplicial volume} and~\ref{main thm-simplicial volume}) and degree estimates (Theorem~\ref{main thm-degree theorem}). In the proofs concerning simplicial volume, we may assume that $M$ is oriented, since passing to the orientation double cover preserves the hypotheses and doubles both the Riemannian volume and the simplicial volumes involved.
	
	\subsection{Relative Hyperbolicity and Positive Simplicial Volume}\label{sec:positive-simplicial-volume}
	
	We first establish the equality in Theorem~\ref{main thm-visibility simplicial volume}.

	\begin{proposition}\label{prop:visibility-simplicial-volume-comparison}
		Let $(M,d_M,\mathfrak m_M)$ be an $n$-dimensional $\RCD(K,N) \cap \CBA(0)$ manifold with $n\ge 2$ and $\inj(M)\to 0$ whose universal cover is a visibility space, and let $\overline M$ be the compactification given by Theorem~\ref{main thm-finite ends}. Then
		\[
		\|M\| = \|\overline{M}, \partial\overline{M}\| < \infty.
		\]
		Moreover, if $\vol(M)<\infty$, then $\|(M,d_M)\|_{\mathrm{Lip}} = \|M\| \le C(K,N)\vol(M)$.
	\end{proposition}
	
	\begin{proof}
		By Theorem~\ref{main thm-finite ends}, each component of $\partial\overline M$ has amenable fundamental group, so the first part of Theorem~\ref{thm:amenable boundary} gives $\|M\|=\|\overline M,\partial\overline M\|<\infty$.
		
		Now assume that $\vol(M)<\infty$. Applying Theorem~\ref{smoothing thm} and rescaling, we obtain a complete smooth Riemannian metric $h$ on $M$ with $|\sec_h|\le 1$ and $L^{-1}d_M\le d_h\le Ld_M$ for some constant $L=L(K,N)$. By Theorem~\ref{thm:gromov_lip},
		\[
		\|(M,h)\|_{\mathrm{Lip}} \le C(n)\vol_h(M) \le C(K,N)\vol(M) < \infty.
		\]
		Since $h$ is a smooth Riemannian metric on $M$ with $\|(M,h)\|_{\mathrm{Lip}}<\infty$, the second part of Theorem~\ref{thm:amenable boundary} implies $\|M\|=\|(M,h)\|_{\mathrm{Lip}}$. Finally, by the bi-Lipschitz invariance of the Lipschitz simplicial volume, we conclude that
		\[
		\|(M,d_M)\|_{\mathrm{Lip}} = \|(M,h)\|_{\mathrm{Lip}} = \|M\| \le C(K,N)\vol(M). \qedhere
		\]
	\end{proof}

	To prove the positivity assertion in Theorem~\ref{main thm-visibility simplicial volume}, we first recall the following definitions from \cite[Section~6 and Definition~1]{bowditch2012relativelyhyperbolic}.
	
	\begin{definition}[Convergence action]\label{def:convergence-action}
		An action of a group $\Gamma$ by homeomorphisms on a compact metrizable space $Z$ is a \emph{convergence action} if every sequence of distinct elements in $\Gamma$ admits a subsequence $\gamma_j$ and points $a,b\in Z$, not necessarily distinct, such that $\gamma_j z\to a$ uniformly on compact subsets of $Z\setminus\{b\}$.
	\end{definition}
	
	\begin{definition}[Geometric finiteness]\label{def:geometrically-finite-action}
		For a convergence action $\Gamma\curvearrowright Z$, a point $\eta\in Z$ is \emph{conical} if there are pairwise distinct elements $\gamma_j\in\Gamma$ and points $a,b\in Z$ with $a\ne b$ such that $\gamma_j\eta\to a$,
		and for every compact $K\subset Z\setminus\{\eta\}$,
		\[
		\gamma_j z\to b\quad\text{uniformly for }z\in K.
		\]
		A point $\xi\in Z$ is \emph{bounded parabolic} if its stabilizer is infinite and acts properly discontinuously and cocompactly on $Z\setminus\{\xi\}$. The action is \emph{geometrically finite} if every point of $Z$ is conical or bounded parabolic. For a geometrically finite action, the \emph{maximal parabolic subgroups} of $\Gamma$ are precisely the stabilizers of bounded parabolic points.
	\end{definition}
	
	Let $\Gamma$ be a finitely generated group and $\mathcal P$ a finite family of infinite finitely generated subgroups. Following \cite[Definition~1]{bowditch2012relativelyhyperbolic}, we say that $\Gamma$ is \emph{hyperbolic relative to $\mathcal P$} (or to the family of all conjugates of its members) if it admits a properly discontinuous isometric action on a proper Gromov hyperbolic geodesic space $Y$ such that the induced action on $Y(\infty)$ is geometrically finite and the maximal parabolic subgroups are precisely the conjugates of the members of $\mathcal P$. When $\mathcal P=\varnothing$, this means that $\Gamma$ is word-hyperbolic.
	
	We will use the following criterion of relatively hyperbolic groups by Yaman \cite{yaman2004topological}.
	
	\begin{theorem}[{\cite[Theorem~0.1]{yaman2004topological}}] \label{thm:yaman-relative-hyperbolicity}
		Let $\Gamma$ act as a geometrically finite convergence group on a nonempty compact metrizable space $Z$ without isolated points. Assume that there are finitely many $\Gamma$-orbits of bounded parabolic points and that every maximal parabolic subgroup is finitely generated. Then $\Gamma$ is hyperbolic relative to the family of its maximal parabolic subgroups.
	\end{theorem}
	
	\begin{proposition}\label{prop:visibility-relative-hyperbolic-pair}
		Let $(M,d_M,\mathfrak m_M)$ be an $n$-dimensional $\RCD(K,N)\cap\CBA(0)$ manifold with $n\ge2$. Suppose that $\inj(M)\to0$ and that the universal cover $X$ is a visibility space. Then the group $\Gamma\cong\pi_1(M)$ is hyperbolic relative to
		\[
		\mathcal P=\{\Gamma_{\xi_1},\ldots,\Gamma_{\xi_m}\},
		\]
		where $\xi_1,\ldots,\xi_m$ are the horoball centers in Theorem~\ref{thm:visibility-end-structure}. In the compact case, $\mathcal P=\varnothing$ and $\Gamma$ is word-hyperbolic.
	\end{proposition}
	
	\begin{proof}
		Set $Z=X(\infty)$ and fix $o\in X$. Since $X$ is proper, its cone compactification $X\cup Z$ is compact and metrizable. Given a sequence of distinct elements $\gamma_j\in\Gamma$, up to a subsequence, we have $\gamma_j o\to a\in Z$ and $\gamma_j^{-1}o\to b\in Z$. Lemma~\ref{thm:contraction property} then shows that $\Gamma$ acts on $Z$ as a convergence action. Also, the space $Z$ has no isolated points. Indeed, given a ray $c$ from $o$, one can choose rays $c_j$ from $o$ intersecting $B_1(c(j))\setminus c([0,\infty))$. Then $c_j(\infty)\ne c(\infty)$ for all $j$, and $\CAT(0)$ convexity implies $c_j(\infty)\to c(\infty)$.
		
		Let $B_i$ and $W_i$ be the horoballs and end neighborhoods given by Theorem~\ref{thm:visibility-end-structure}, with both families empty when $M$ is compact. Set $P_i=\Gamma_{\xi_i}$ and $H_i=\partial B_i$. By Lemma~\ref{lem:infranil-homeo}, $P_i$ is infinite and finitely generated, and $H_i/P_i$ is compact. Choose a compact set $F_i\subset H_i$ with $P_iF_i=H_i$. Define
		\[
		C_i=\{\ell(-\infty)\in Z \mid \ell\colon\mathbb R\to X \text{ is a line with } \ell(0)\in F_i,\ \ell(\infty)=\xi_i\}.
		\]
		Since $F_i$ is compact, one can show that $C_i$ is compact in $Z\setminus\{\xi_i\}$. By visibility condition, every $\eta\in Z\setminus\{\xi_i\}$ is joined to $\xi_i$ by a line crossing $H_i$. It follows from $P_iF_i=H_i$ that $P_iC_i=Z\setminus\{\xi_i\}$, and hence $P_i$ acts cocompactly on $Z\setminus\{\xi_i\}$.
		
		Since $P_i$ preserves the horosphere through $o$, Lemma~\ref{lem:converge to boundary} gives $p_j^{\pm1}o\to\xi_i$ for every sequence of distinct elements $p_j\in P_i$. By Lemma~\ref{thm:contraction property}, $p_jz\to\xi_i$ uniformly on each compact set $K\subset Z\setminus\{\xi_i\}$, so $p_jK\cap K=\varnothing$ for all sufficiently large $j$. Thus $P_i$ acts properly discontinuously on $Z\setminus\{\xi_i\}$, and $\xi_i$ is bounded parabolic.
		
		Now let $\eta\in Z$ lie outside the $\Gamma$-orbits of the $\xi_i$, and we want to show that $\eta$ is conical. Since $M\setminus\bigcup_iW_i$ is compact, choose a compact set $Q\subset X$ whose $\Gamma$-translates cover
		\[
		Y:=X\setminus\bigcup_{\gamma\in\Gamma}\bigcup_{i=1}^m\gamma\Int(B_i).
		\]
		Let $c$ be the ray from $o$ to $\eta$. We claim that there is a sequence $t_j\to\infty$ such that $c(t_j)\in Y$. Otherwise, there exists $T>0$ such that $c([T,\infty))\subset\gamma\Int(B_i)$ for some $\gamma\in\Gamma$ and $1\le i\le m$. Then Lemma~\ref{lem:converge to boundary} gives $\eta=\gamma\xi_i$, contrary to the choice of $\eta$. 
		
		Thus, for each $j$, we can choose $\gamma_j\in\Gamma$ such that $\gamma_jc(t_j)\in Q$.
		Passing to a subsequence if necessary, we may assume that these $\gamma_j$ are pairwise distinct and that the shifted rays
		\[
		s\longmapsto\gamma_jc(t_j+s),\qquad s\ge-t_j,
		\]
		converge locally uniformly to a geodesic line $\ell:\R\to X$. In the cone topology, it follows that
		\[
		\gamma_jo\to\ell(-\infty) \qquad\text{and}\qquad \gamma_j\eta\to\ell(\infty).
		\]
		Since $d(\gamma_j^{-1}o,c(t_j))$ is bounded, we also have $\gamma_j^{-1}o\to\eta$. Because $\ell$ has distinct endpoints at infinity, Lemma~\ref{thm:contraction property} shows that $\eta$ is conical. Thus the action of $\Gamma$ on $Z$ is geometrically finite, and it remains to classify its maximal parabolic subgroups up to conjugacy.
		
		Now let $\xi$ be a bounded parabolic point. The stabilizer $\Gamma_\xi$ acts properly discontinuously on $Z\setminus\{\xi\}$ and therefore contains no hyperbolic element. By Lemma~\ref{lem:parabolic-fixed-points-cuspidal}, $\xi$ lies in the $\Gamma$-orbit of some $\xi_i$, so $\Gamma_\xi$ is conjugate to $\Gamma_{\xi_i}$.
		
		Furthermore, the $\xi_i$ lie in pairwise distinct $\Gamma$-orbits: if $\gamma\xi_i=\xi_j$ with $i\ne j$, then $\gamma\Int(B_i)\cap\Int(B_j)\ne\varnothing$, contradicting $W_i\cap W_j=\varnothing$. Thus $\mathcal P$ meets every conjugacy class of maximal parabolic subgroups, so $\Gamma$ is hyperbolic relative to $\mathcal P$ by Theorem~\ref{thm:yaman-relative-hyperbolicity}.
	\end{proof}
	
	Now, we prove the positivity of simplicial volume.
	
	\begin{theorem}\label{thm:positive-simplicial-volume-visibility}
		Let $(M,d_M,\mathfrak m_M)$ be an $n$-dimensional $\RCD(K,N)\cap\CBA(0)$ manifold with $n\ge2$ and $\inj(M)\to0$. If the universal cover $X$ of $M$ is a visibility space, then $\|M\|>0$.
	\end{theorem}
	
	\begin{proof}
		Let $\Gamma\cong\pi_1(M)$ be the deck transformation group acting on $X$. Suppose first that $M$ is non-compact. The compactification $\overline M$ from Theorem~\ref{thm:visibility-end-structure} is homotopy equivalent to $M$, so it is also aspherical. By Proposition~\ref{prop:visibility-simplicial-volume-comparison}, we are reduced to showing that $\|\overline M,\partial\overline M\|>0$.
		
		Let $\mathcal P$ be the collection of stabilizers in Proposition~\ref{prop:visibility-relative-hyperbolic-pair}. Since $\Gamma\cong\pi_1(\overline M)$ is finitely presented and every subgroup in $\mathcal P$ is finitely generated, \cite[Theorem~3.25]{grovesmanning2008dehn} implies that $(\Gamma,\mathcal P)$ is a relatively hyperbolic pair in the sense of \cite[Definition~3.5]{franceschini2018bounded}.
		
		The description of the ends identifies each boundary component $N_i$ of $\overline M$ with $H_i/\Gamma_{\xi_i}$, where $H_i=\partial B_i$. Each $N_i$ is aspherical, since $H_i$ is contractible, and its inclusion into $\overline M$ induces $\Gamma_{\xi_i}\hookrightarrow\Gamma$. Thus $(\overline M,\partial\overline M)$ is a classifying pair for $(\Gamma,\mathcal P)$ in the sense of \cite[Definition~7.3]{franceschini2018bounded}. Since $n\ge2$, \cite[Theorem~7.4]{franceschini2018bounded} gives $\|\overline M,\partial\overline M\|>0$.
		
		If $M$ is compact, Proposition~\ref{prop:visibility-relative-hyperbolic-pair} shows that $\Gamma$ is word-hyperbolic. Thus $(\Gamma,\{\{1\}\})$ is a relatively hyperbolic group-pair in the sense of \cite[Definition~3.5]{franceschini2018bounded}. Applying \cite[Theorem~7.4]{franceschini2018bounded} to the classifying pair $(M,\{p\})$, where $p\in M$, gives $\|M\|\ge\|[M,\{p\}]\|>0$.
	\end{proof}
	
	Combining Proposition~\ref{prop:visibility-simplicial-volume-comparison} with Theorem~\ref{thm:positive-simplicial-volume-visibility} proves Theorem~\ref{main thm-visibility simplicial volume}.
	
	\begin{remark}
		The preceding proof shows that the $\RCD$ assumption is unnecessary in the closed case: any closed $n$-manifold with $n\ge2$ carrying a $\CBA(0)$ length metric whose universal cover is a visibility space has positive simplicial volume; compare \cite{cao2008minimal}.
	\end{remark}
	
	Corollary~\ref{cor:no-ricci-nonnegative-metric} now follows from
	Theorem~\ref{thm:positive-simplicial-volume-visibility}: the first
	assertion uses the vanishing theorem of Cucinotta--Magnabosco--Semola \cite[Theorem~1.7]{cucinotta2026new}, and the second uses
	Gromov's isolation theorem \cite[p.~14]{gromov1982volume}.
	For nonorientable $M$, we apply these results to the orientation
	double cover and halve the dimensional constant.
	
	\subsection{Volume Bounds and Degree Estimates}\label{sec:volume-degree-estimates}
	
	We use Thurston's straightening construction and its extension by Yamaguchi \cite{thurston2022geometry,gromov1982volume,yamaguchi1997simplicial}. Let $\Delta^k$ be the standard simplex with vertices $e_0,\dots,e_k$, and let $v_0,\dots,v_k$ be points in a $\CAT(0)$ space $X$. The \emph{straight simplex} $[v_0,\dots,v_k]\colon\Delta^k\to X$ is defined inductively. Set $[v_0]\equiv v_0$. For $k\ge1$, regard $\Delta^{k-1}$ as the face of $\Delta^k$ opposite $e_k$ and define
	\[
	[v_0,\dots,v_k]\bigl((1-s)Q+se_k\bigr):=\gamma_Q(s),
	\qquad Q\in\Delta^{k-1},\quad 0\leq s\leq1,
	\]
	where $\gamma_Q\colon[0,1]\to X$ is the unique constant-speed geodesic from $[v_0,\dots,v_{k-1}](Q)$ to $v_k$.
	
	Let $M$ be a complete $\CBA(0)$ space with universal covering map $\pi\colon X\to M$. By Theorem~\ref{Hadamard}, $X$ is $\CAT(0)$. A singular simplex in $M$ is \emph{straight} if it is the projection of a straight simplex in $X$. Such simplices are Lipschitz by the $\CAT(0)$ comparison inequality.
	
	\begin{definition}[Straightening]
		Given a singular simplex $\sigma\colon\Delta^k\to M$, choose a lift $\tilde\sigma$ to $X$ and let $\bar\sigma$ be the straight simplex with ordered vertices $\tilde\sigma(e_0),\dots,\tilde\sigma(e_k)$. The \emph{straightening} of $\sigma$ is defined by
		\[
		\operatorname{str}(\sigma):=\pi\circ\bar\sigma.
		\]
		Extending linearly gives a map $\operatorname{str}\colon C_*(M)\to C_*(M)$.
	\end{definition}
	
	Since deck transformations preserve straight simplices, the definition of straightening is independent of the chosen lift. Compatibility with restriction to faces makes $\operatorname{str}$ a chain map. It does not increase the $\ell^1$-norm and is chain homotopic to the identity via the canonical geodesic homotopy.
	
	Following \cite{yamaguchi1997simplicial}, we define the mass of a Lipschitz simplex $\sigma\colon\Delta^m\to Y$ in a metric space $Y$ by
	\[
	\operatorname{mass}(\sigma)
	:=
	\sup_T
	\sum_{\Delta_i\in T^{(m)}}
	\mathcal H^m\bigl(\sigma(\Delta_i)\bigr),
	\]
	where $T$ ranges over finite triangulations of $\Delta^m$. Overlapping subdivision images are counted with multiplicity. Moreover, for a Lipschitz singular chain $c=\sum_j a_j\sigma_j$, we set
	\[
	\operatorname{mass}(c):=\sum_j |a_j|\,\operatorname{mass}(\sigma_j).
	\]
	
	The proof of \cite[Theorem~3.5]{yamaguchi1997simplicial} gives the following mass estimate for straightened chains.
	
	\begin{theorem}[Yamaguchi]\label{thm:yamaguchi}
		Let $M$ be a complete $\CBA(-1)$ space. Then every singular $m$-chain $c$ in $M$, with $m\geq2$, satisfies
		\[
		\operatorname{mass}\bigl(\operatorname{str}(c)\bigr)
		\leq
		\frac{\pi}{(m-1)!}\lVert c\rVert_1.
		\]
	\end{theorem}

	We now prove Theorem~\ref{main thm-simplicial volume}, which we restate here for the reader's convenience.
	
	\begin{theorem}
		Let $M$ be an $n$-dimensional $\RCD(K,N)\cap\CBA(k)$ manifold with
		$n\geq2$ and $k<0$. Suppose that $\inj(M)\to0$. Then
		\[
		\|M\|\geq\frac{(n-1)!}{\pi}(-k)^{n/2}\vol(M).
		\]
		In particular, $\vol(M)<\infty$.
	\end{theorem}
	
	\begin{proof}
		Rescale to $k=-1$ and let $\pi\colon X\to M$ be the universal covering map. The $\CAT(-1)$ universal cover is a visibility space, so Theorem~\ref{thm:visibility-end-structure} supplies finitely many end neighborhoods of $M$ defined by projection of precisely invariant horoballs $B_i=\{b_i\leq0\}$ in $X$.
		
		For $t>0$, define
		\[
		\mathcal U_t:=\bigcup_i\pi\bigl(\{b_i\leq-t\}\bigr)
		\qquad\text{and}\qquad
		K_t:=M\setminus\operatorname{Int}(\mathcal U_t).
		\]
		Each $K_t$ is a compact manifold with boundary whose interior is diffeomorphic to $M$. Clearly, $K_s\subseteq K_t$ whenever $0<s<t$, and $\bigcup_{t>0} K_t=M$.
		
		By Theorem~\ref{thm:visibility-end-structure}, the pair $(M,\mathcal U_t)$ deformation retracts onto $(K_t,\partial K_t)$. Thus the inclusion induces an isomorphism
		\[
		i_*\colon H_n(K_t,\partial K_t)\to H_n(M,\mathcal U_t)
		\]
		that preserves the Gromov norm. Set $[M,\mathcal U_t]=i_*[K_t,\partial K_t]$. Since each boundary component of $K_t$ has amenable fundamental group, Theorem~\ref{thm:amenable boundary} gives
		\[
		\|[M,\mathcal U_t]\|=\|[K_t,\partial K_t]\|=\|M\|<\infty.
		\]
		
		Fix $t$ and let $z=\sum_j a_j\sigma_j\in C_n(M)$ represent $[M,\mathcal U_t]$, so that $\partial z$ is supported in $\mathcal U_t$. Since each component of $\pi^{-1}(\mathcal U_t)$ is a convex horoball, the geodesic homotopy from each simplex of $\partial z$ to its straightening remains in $\mathcal U_t$. Thus $z'=\operatorname{str}(z)=\sum_j a_j\sigma_j^*$, where $\sigma_j^*=\operatorname{str}(\sigma_j)$, represents the same relative fundamental class $[M,\mathcal U_t]$. Applying Yamaguchi's local-degree argument \cite[proof of Theorem~0.1]{yamaguchi1997simplicial} to $z'$ on $\operatorname{Int}K_t$ and using Theorem~\ref{thm:yamaguchi}, we obtain
		\[
		\vol(K_t)\leq\operatorname{mass}(z')
		\leq\frac{\pi}{(n-1)!}\,\lVert z\rVert_1.
		\]
		Taking the infimum over all such $z$ gives $\vol(K_t)\leq\frac{\pi}{(n-1)!}\|M\|$. Since $\vol(K_t)\to\vol(M)$ as $t\to\infty$, we obtain
		\[
		\vol(M)\leq\frac{\pi}{(n-1)!}\|M\|<\infty,
		\]
		which completes the proof.
	\end{proof}

	\begin{proof}[Proof of Corollary~\ref{main cor-simplicial and betti}]
		(1) Combining the Betti-number bound in Theorem~\ref{main thm-betti halfstrip} with Theorem~\ref{main thm-simplicial volume} gives the conclusion.
		
		(2) If $X$ is homeomorphic to $M$, then $\|X\|=\|M\|$ and $b_i(X)=b_i(M)$. The result follows from part (1) and Theorem~\ref{thm:gromov_ricci_bound}.
		
		(3) Combine the degree inequality $\|X\|\geq|\deg(f)|\,\|M\|$ from Proposition~\ref{prop:simplicial_volume_properties} with Theorems~\ref{thm:gromov_ricci_bound} and \ref{main thm-simplicial volume}.
	\end{proof}

	Theorems~\ref{main thm-simplicial volume} and~\ref{thm:gromov_ricci_bound} give the following lower bound for minimal volume.
	
	\begin{corollary}\label{cor:minvol-bound}
		Let $M$ be an $n$-dimensional $\RCD(K,N)\cap\CBA(k)$ manifold with
		$n\geq2$ and $k<0$. Suppose that $\inj(M)\to0$. Then
		\[
		(-k)^{n/2}\vol(M)
		\leq n\pi(n-1)^n\operatorname{Minvol}(M).
		\]
	\end{corollary}

	To obtain a degree estimate for maps to a product space, we use the following product inequality for Lipschitz simplicial volume. L\"oh and Sauer proved it for complete Riemannian manifolds of non-positive sectional curvature \cite{loehsauer2009degree}; Franceschini later removed the curvature assumption \cite{franceschini2016proportionality}.
	
	\begin{theorem}\label{thm:product inequality}
		If $(M,g_M)$ and $(N,g_N)$ are complete Riemannian manifolds, then
		\[
		\|M\|_{\mathrm{Lip}} \cdot \|N\|_{\mathrm{Lip}}\leq
		\|M \times N\|_{\mathrm{Lip}}.
		\]
	\end{theorem}
	
	\begin{remark}
		In the non-compact setting, the analogous product inequality fails in general for ordinary simplicial volume. Indeed, Gromov showed that the simplicial volume of any product of three open manifolds is zero \cite[Example~(a), p.~59]{gromov1982volume}, whereas there are products of two open manifolds with non-zero simplicial volume \cite[Example~5.5]{loehsauer2009degree}.
	\end{remark}
	
	Due to the smoothing theorem (Theorem~\ref{smoothing thm}), the product inequality also holds for $\RCD\cap\CBA$ manifolds.
	
	\begin{corollary}\label{cor:lipschitz-product-inequality-rcd}
		Let $(X_i,d_i,\mathfrak m_i)$ be $\RCD(K_i,N_i)\cap\CBA(k_i)$ manifolds for $i=1,2$. Then
		\[
		\|X_1\|_{\mathrm{Lip}}\cdot \|X_2\|_{\mathrm{Lip}}
		\le
		\|X_1\times X_2\|_{\mathrm{Lip}}.
		\]
	\end{corollary}
	
	This allows us to prove Theorem~\ref{main thm-degree theorem}.

	\begin{proof}[Proof of Theorem~\ref{main thm-degree theorem}]
		Since the injectivity radius at $(x_1,\dots,x_m)\in M$ is $\min_i \inj_{M_i}(x_i)$, fixing all coordinates other than $x_i$ shows that $\inj(M_i)\to 0$ for each $i$. Applying Proposition~\ref{prop:lipschitz_properties} and Corollary~\ref{cor:lipschitz-product-inequality-rcd} then gives
		\begin{align*}
			\|X\|_{\mathrm{Lip}} &\ge |\deg(f)| \, \|M_1 \times \dots \times M_m\|_{\mathrm{Lip}} \\
			&\ge |\deg(f)| \prod_{i=1}^m \|M_i\|_{\mathrm{Lip}} \\
			&\ge |\deg(f)| \prod_{i=1}^m \|M_i\|.
		\end{align*}
		Theorem~\ref{main thm-simplicial volume} bounds each $\|M_i\|$ from below by $C(n_i) \vol(M_i)$. Therefore
		\[
		\|X\|_{\mathrm{Lip}} \geq C(N)\cdot |\deg(f)| \vol(M).
		\]
		We then apply the smoothing theorem (Theorem~\ref{smoothing thm}) and the Lipschitz simplicial volume estimate (Theorem~\ref{thm:gromov_lip}) to $X$. This yields
		\[
		\|X\|_{\mathrm{Lip}} \leq C(K,N,k) \vol(X).
		\]
		Combining the two estimates for $\|X\|_{\mathrm{Lip}}$ proves the degree bound.
	\end{proof}

	\bibliographystyle{amsalpha}
	\bibliography{betti}

@incollection{sturm2003probability,
	title={Probability measures on metric spaces of nonpositive curvature},
	author={Sturm, Karl-Theodor},
	booktitle={Heat kernels and analysis on manifolds, graphs, and metric spaces},
	series={Contemporary Mathematics},
	volume={338},
	pages={357--390},
	publisher={American Mathematical Society},
	address={Providence, RI},
	year={2003}
}

@article {MR1384880,
	AUTHOR = {Alexander, Stephanie B and Bishop, Richard L},
	TITLE = {Comparison theorems for curves of bounded geodesic curvature
	in metric spaces of curvature bounded above},
	JOURNAL = {Differential Geom. Appl.},
	FJOURNAL = {Differential Geometry and its Applications},
	VOLUME = {6},
	YEAR = {1996},
	NUMBER = {1},
	PAGES = {67--86},
	ISSN = {0926-2245,1872-6984},
	MRCLASS = {53C21 (53C22)},
	MRNUMBER = {1384880},
	MRREVIEWER = {Zhongmin\ Shen},
	DOI = {10.1016/0926-2245(96)00008-3},
	URL = {https://doi.org/10.1016/0926-2245(96)00008-3},
}

@article{ambrosio2014metric,
	title={Metric measure spaces with {R}iemannian {R}icci curvature bounded from below},
	author={Ambrosio, Luigi and Gigli, Nicola and Savar{\'e}, Giuseppe},
	journal={Duke Mathematical Journal},
	volume={163},
	number={7},
	pages={1405--1490},
	year={2014},
	publisher={Duke University Press}
}

@article{ambrosio2014calculus,
	title={Calculus and heat flow in metric measure spaces and applications to spaces with {R}icci bounds from below},
	author={Ambrosio, Luigi and Gigli, Nicola and Savar{\'e}, Giuseppe},
	journal={Inventiones mathematicae},
	volume={195},
	number={2},
	pages={289--391},
	year={2014},
	publisher={Springer}
}

@book{burago2001course,
	title={A course in metric geometry},
	author={Burago, Dmitri and Burago, Yuri and Ivanov, Sergei},
	volume={33},
	year={2001},
	publisher={American Mathematical Society Providence}
}

@book{bridson2013metric,
	title={Metric spaces of non-positive curvature},
	author={Bridson, Martin R and Haefliger, Andr{\'e}},
	series={Grundlehren der Mathematischen Wissenschaften},
	volume={319},
	year={1999},
	publisher={Springer, Berlin}
}

@misc{alexander2019alexandrov,
	title={Alexandrov geometry: foundations},
	author={Alexander, Stephanie and Kapovitch, Vitali and Petrunin, Anton},
	year={2019},
	note={arXiv:1903.08539}
}

@book {MR0823981,
	AUTHOR = {Ballmann, Werner and Gromov, Mikhael and Schroeder, Viktor},
	TITLE = {Manifolds of nonpositive curvature},
	SERIES = {Progress in Mathematics},
	VOLUME = {61},
	PUBLISHER = {Birkh\"{a}user Boston, Inc., Boston, MA},
	YEAR = {1985},
	PAGES = {vi+263},
	ISBN = {0-8176-3181-X},
	MRCLASS = {53C20},
	MRNUMBER = {823981},
	MRREVIEWER = {Gudlaugur\ Thorbergsson},
	DOI = {10.1007/978-1-4684-9159-3},
	URL = {https://doi.org/10.1007/978-1-4684-9159-3},
}

@article{mader2023injectivity,
	title={The Injectivity Radius of Souls of {A}lexandrov Spaces},
	author={M{\"a}der-Baumdicker, Elena and Seidel, Jona},
	journal={The Journal of Geometric Analysis},
	volume={35},
	number={2},
	pages={40},
	year={2025},
	publisher={Springer}
}

@article{deng2020h,
	title={H{\"o}lder continuity of tangent cones in {RCD}({K,N}) spaces and applications to nonbranching},
	author={Deng, Qin},
	journal={Geometry \& Topology},
	volume={29},
	number={2},
	pages={1037--1114},
	year={2025},
	doi={10.2140/gt.2025.29.1037}
}

@article{kapovitch2020cd,
  title={C{D} meets {CAT}},
  author={Kapovitch, Vitali and Ketterer, Christian},
  journal={Journal f{\"u}r die reine und angewandte Mathematik (Crelles Journal)},
  volume={2020},
  number={766},
  pages={1--44},
  year={2020},
  publisher={De Gruyter}
}

@article{gromov1978manifolds,
	title={Manifolds of negative curvature},
	author={Gromov, Michael},
	journal={Journal of differential geometry},
	volume={13},
	number={2},
	pages={223--230},
	year={1978},
	publisher={Lehigh University}
}

@article{gromov1978almostflat,
	title={Almost flat manifolds},
	author={Gromov, M.},
	journal={Journal of Differential Geometry},
	volume={13},
	number={2},
	pages={231--241},
	year={1978},
	doi={10.4310/jdg/1214434488}
}

@article{sturm2006geometry,
	title={On the geometry of metric measure spaces. {I}},
	author={Sturm, Karl-Theodor},
	journal={Acta Math},
	volume={196},
	pages={65--131},
	year={2006}
}

@article{sturm2006geometry2,
	title={On the geometry of metric measure spaces. {II}},
	author={Sturm, Karl-Theodor},
	journal={Acta Math},
	volume={196},
	pages={133--177},
	year={2006}
}

@article{lott2009ricci,
	title={Ricci curvature for metric-measure spaces via optimal transport},
	author={Lott, John and Villani, C{\'e}dric},
	journal={Annals of Mathematics},
	volume={169},
	number={3},
	pages={903--991},
	year={2009},
	publisher={JSTOR}
}

@article{gigli2015differential,
	title={On the differential structure of metric measure spaces and applications},
	author={Gigli, Nicola},
	journal={Memoirs of the American Mathematical Society},
	volume={236},
	number={1113},
	pages={1--91},
	year={2015}
}

@book{villani2009optimal,
	title={Optimal transport: old and new},
	author={Villani, C{\'e}dric},
	volume={338},
	year={2009},
	publisher={Springer}
}

@article{brue2020constancy,
	title={Constancy of the dimension for {RCD}({K, N}) spaces via regularity of {L}agrangian flows},
	author={Bru{\'e}, Elia and Semola, Daniele},
	journal={Communications on Pure and Applied Mathematics},
	volume={73},
	number={6},
	pages={1141--1204},
	year={2020},
	publisher={Wiley Online Library}
}

@article{kapovitch2022structure,
	title={On the structure of {RCD} spaces with upper curvature bounds},
	author={Kapovitch, Vitali and Kell, Martin and Ketterer, Christian},
	journal={Mathematische Zeitschrift},
	volume={301},
	number={4},
	pages={3469--3502},
	year={2022},
	publisher={Springer}
}

@article{alexander1990hadamard,
	title={The {H}adamard-{C}artan theorem in locally convex metric spaces},
	author={Alexander, Stephanie B and Bishop, Richard L},
	journal={Enseign. Math.(2)},
	volume={36},
	number={3-4},
	pages={309--320},
	year={1990}
}

@misc{kapovitch2011structure,
	title={Structure of fundamental groups of manifolds with {R}icci curvature bounded below},
	author={Kapovitch, Vitali and Wilking, Burkhard},
	year={2011},
	note={arXiv:1105.5955}
}

@article{naber2016topology,
	title={Topology and {$\varepsilon$}-regularity theorems on collapsed manifolds with {R}icci curvature bounds},
	author={Naber, Aaron and Zhang, Ruobing},
	journal={Geometry \& Topology},
	volume={20},
	number={5},
	pages={2575--2664},
	year={2016},
	doi={10.2140/gt.2016.20.2575}
}

@article{cavalletti2021globalization,
	title={The globalization theorem for the curvature-dimension condition},
	author={Cavalletti, Fabio and Milman, Emanuel},
	journal={Inventiones mathematicae},
	volume={226},
	number={1},
	pages={1--137},
	year={2021},
	publisher={Springer}
}

@article{deng2023margulis,
	title={Margulis lemma on {RCD}({K,N}) spaces},
	author={Deng, Qin and Santos-Rodr{\'\i}guez, Jaime and Zamora, Sergio and Zhao, Xinrui},
	journal={Analysis \& PDE},
	volume={18},
	number={10},
	pages={2481--2536},
	year={2025},
	doi={10.2140/apde.2025.18.2481}
}

@article{erbar2015equivalence,
	title={On the equivalence of the entropic curvature-dimension condition and {B}ochner's inequality on metric measure spaces},
	author={Erbar, Matthias and Kuwada, Kazumasa and Sturm, Karl-Theodor},
	journal={Inventiones mathematicae},
	volume={201},
	number={3},
	pages={993--1071},
	year={2015},
	publisher={Springer}
}

@article{kapovitch2021mixed,
	title={Mixed curvature almost flat manifolds},
	author={Kapovitch, Vitali},
	journal={Geometry \& Topology},
	volume={25},
	number={4},
	pages={2017--2059},
	year={2021},
	publisher={Mathematical Sciences Publishers}
}

@article{eberlein1973visibility,
	title={Visibility manifolds},
	author={Eberlein, Patrick and O'Neill, Barrett},
	journal={Pacific Journal of Mathematics},
	volume={46},
	number={1},
	pages={45--109},
	year={1973},
	publisher={Mathematical Sciences Publishers}
}

@article{wang2023rcd,
	title={R{CD*(K, N)} spaces are semi-locally simply connected},
	author={Wang, Jikang},
	journal={Journal f{\"u}r die reine und angewandte Mathematik (Crelles Journal)},
	volume={2024},
	number={806},
	pages={1--7},
	year={2024},
	publisher={De Gruyter}
}

@article{mondino2019universal,
	title={On the universal cover and the fundamental group of an {RCD*(K, N)}-space},
	author={Mondino, Andrea and Wei, Guofang},
	journal={Journal f{\"u}r die reine und angewandte Mathematik (Crelles Journal)},
	volume={2019},
	number={753},
	pages={211--237},
	year={2019},
	publisher={De Gruyter}
}

@article{li2024globalization,
	title={The globalization theorem for {CD(K, N)} on locally finite spaces},
	author={Li, Zhenhao},
	journal={Annali di Matematica Pura ed Applicata (1923-)},
	volume={203},
	number={1},
	pages={49--70},
	year={2024},
	publisher={Springer}
}

@article{lytchak2019geodesically,
	title={Geodesically complete spaces with an upper curvature bound},
	author={Lytchak, Alexander and Nagano, Koichi},
	journal={Geometric and Functional Analysis},
	volume={29},
	number={1},
	pages={295--342},
	year={2019},
	publisher={Springer}
}

@article{nagano2002volume,
	title={A volume convergence theorem for {A}lexandrov spaces with curvature bounded above},
	author={Nagano, Koichi},
	journal={Mathematische Zeitschrift},
	volume={241},
	number={1},
	pages={127--163},
	year={2002},
	publisher={Springer}
}

@article{whitney1936differentiable,
	title={Differentiable manifolds},
	author={Whitney, Hassler},
	journal={Annals of Mathematics},
	volume={37},
	number={3},
	pages={645--680},
	year={1936},
	publisher={JSTOR}
}

@book{hirsch1976differential,
  title={Differential Topology},
  author={Hirsch, Morris W.},
  series={Graduate Texts in Mathematics},
  volume={33},
  publisher={Springer-Verlag},
  address={New York},
  year={1976},
  doi={10.1007/978-1-4684-9449-5}
}

@misc{ballmann2004geometry,
  author={Ballmann, Werner},
  title={On the geometry of metric spaces},
  howpublished={ESI Preprint No.~1511, Vienna},
  year={2004},
  url={https://www.esi.ac.at/preprints/esi1511.pdf}
}

@article{wu2018translation,
	title={Translation lengths of parabolic isometries of {CAT}(0) spaces and their applications},
	author={Wu, Yunhui},
	journal={The Journal of Geometric Analysis},
	volume={28},
	number={1},
	pages={375--392},
	year={2018},
	publisher={Springer}
}

@article{eberlein1980lattices,
	title={Lattices in spaces of nonpositive curvature},
	author={Eberlein, Patrick},
	journal={Annals of Mathematics},
	volume={111},
	number={3},
	pages={435--476},
	year={1980},
	publisher={JSTOR}
}

@article{ruh1982almost,
	title={Almost flat manifolds},
	author={Ruh, Ernst A},
	journal={Journal of Differential Geometry},
	volume={17},
	number={1},
	pages={1--14},
	year={1982},
	publisher={Lehigh University}
}

@misc{ji2025tits,
	title={The {T}its alternative for visibility spaces},
	author={Ji, Ran and Wu, Yunhui},
	year={2025},
	note={arXiv:2510.01008}
}

@article{jiwu2024ends,
	title={On ends of finite-volume noncompact manifolds of nonpositive curvature},
	author={Ji, Ran and Wu, Yunhui},
	journal={Inventiones Mathematicae},
	volume={237},
	number={2},
	pages={735--777},
	year={2024},
	doi={10.1007/s00222-024-01266-0}
}

@article{gromov1982volume,
  title={Volume and bounded cohomology},
  author={Gromov, Michael},
  journal={Publications Math{\'e}matiques de l'IH{\'E}S},
  volume={56},
  pages={5--99},
  year={1982}
}

@article{KimKuessner2015,
	title={Simplicial volume of compact manifolds with amenable boundary},
	author={Kim, Sungwoon and Kuessner, Thilo},
	journal={Journal of Topology and Analysis},
	volume={7},
	number={1},
	pages={23--46},
	year={2015},
	doi={10.1142/S1793525315500028}
}

@article{kim2013minimal,
	title={Minimal volume of complete uniform visibility manifolds with finite volume},
	author={Kim, Sungwoon},
	journal={Journal of the Australian Mathematical Society},
	volume={94},
	number={3},
	pages={375--384},
	year={2013},
	doi={10.1017/S1446788713000141}
}

@article{loehsauer2009degree,
	title={Degree theorems and {L}ipschitz simplicial volume for nonpositively curved manifolds of finite volume},
	author={L{\"o}h, Clara and Sauer, Roman},
	journal={Journal of Topology},
	volume={2},
	number={1},
	pages={193--225},
	year={2009},
	doi={10.1112/jtopol/jtp005}
}

@article{yamaguchi1997simplicial,
  title={Simplicial volumes of {A}lexandrov spaces},
  author={Yamaguchi, Takao},
  journal={Kyushu Journal of Mathematics},
  volume={51},
  number={2},
  pages={273--296},
  year={1997},
  publisher={Faculty of Mathematics, Kyushu University}
}

@book{thurston2022geometry,
  title={The geometry and topology of three-manifolds: {W}ith a preface by {S}teven {P}. {K}erckhoff},
  author={Thurston, William P},
  volume={27},
  year={2022},
  publisher={American Mathematical Society}
}

@article{franceschini2016proportionality,
	title={Proportionality principle for the {L}ipschitz simplicial volume},
	author={Franceschini, Federico},
	journal={Geometriae Dedicata},
	volume={182},
	number={1},
	pages={287--306},
	year={2016},
	publisher={Springer}
}

@article{franceschini2018bounded,
	title={A characterization of relatively hyperbolic groups via bounded cohomology},
	author={Franceschini, Federico},
	journal={Groups Geom. Dyn.},
	volume={12},
	number={3},
	pages={919--960},
	year={2018},
	doi={10.4171/GGD/463}
}

@article{grovesmanning2008dehn,
	title={Dehn filling in relatively hyperbolic groups},
	author={Groves, Daniel and Manning, Jason Fox},
	journal={Israel J. Math.},
	volume={168},
	number={1},
	pages={317--429},
	year={2008},
	doi={10.1007/s11856-008-1070-6}
}

@article{yaman2004topological,
	title={A topological characterisation of relatively hyperbolic groups},
	author={Yaman, Asli},
	journal={Journal f{\"u}r die reine und angewandte Mathematik},
	volume={2004},
	number={566},
	pages={41--89},
	year={2004},
	doi={10.1515/crll.2004.007}
}

@article{bowditch2012relativelyhyperbolic,
	title={Relatively hyperbolic groups},
	author={Bowditch, Brian H.},
	journal={Internat. J. Algebra Comput.},
	volume={22},
	number={3},
	pages={1250016, 66 pp.},
	year={2012},
	doi={10.1142/S0218196712500166}
}

@article{petersen1999controlled,
  title={Controlled geometry via smoothing},
  author={Petersen, Peter and Wei, Guofang and Ye, Rugang},
  journal={Commentarii Mathematici Helvetici},
  volume={74},
  number={3},
  pages={345--363},
  year={1999},
  doi={10.1007/S000140050093}
}

@article{julin2017harmonic,
  title={{$p$}-harmonic coordinates for {H}{\"o}lder metrics and applications},
  author={Julin, Vesa and Liimatainen, Tony and Salo, Mikko},
  journal={Communications in Analysis and Geometry},
  volume={25},
  number={2},
  pages={395--430},
  year={2017},
  doi={10.4310/CAG.2017.v25.n2.a5}
}

@article{cheeger1986collapsing,
	title={Collapsing {R}iemannian manifolds while keeping their curvature bounded. {I}},
	author={Cheeger, Jeff and Gromov, Mikhael},
	journal={Journal of Differential Geometry},
	volume={23},
	number={3},
	pages={309--346},
	year={1986},
	publisher={Lehigh University}
}

@phdthesis{Loeh2007l1Homology,
	author = {L{\"o}h, Clara},
	title  = {$\ell^1$-Homology and Simplicial Volume},
	school = {M{\"u}nster (Westfalen), Univ., Diss.},
	year   = {2007},
	url    = {http://nbn-resolving.de/urn:nbn:de:hbz:6-37549578216},
}

@misc{cucinotta2026new,
	title={New topological restrictions for spaces with nonnegative {R}icci curvature},
	author={Cucinotta, Alessandro and Magnabosco, Mattia and Semola, Daniele},
	year={2026},
	note={arXiv:2601.14231}
}

@misc{cao2008minimal,
	title={Minimal volume and simplicial norm of visibility n-manifolds and compact 3-manifolds},
	author={Cao, Jianguo and Chen, Xiaoyang},
	year={2008},
	note={arXiv:0812.3353}
}

@misc{HondaZhang2026StructureI,
	author = {Honda, Shouhei and Zhang, Ruobing},
	title  = {Regularity and structure of spaces with synthetic {Ricci} bounds and positive injectivity radius},
	year   = {2026},
	note   = {arXiv:2608.16021},
	eprint = {2608.16021},
	archivePrefix = {arXiv},
	primaryClass = {math.DG},
	url    = {https://arxiv.org/abs/2608.16021}
}

@book{bredonCompact,
	author = {Bredon, Glen E.},
	title = {Introduction to Compact Transformation Groups},
	series = {Pure and Applied Mathematics},
	volume = {46},
	publisher = {Academic Press},
	address = {New York},
	year = {1972}
}

@book{bredonSheaf,
	author = {Bredon, Glen E.},
	title = {Sheaf Theory},
	edition = {Second},
	series = {Graduate Texts in Mathematics},
	volume = {170},
	publisher = {Springer},
	year = {1997}
}

@book{spanierAlgebraicTopology,
	author = {Spanier, Edwin H.},
	title = {Algebraic Topology},
	publisher = {McGraw-Hill},
	address = {New York},
	year = {1966}
}

@article{hausmannHusemollerAcyclic,
	author = {Hausmann, Jean-Claude and Husemoller, Dale},
	title = {Acyclic maps},
	journal = {Enseign. Math. (2)},
	volume = {25},
	number = {1-2},
	pages = {53--75},
	year = {1979},
	doi = {10.5169/seals-50372}
}

@article{abresch1992graph,
  author  = {Abresch, Uwe and Schroeder, Viktor},
  title   = {Graph manifolds, ends of negatively curved spaces and the hyperbolic 120-cell space},
  journal = {Journal of Differential Geometry},
  volume  = {35},
  number  = {2},
  pages   = {299--336},
  year    = {1992},
  doi     = {10.4310/jdg/1214448077}
}

@article{bargagnati2022simplicial,
  author  = {Bargagnati, Giuseppe and Frigerio, Roberto},
  title   = {The simplicial volume of contractible {$3$}-manifolds},
  journal = {Transactions of the American Mathematical Society},
  volume  = {375},
  number  = {5},
  pages   = {3305--3323},
  year    = {2022},
  doi     = {10.1090/tran/8605}
}

@misc{avramidi2013fundamental,
  author = {Avramidi, Grigori and Nguy{\~{\^e}}n-Phan, T. T{\^a}m and Wu, Yunhui},
  title  = {Fundamental groups of finite volume, bounded negatively curved {$4$}-manifolds are not {$3$}-manifold groups},
  year   = {2013},
  note   = {arXiv:1309.0043}
}

@book{aschenbrenner2015groups,
  author    = {Aschenbrenner, Matthias and Friedl, Stefan and Wilton, Henry},
  title     = {3-Manifold Groups},
  series    = {EMS Series of Lectures in Mathematics},
  publisher = {European Mathematical Society},
  address   = {Z{\"u}rich},
  year      = {2015},
  doi       = {10.4171/154}
}

@article{dinkelbach2009equivariant,
  author  = {Dinkelbach, Jonathan and Leeb, Bernhard},
  title   = {Equivariant {Ricci} flow with surgery and applications to finite group actions on geometric 3-manifolds},
  journal = {Geometry \& Topology},
  volume  = {13},
  number  = {2},
  pages   = {1129--1173},
  year    = {2009},
  doi     = {10.2140/gt.2009.13.1129}
}

@misc{hatcher3manifolds,
  author = {Hatcher, Allen},
  title  = {Notes on Basic 3-Manifold Topology},
  year   = {2000},
  note   = {\url{https://pi.math.cornell.edu/~hatcher/3M/3M.pdf}}
}

@article{loeh2008isomorphisms,
  author  = {L{\"o}h, Clara},
  title   = {Isomorphisms in {$\ell^1$}-homology},
  journal = {M{\"u}nster Journal of Mathematics},
  volume  = {1},
  pages   = {237--266},
  year    = {2008}
}
	
\end{document}